\documentclass[10pt, a4paper, leqno]{amsart}
\usepackage[utf8]{inputenc} 
\usepackage[english]{babel} 
\usepackage[usenames, dvipsnames]{xcolor}
\usepackage[a4paper, tmargin=1.0in,bmargin=1.0in, lmargin=1in, rmargin=1in]{geometry} 
\usepackage{bm} 
\usepackage{amsmath} 
\usepackage{amsthm}
\usepackage{amssymb}
\usepackage{dsfont}
\usepackage{cases} 
\usepackage{tikz} 
\usetikzlibrary{arrows.meta, decorations.markings, calc}
\usepackage{stmaryrd} 
\usepackage{multirow} 
\usepackage{lipsum} 
\usepackage{wrapfig} 

\usepackage{breakcites} 
\usepackage{mathtools}   
\usepackage{cases}
\usepackage{float}
\usepackage{esint}
\usepackage{accents}

\usepackage{pgfplots}
\pgfplotsset{compat=1.15}

\usepackage[colorlinks=true,linkcolor=BrickRed,citecolor=RoyalBlue]{hyperref} 
\usepackage{cleveref} 

\usepackage{enumitem}
\setlist[enumerate,1]{label=\roman*.}

\theoremstyle{plain}
\newtheorem{proposition}{Proposition}%
\newtheorem{corollary}{Corollary}%
\newtheorem{lemma}{Lemma}%
\newtheorem{theorem}{Theorem}%
\newtheorem*{theorem*}{Theorem}
\theoremstyle{definition}
\newtheorem{assumption}{Assumption}%
\theoremstyle{remark}
\newtheorem{remark}{Remark}%
\newtheorem{example}{Example}%

\newcommand{\momentLetter}{m}
\newcommand{\vectorial}[1]{\bm{#1}}
\newcommand{\matricial}[1]{\bm{#1}}
\newcommand{\indexTime}{n}
\newcommand{\indexSpace}{j}
\newcommand{\naturals}{\mathbb{N}}
\newcommand{\relatives}{\mathbb{Z}}
\newcommand{\numberVelocities}{q}
\newcommand{\schemeOperator}{\matricial{E}}
\newcommand{\reals}{\mathbb{R}}
\newcommand{\stencilLeft}{\varsigma_{L}}
\newcommand{\stencilRight}{\varsigma_{R}}
\newcommand{\indexFreeOne}{\ell}
\newcommand{\matrixSpace}[2]{\mathcal{M}_{#1}(#2)}
\newcommand{\zeroMatrix}[1]{\matricial{0}_{#1}}
\newcommand{\strong}[1]{\emph{#1}}
\newcommand{\indexFreeTwo}{k}
\newcommand{\fourierTransformed}[1]{\hat{#1}}
\newcommand{\frequency}{\vartheta}
\newcommand{\differential}[1]{\textnormal{d}{#1}}
\newcommand{\complex}{\mathbb{C}}
\newcommand{\fourierShift}{\kappa}
\newcommand{\numberOfContactPoints}{K}
\newcommand{\unitCircle}{\mathbb{S}^1}
\newcommand{\unitDisk}{\mathbb{D}}
\newcommand{\closedUnitDisk}{\overline{\mathbb{D}}}
\newcommand{\tangency}[1]{#1^{\circ}}
\newcommand{\indexContactPoints}{k}
\newcommand{\timeShiftOperator}{z}
\newcommand{\driftVelocity}{\alpha}
\newcommand{\dissipationCoefficient}{\beta}
\newcommand{\realPart}[1]{\textnormal{Re}(#1)}
\newcommand{\imagPart}[1]{\textnormal{Im}(#1)}
\newcommand{\realPartWord}{\textnormal{Re}}
\newcommand{\dissipationOrder}{\mu}
\newcommand{\naturalsWithoutZero}{\naturals^*}
\usepackage{mathrsfs}  
\newcommand{\bigO}[1]{O(#1)}
\newcommand{\sizeNeighborhoodFrequency}{\eta}
\newcommand{\startingFrequency}{\underline{\frequency}}
\newcommand{\frequencyContactPoint}{\frequency^{\circ}}
\newcommand{\eigenvectorRight}{\vectorial{v}^{\circ}}
\newcommand{\eigenvectorLeft}{\vectorial{w}^{\circ}}
\newcommand{\projector}{\bm{\Pi}^{\circ}}
\newcommand{\transpose}[1]{#1^{\intercal}}
\newcommand{\identityMatrix}[1]{\matricial{I}_{#1}}
\usepackage{dsfont}
\newcommand{\indicatorFunction}[1]{\mathds{1}_{#1}}

\newcommand{\finiteStencil}{ \max(\stencilRight, \stencilLeft)}
\newcommand{\canonicalBasisVector}[1]{\vectorial{e}_{#1}}
\newcommand{\courantNumber}{\mathscr{C}}
\newcommand{\relaxationParameter}{\omega}
\newcommand{\eigenvalueFunctionTangency}{\timeShiftOperator^{\circ}}
\newcommand{\amplitudeProjector}{p^{\circ}}
\newcommand{\orderDerivativeProjector}{\delta}
\newcommand{\lbmScheme}[2]{$\textnormal{D}_{#1}\textnormal{Q}_{#2}$}

\newcommand{\thirdEquilbrim}{\mathscr{D}}

\newcommand{\spaceStep}{h}
\newcommand{\timeStep}{\Delta t}
\newcommand{\latticeVelocity}{\lambda}
\newcommand{\transportVelocity}{a}
\newcommand{\numberConservedMoments}{N}
\newcommand{\distributionFunction}{f}
\newcommand{\momentMatrix}{\matricial{M}}
\newcommand{\atEquilibrium}{\textnormal{eq}}
\newcommand{\dimensionlessDiscreteVelocity}{c}
\newcommand{\equilibriumCoefficient}{\varepsilon}
\newcommand{\spectrum}{\textnormal{sp}}
\newcommand{\solutionCauchy}{u}
\newcommand{\initialDatumCauchy}{u^{\circ}}
\newcommand{\initialDatumCauchyRegularized}{u^{\circ, \epsilon}}
\newcommand{\spaceVariable}{x}
\newcommand{\timeVariable}{t}
\newcommand{\initializationOperator}{s}

\newcommand{\fourierTransformDiscrete}{\mathscr{F}}

\newcommand{\spaceFrequency}{\xi}

\newcommand{\smoothCutoff}{\psi}
\newcommand{\smoothCutoffDiscrete}{\chi}
\newcommand{\initializationOperatorVector}{\vectorial{\Sigma}}

\newcommand{\schemeOperatorFourier}{\matricial{A}}
\newcommand{\exactPropagator}{d}
\newcommand{\eigenvalueConsistency}{\timeShiftOperator}
\newcommand{\projectorConsistency}{\matricial{P}}
\newcommand{\projectorNonConsistency}{\matricial{Q}}
\newcommand{\orderScheme}{r}
\newcommand{\orderInitialization}{\tilde{r}}
\newcommand{\translationOperator}[1]{\tau_{#1}}
\newcommand{\spaceStepOldNotation}{h}
\newcommand{\averagingOperator}{J_\spaceStepOldNotation}

\newcommand{\orderOfVanishing}{\textnormal{ord}_0}
\newcommand{\orderKinetic}{\overline{r}}

\usepackage{mathtools}
\DeclarePairedDelimiterX{\triplenorm}[1]{\lvert}{\rvert}{%
  \mkern-2mu\delimsize\lvert\mkern-2mu\delimsize\lvert
  #1%
  \delimsize\rvert\mkern-2mu\delimsize\rvert\mkern-2mu
}

\title{A Lax convergence theorem and $\ell^p$ stability for linear explicit vectorial schemes}

\author{Thomas Bellotti}
\address{Université Paris-Saclay, CNRS, CentraleSupélec, Laboratoire EM2C \& Fédération de Mathématiques de CentraleSupélec, 91190, Gif-sur-Yvette, France}
\email{thomas.bellotti@centralesupelec.fr}



\begin{document}

\maketitle

\begin{abstract}
    We first prove an analogue, for a broad class of vectorial schemes tackling the linear one-dimensional scalar transport equation, of the sufficiency direction of the Lax-Richtmyer theorem [Comm. Pure Appl. Math., 1956]: consistency and stability for a given $\ell^p$ norm entail convergence.
    We cover both the case of smooth initial data and data of lower regularity.
     We give order conditions on the initialization that ensure the full convergence rate. These conditions account for the difference between the single initial datum of the Cauchy problem and the $\numberVelocities\geq 2$ unknowns advanced by the numerical scheme.
    The analysis applies directly to the original vectorial iteration.\\
    Secondly, we focus on odd-order schemes as in Thomée [J. Differ. Equ., 1965] and provide sufficient conditions for their stability for any $1\leq p\leq \infty$.
    This is obtained by extending a result of Coulombel and Faye [C. R. Math., 2024] to vectorial schemes, providing, along the way, an accurate description of the long-time behavior of their Green functions.
    Numerous applications to lattice Boltzmann schemes and related numerical experiments are provided.
\end{abstract}



\section{Introduction and outline of the paper}\label{sec:introduction}

Numerical schemes for systems of $\numberConservedMoments\in\naturalsWithoutZero$ conservation laws sometimes use an extended number $\numberVelocities>\numberConservedMoments$ of unknowns.
They include \strong{kinetic schemes} \cite{aregba2000discrete}, inspired by relaxation approximations \cite{jin1995relaxation}, and \strong{lattice Boltzmann} schemes \cite{McNamara1988}, drawn from discrete-velocity Boltzmann equations.
These two approaches take the form of an explicit one-step vectorial algorithm on a $\numberVelocities$-dimensional state.
The simplest possible setting is the one considered throughout this paper: a \strong{linear scalar} equation ($\numberConservedMoments = 1$) in one space dimension, whose solution is approximated by a linear numerical scheme with $\numberVelocities = 2, 3, \dots$ unknowns on a regular time-space grid, introduced in \Cref{sec:explicitIterations}.

The \strong{Lax-Richtmyer equivalence theorem} \cite{lax1956survey} (see also \cite[Chapter 10]{strikwerda2004finite}) is a fundamental result in the numerical analysis of linear numerical schemes, and stipulates that a consistent numerical scheme for a well-posed linear problem is convergent if and only if it is stable.
The most significant way of using this theorem is through its \strong{sufficient} part, \strong{e.g.} \cite{despres2008finite}, that is to deduce convergence from two properties that are simpler to ascertain, namely \strong{consistency} and \strong{stability}.
The core of the proof of the sufficient part is to force the exact solution of the PDE---discretized in a suitable way---into the scheme, rendering additional terms that are estimated using consistency and whose propagation is controlled by stability.
In the present setting, the difficulty in following the same idea is that the exact solution is only of size $\numberConservedMoments$, whereas numerical schemes contain $\numberVelocities>\numberConservedMoments$ quantities that must be replaced.
Therefore, a first question is how to ``fill'' this \strong{dimensional gap}, which also appears between the datum of the Cauchy problem and data needed by the numerical algorithm.

The first main contribution of the present paper, detailed in \Cref{sec:laxTheorem}, is an $\ell^p$ \strong{sufficient-part analogue of the Lax-Richtmyer theorem} for linear explicit vectorial schemes  approximating the transport equation, under a quite general spectral assumption.
After taking the Fourier transform in space, \strong{consistency} (except for the choice of initialization) is determined, analogously to multi-step finite difference schemes \cite[Section 10.6]{strikwerda2004finite}, by only one eigenvalue\footnote{or symbol/amplification factor.} of the scheme matrix, defined and smooth for small frequencies.
The dimensional gap is fixed as follows.
A $\numberVelocities$-dimensional vector $\vectorial{\momentLetter}$ to be plugged into the numerical scheme is constructed as the product of the projector $\projectorConsistency$ on the eigenspace associated with the ``consistency'' eigenvalue, a vector $\initializationOperatorVector$ accounting for the initialization and hence filling the dimensional gap ahead of the simulation; and the discretization ${U}$ of the exact solution, that is 
\begin{equation*}
    \vectorial{\momentLetter}
    =
    \projectorConsistency
    \initializationOperatorVector
    U.
\end{equation*}
With this procedure, we identify \strong{three sources} of error, which we estimate separately.
The first is akin to the error in a multi-step scalar scheme, and linked to the consistency eigenvalue.
The second one pertains to the impact of the choice of initialization on the part of the solution in the consistency eigenspace.
The third one concerns the part of the solution on the remaining generalized eigenspaces.

The Lax convergence theorem above holds provided that the scheme is $\ell^p$-stable, so the second main contribution of the paper, detailed in \Cref{sec:longTimeGreenAndStability}, gives \strong{sufficient conditions for stability in any} $\ell^p$ norm with $p\in [1, \infty]$.
We follow the historic Thomée's approach \cite{thomee1965stability,brenner2006besov} and derive sufficient conditions for stability in terms of \strong{Taylor expansions of the logarithm of the eigenvalues} of the matrix scheme near the finitely many frequencies at which they reach the unit circle, and where they must behave as symbols of dissipative/parabolic differential equations. 
We do this by proving more: we generalize the \strong{long-time expansion} of \cite{coulombel2024local} for the \strong{Green functions} to vectorial iterations, at leading order. 
Green functions are particular solutions of the scheme starting from Dirac initial data, and any numerical solution is a superposition of these Green functions through convolutions.
The Taylor expansions of the eigenvalues at the contact frequencies determine which fundamental solutions of dissipative linear PDEs appear in the long-time expansion. Those of the spectral projectors determine the amplitudes and the orders of the derivatives of these fundamental solutions.

The remainder of the paper explores the significant application of the two previous sections to \strong{lattice Boltzmann} schemes (\Cref{sec:lbmForTransport}).
Results from \cite{harten1976finite} and \cite{tang1995sharpness} for one-step \strong{monotone} difference schemes are adapted to the framework of lattice Boltzmann schemes with monotone relaxations \cite{aregba2024convergence}.
Extensive examples and numerical experiments are provided in \Cref{sec:examplesAndExperiments}.

\section{Linear explicit vectorial iterations and Fourier transform}\label{sec:explicitIterations}

\subsection{Linear explicit vectorial iterations}

We analyze explicit, linear, and constant-coefficient one-step vectorial iterations of the form
\begin{equation}\label{eq:scheme}
    \vectorial{\momentLetter}^{\indexTime + 1}_{\indexSpace}
    =
\sum_{\indexFreeOne = -\stencilRight}^{\stencilLeft}
    \schemeOperator_{\indexFreeOne}
    \,
    \vectorial{\momentLetter}_{\indexSpace-\indexFreeOne}^{\indexTime}
    =: 
    (\schemeOperator\star
    \vectorial{\momentLetter}^{\indexTime})_{\indexSpace}
    \qquad
    \text{for}
    \quad
    \indexSpace\in\relatives,
\end{equation}
for $\indexTime\in\naturals$, where $\schemeOperator = (\schemeOperator_{\indexFreeOne})_{\indexFreeOne = -\stencilRight, \dots, \stencilLeft}$ is a compactly supported sequence of complex\footnote{Although we essentially consider real-valued problems, taking $\complex$ instead of $\reals$ as base field is harmless and useful to use Fourier transforms and spectral theory.} square matrices of size $\numberVelocities$, and $\vectorial{\momentLetter}^{\indexTime} : \relatives\to\complex^{\numberVelocities}$.
Moreover, $\stencilLeft, \stencilRight\in\naturals$ define the ``stencil'' of the iteration as we assume that $\schemeOperator_{-\stencilRight},
\schemeOperator_{\stencilLeft} \neq \zeroMatrix{\numberVelocities}$.
Letting $\matricial{A}=(\matricial{A}_{\indexFreeOne})_{\indexFreeOne\in\relatives}$ and $\matricial{B}=(\matricial{B}_{\indexFreeOne})_{\indexFreeOne\in\relatives}$ be sequences of complex matrices of compatible size, we define 
\begin{equation}\label{eq:convolutionMatrices}
    \matricial{A}\star \matricial{B}:= \Bigl (\sum_{\indexFreeTwo\in\relatives} \matricial{A}_{\indexFreeTwo}\matricial{B}_{\indexFreeOne-\indexFreeTwo}
    \Bigr )_{\indexFreeOne\in\relatives}
\end{equation} 
whenever this makes sense (in particular if $\matricial{A}$ and $\matricial{B}$ are compactly supported).
We conveniently use the $\star$ symbol both in \eqref{eq:scheme} and \eqref{eq:convolutionMatrices} because both operations are \strong{convolution}s of sequences.
We therefore write 
\begin{equation}\label{eq:schemeIteratedConvolution}
    \vectorial{\momentLetter}^{\indexTime}
    =
    \underbrace{\schemeOperator\star 
    \cdots
    \star
    \schemeOperator}_{\indexTime\,\text{times}}
    \star\,
    \vectorial{\momentLetter}^{0}
    =: 
    \schemeOperator^{\star\indexTime}
    \star\,
    \vectorial{\momentLetter}^{0}
    .
\end{equation}

Let now $|\,\cdot\,|$ indicate any given vector norm on $\complex^{\numberVelocities}$, the choice being immaterial by equivalence of all norms in finite dimension.
We indicate by $\lVert\, \cdot \,\rVert$ the corresponding matrix norm.
For a vector-valued sequence $\vectorial{\momentLetter} = (\vectorial{\momentLetter}_{\indexSpace})_{\indexSpace\in\relatives}$, we indicate
\begin{equation*}
    \lVert \vectorial{\momentLetter}
    \rVert_{\ell^{\infty}}
    :=
    \sup_{\indexSpace\in\relatives} 
    |\vectorial{\momentLetter}_{\indexSpace}|
    \qquad 
    \text{and}
    \qquad
     \lVert \vectorial{\momentLetter}
    \rVert_{\ell^{p}}
    :=
    \Bigl ( 
    \sum_{\indexSpace\in\relatives}
    |\vectorial{\momentLetter}_{\indexSpace}|^{p}
    \Bigr )^{\frac{1}{p}}
    \quad 
    \text{for}
    \quad
    1\leq p<\infty.
\end{equation*}
For $\matricial{A}=(\matricial{A}_{\indexFreeOne})_{\indexFreeOne\in\relatives}$ a sequence of complex square matrices of size $\numberVelocities$, we define $\lVert \matricial{A} \rVert_{\ell^1} := \sum_{\indexFreeOne\in\relatives} \lVert \matricial{A}_{\indexFreeOne} \rVert$.
We shall use $\canonicalBasisVector{\indexFreeOne}$ to denote the $\indexFreeOne$-th vector of the canonical basis of $\complex^{\numberVelocities}$ (or $\reals^{\numberVelocities}$).

The explicit character of the iteration and the compact support of $\schemeOperator$ entail the following.
\begin{lemma}[Finite speed of propagation]\label{lemma:finiteSpeed}
    The support of the sequence $\schemeOperator^{\star\indexTime}$ lies in the interval centered at zero with radius $\finiteStencil\indexTime$, that is $ (\schemeOperator^{\star\indexTime})_{\indexFreeOne} = \zeroMatrix{\numberVelocities} $ for $|\indexFreeOne|>\finiteStencil\indexTime$.
\end{lemma}

\subsection{Fourier transform}

We introduce the \strong{Fourier transform} following conventions by \cite{thomee1965stability, coulombel2024local}.
Different choices are also common, \strong{e.g.} \cite{strikwerda2004finite}.
Given a scalar-valued sequence $\momentLetter = (\momentLetter_{\indexSpace})_{\indexSpace\in\relatives}$, we define its Fourier transform by 
\begin{equation*}
    \fourierTransformed{\momentLetter}(e^{i\frequency})
    \quad \text{for}\quad 
    \frequency\in[-\pi, \pi],
    \qquad \text{where}
    \qquad 
    \fourierTransformed{\momentLetter}(\fourierShift)
    :=
    \sum_{\indexSpace\in\relatives}
    \fourierShift^{\indexSpace}
    \momentLetter_{\indexSpace}.
\end{equation*}
If the sequence is real-valued, then its Fourier transform satisfies $\fourierTransformed{\momentLetter}(e^{i\frequency}) = \overline{\fourierTransformed{\momentLetter}(e^{-i\frequency})}$.
The inverse transformation of some $\tilde{\momentLetter}:[-\pi, \pi]\to\complex$ is given by
\begin{equation}\label{eq:inverseFourier}
    \fourierTransformDiscrete^{-1}[\tilde{\momentLetter}]_{\indexSpace}
    :=
    \frac{1}{{2\pi}}
    \int_{-\pi}^{\pi}
    e^{-i\indexSpace\frequency}
    \tilde{\momentLetter}(\frequency)
    \differential{\frequency}
    \qquad \text{for}
    \quad \indexSpace\in\relatives.
\end{equation}
The extension to vector-valued or matrix-valued sequences is done component-wise.
For example, $\fourierTransformed{\schemeOperator}(e^{i\frequency})
    =
    \sum_{\indexFreeOne = -\stencilRight}^{\stencilLeft}
    e^{i\indexFreeOne\frequency}
    \schemeOperator_{\indexFreeOne}$ and, very importantly 
\begin{equation}\label{eq:fourierPowers}
    (\vectorial{E}^{\star \indexTime})_{\indexSpace}
    =
    \frac{1}{{2\pi}}
    \int_{-\pi}^{\pi}
    e^{-i\indexSpace\frequency}
    \fourierTransformed{\schemeOperator}(e^{i\frequency})^{\indexTime}
    \differential{\frequency}.
\end{equation}

To simplify the notation for Taylor expansions, we define the \strong{order of vanishing} of a scalar function $f$, holomorphic near $\frequency = 0$, by 
\begin{equation*}
    \orderOfVanishing
    f
    :=
    \min\{
        \indexFreeOne\in\naturals
        \;:\; 
        f^{(\indexFreeOne)}(0)\neq 0
    \}, 
\end{equation*}
with the convention that $\min\varnothing=+\infty$.
We partition the ``stable'' part of the complex plane as follows:
\begin{equation*}
    \unitDisk
    :=
    \{\timeShiftOperator\in\complex\;:\;|\timeShiftOperator|<1\}, 
    \qquad 
    \unitCircle
    :=
    \{\timeShiftOperator\in\complex\;:\;|\timeShiftOperator|=1\}, 
    \qquad \text{and}\qquad 
    \closedUnitDisk
    := 
    \unitDisk\cup\unitCircle.
\end{equation*}

\section{A Lax convergence theorem: transport equation}\label{sec:laxTheorem}

\subsection{Target problem}

Consider the solution of the ``toy'' \strong{Cauchy problem}
\begin{align}
    &\partial_{\timeVariable}
    \solutionCauchy(\timeVariable, \spaceVariable)
    +
    \transportVelocity
    \partial_{\spaceVariable}
    \solutionCauchy(\timeVariable, \spaceVariable) = 0, 
    \qquad \timeVariable>0, \quad\spaceVariable\in\reals, \label{eq:targetPDE}\\
    &\solutionCauchy(0, \spaceVariable)
    =
    \initialDatumCauchy(\spaceVariable), \qquad \spaceVariable\in\reals,\label{eq:initialConditionPDE}
\end{align}
with $a\in\reals$ and real-valued $\initialDatumCauchy$.
The time and space variables are discretized with regular grids of step $\timeStep>0$ and $\spaceStep>0$.
By the hyperbolicity of \eqref{eq:targetPDE}, we analyze the case in which the ratio $\latticeVelocity:=\spaceStep/\timeStep$ is fixed.
In this section, we assume that the scheme is real-valued without further mention.

\subsection{Spectral assumption}

Although the following \strong{spectral assumption} can be linked to stability (especially in the $\ell^2$-von Neumann--setting, \strong{cf.} \Cref{rem:assToL2} below), we consider it apart from this matter.
\begin{assumption}\label{ass:stabilityAndContactPoints}
    There exists a finite set of $\numberOfContactPoints\in\naturalsWithoutZero$ points $\{\tangency{\fourierShift}_1, \dots, \tangency{\fourierShift}_{\numberOfContactPoints}\}\subset \unitCircle$, such that 
    \begin{enumerate}
        \item for every $\indexContactPoints = 1, \dots, \numberOfContactPoints$, the matrix $\fourierTransformed{\schemeOperator} (\tangency{\fourierShift}_{\indexContactPoints})$ has an algebraically simple eigenvalue, denoted by $\tangency{\timeShiftOperator}_{\indexContactPoints}$, which belongs to $\unitCircle$, and the remaining $\numberVelocities-1$ (possibly repeated) eigenvalues of $\fourierTransformed{\schemeOperator} (\tangency{\fourierShift}_{\indexContactPoints})$ are in $\unitDisk$.
        \item For all $\fourierShift\in\unitCircle\smallsetminus \{\tangency{\fourierShift}_1, \dots, \tangency{\fourierShift}_{\numberOfContactPoints}\}$, the eigenvalues of $\fourierTransformed{\schemeOperator}(\fourierShift)$ belong to $\unitDisk$.
    \end{enumerate}
\end{assumption}
\Cref{ass:stabilityAndContactPoints} encompasses a relatively large variety of iterations.
However, it excludes leap-frog--type spectra, \strong{e.g.} \cite{drui2019analysis, bellotti2024influence}.
Roughly speaking, it requires that, whenever an eigenvalue attains $\unitCircle$, the remaining $\numberVelocities - 1$ give rise to \strong{damped} contributions.
The reader eager to see spectra satisfying \Cref{ass:stabilityAndContactPoints} can jump forward to Figures \ref{fig:D1Q4-fancy-contact}, \ref{fig:D1Q3-third-filtered-convergence}, \ref{fig:D1Q3-strange-tangency}, and \ref{fig:D1Q5-third}.
In practice, the fulfillment of \Cref{ass:stabilityAndContactPoints} for a given scheme can be ascertained, in elementary cases, using the iterative procedures in \cite{miller1971location}, summarized in \cite[Chapter 4]{strikwerda2004finite}.

Under \Cref{ass:stabilityAndContactPoints}, the \strong{holomorphic implicit function theorem} applied to the characteristic equation of $\fourierTransformed{\schemeOperator}(\fourierShift)$ ensures that, for every $\indexContactPoints = 1, \dots, \numberOfContactPoints$, there exists a function denoted $\eigenvalueFunctionTangency_{\indexContactPoints}(\fourierShift)$, holomorphic in a neighborhood of $\tangency{\fourierShift}_{\indexContactPoints}$, such that $\eigenvalueFunctionTangency_{\indexContactPoints}(\tangency{\fourierShift}_{\indexContactPoints}) = \tangency{\timeShiftOperator}_{\indexContactPoints}$ and that $\eigenvalueFunctionTangency_{\indexContactPoints}(\fourierShift)$ is an algebraically simple eigenvalue of $\fourierTransformed{\schemeOperator}(\fourierShift)$ for $\fourierShift$ in the neighborhood of $\tangency{\fourierShift}_{\indexContactPoints}$.
This crucially ensures that we can look at the \strong{Taylor expansion of the logarithm} of the symbol $\eigenvalueFunctionTangency_{\indexContactPoints}(\fourierShift)$ close to $\tangency{\fourierShift}_{\indexContactPoints}$, needed in Assumptions \ref{ass:bulkOrder} and \ref{ass:thomeeTaylorExpansion} below.
\Cref{ass:stabilityAndContactPoints} also entails that for every $\indexContactPoints = 1, \dots, \numberOfContactPoints$, there exist two holomorphic vector-valued functions $\eigenvectorRight_{\indexContactPoints}(\fourierShift)$ and $\eigenvectorLeft_{\indexContactPoints}(\fourierShift)$, respectively a right and a left eigenvector of $\fourierTransformed{\schemeOperator}(\fourierShift)$ relative to its eigenvalue $\eigenvalueFunctionTangency_{\indexContactPoints}(\fourierShift)$.
Thus,
\begin{equation*}
    \projector_{\indexContactPoints}
    (\fourierShift)
    :=\frac{\eigenvectorRight_{\indexContactPoints}(\fourierShift)
    \transpose{\eigenvectorLeft_{\indexContactPoints}(\fourierShift)}}{\transpose{\eigenvectorLeft_{\indexContactPoints}(\fourierShift)}\eigenvectorRight_{\indexContactPoints}(\fourierShift)}
\end{equation*}
is a \strong{projector} and is holomorphic.
Then, $\identityMatrix{\numberVelocities}-\projector_{\indexContactPoints}(\fourierShift)$ is the projector onto the sum of the generalized eigenspaces associated with the remaining $\numberVelocities-1$ eigenvalues of $\fourierTransformed{\schemeOperator}(\fourierShift)$, which are in $\unitDisk$.

\subsection{Consistency assumptions}

Then, we introduce a quantity measuring the relative strength of the velocity $\transportVelocity$ and the speed of propagation by the numerical scheme: the \strong{Courant number}
\begin{equation*}
    \courantNumber
    := \frac{\transportVelocity\timeStep}{\spaceStep}
    =
    \frac{\transportVelocity}{\latticeVelocity},
\end{equation*}
which allows writing consistency conditions conveniently as below.
Keep in mind that $ e^{
        i
        \courantNumber
        \frequency}$ is the exact propagator for \eqref{eq:targetPDE} across one time-step.

\begin{assumption}[Consistency of the bulk scheme]\label{ass:bulkOrder}
    Under \Cref{ass:stabilityAndContactPoints}, we have\footnote{We consider this point with label equal to one for the sake of simplicity.} $(\tangency{\timeShiftOperator}_1, \tangency{\fourierShift}_1) = (1, 1)$ and there exists $\orderScheme \in\naturalsWithoutZero$, the \strong{order} of the scheme, and $\dissipationCoefficient\neq 0$, such that 
    \begin{equation}\label{eq:consistencyTaylor}
        \tangency{\timeShiftOperator}_1
        (e^{i\frequency})
        =
        e^{
        i
        \courantNumber
        \frequency
        }
        (1+\dissipationCoefficient\frequency^{\orderScheme+1}
        +
        \bigO{\frequency^{\orderScheme+2}})
        \qquad \text{as}
        \quad \frequency\to 0.
    \end{equation}
    In other words, $\orderOfVanishing(\tangency{\timeShiftOperator}_1
        (e^{i\cdot}) - e^{
        i
        \courantNumber
        \cdot}) = \orderScheme+1$.
\end{assumption}

\newcommand{\initialDatumDiscrete}{U^{\circ}}
\newcommand{\initialDatumDiscreteRegularized}{U^{\circ, \epsilon}}

Next, we have a look at the initialization of the numerical scheme.
Given a discretization $(\initialDatumDiscrete_\indexSpace)_{\indexSpace\in\relatives}$ of $\initialDatumCauchy$ on the spatial grid to be specified below, we let $\initializationOperator_1, \dots, \initializationOperator_{\numberVelocities}$ be compactly supported real initialization sequences (or convolution operators), and initialize the iteration with
\begin{equation*}
    \momentLetter_{\indexFreeOne}^0
    = 
    \initializationOperator_{\indexFreeOne}\star \initialDatumDiscrete
    \qquad 
    \text{for}
    \quad
    \indexFreeOne=1, \dots, \numberVelocities.
\end{equation*}
We introduce the notation 
\begin{equation*}
    \initializationOperatorVector(\frequency) := \transpose{(
        \fourierTransformed{\initializationOperator}_1(e^{i\frequency}), 
        \dots, 
        \fourierTransformed{\initializationOperator}_{\numberVelocities}(e^{i\frequency})
    )}.
\end{equation*}
Moreover, we consider that the \strong{first component} of the state is the one aimed at approximating $\solutionCauchy$, that is ${\momentLetter}_{1, \indexSpace}^{\indexTime}$ shall be an approximation to $\solutionCauchy$ at time $\indexTime\timeStep$ close to the point $\indexSpace\spaceStep$.
\begin{assumption}[Consistency of the initialization]\label{ass:initialization}
    Under \Cref{ass:stabilityAndContactPoints}, we have $(\tangency{\timeShiftOperator}_1, \tangency{\fourierShift}_1) = (1, 1)$ and there exists $\orderInitialization\in\naturalsWithoutZero\cup\{+\infty\}$, the \strong{order} of the initialization, such that 
\begin{equation*}
    \orderOfVanishing(
    \transpose{\canonicalBasisVector{1}}
    \projector_1(e^{i\cdot})
    \initializationOperatorVector(\cdot)
    -
    1)
    =
    \orderInitialization.
\end{equation*}
\end{assumption}

\subsection{Stability assumption}
Before stating the convergence theorems, we introduce the \strong{stability} assumption.
\begin{assumption}[$\ell^p$ stability]\label{ass:stabilityLp}
    Let $p\in[1, \infty]$ be fixed.
    There exists a constant $C>0$ such that, for every  $\vectorial{\momentLetter}\in\ell^p(\relatives; \reals^{\numberVelocities})$, 
    \begin{equation*}
        \lVert
        \schemeOperator^{\star\indexTime}
        \star \vectorial{\momentLetter}
        \rVert_{\ell^p}
        \leq 
        C
        \lVert
            \vectorial{\momentLetter}
        \rVert_{\ell^p}
        \qquad 
        \text{for}\quad
        \indexTime\in\naturals.
    \end{equation*}
\end{assumption}

\begin{remark}[\Cref{ass:stabilityAndContactPoints} implies $\ell^2$ stability]\label{rem:assToL2}
    \Cref{ass:stabilityAndContactPoints} holding true implies $\ell^2$ stability. 
    Indeed, algebraic simplicity of the eigenvalues on $\unitCircle$ ensures geometric regularity in the sense of \cite{coulombel:cel-00616497}, and \Cref{ass:stabilityAndContactPoints} gives the \strong{von Neumann condition} $\rho(\fourierTransformed{\schemeOperator}(\fourierShift))\leq 1$ for $\fourierShift\in\unitCircle$, with $\rho$ the spectral radius.
\end{remark}

\subsection{A Lax convergence theorem}

Initial data $\initialDatumCauchy$ are transferred to the scheme \strong{via} averages on control volumes.
We also average the exact solution eventually in time, so we consider
\begin{equation*}
    (\averagingOperator
    \solutionCauchy
    )_{\indexSpace}
    :=
    \frac{1}{\spaceStepOldNotation}
    \int_{\indexSpace\spaceStepOldNotation}^{(\indexSpace+1)\spaceStepOldNotation}
    \solutionCauchy(\spaceVariable)
    \differential{\spaceVariable}
    \qquad \text{for}
    \quad \indexSpace\in\relatives.
\end{equation*}
We take the discrete initial datum as $\initialDatumDiscrete
    =
    \averagingOperator
    \initialDatumCauchy$
and adopt the $\spaceStepOldNotation$-weighted discrete norms 
\begin{equation*}
    \lVert
        U
    \rVert_{\ell^\infty_{\spaceStepOldNotation}}
    :=
     \lVert
        U
    \rVert_{\ell^\infty}
    \qquad 
    \text{and}
    \qquad
    \lVert
        U
    \rVert_{\ell^p_{\spaceStepOldNotation}}
    :=
    \spaceStepOldNotation^{\frac{1}{p}}
     \lVert
        U
    \rVert_{\ell^p}
    \quad 
    \text{for}\quad
    1\leq p<\infty, 
\end{equation*}
and their extensions to vector-valued sequences.
In the following, as previously stressed, $\frac{\spaceStep}{\timeStep}=\latticeVelocity>0$ is kept fixed and $0<\spaceStepOldNotation\leq 1$.
\begin{theorem}[Lax theorem for smooth data]\label{thm:laxSmooth}
    Let Assumptions \ref{ass:stabilityAndContactPoints}, \ref{ass:bulkOrder}, and \ref{ass:initialization} hold.
    Fix $p\in [1, \infty]$ and suppose \Cref{ass:stabilityLp} holds for this $p$.
    Assume that $\initialDatumCauchy\in W^{\orderScheme + 1, p}(\reals)$ where $\orderScheme$ is the order of the scheme. 
    Recall that $\orderInitialization$ is the order of the initialization.
    Then, there exists a constant $C>0$ and $\rho \in (0, 1)$ such that 
    \begin{equation}\label{eq:errorEstimateSmoothWithGeometric}
        \lVert
        \momentLetter_1^{\indexTime}
        -
        \averagingOperator
        \solutionCauchy(\indexTime\timeStep, \cdot)
        \rVert_{\ell^p_\spaceStepOldNotation}
        \leq 
        C\Bigl (
        (
        \indexTime\timeStep)
        \spaceStepOldNotation^{\orderScheme}
        \lVert
            \partial_\spaceVariable^{\orderScheme+1}
            \initialDatumCauchy
        \rVert_{L^p}+
        \spaceStepOldNotation^{\min(\orderInitialization, \orderScheme)}
        \lVert
            \partial_\spaceVariable^{\min(\orderInitialization, \orderScheme)}
            \initialDatumCauchy
        \rVert_{L^p}
        +
        \rho^\indexTime
        \lVert
            \initialDatumCauchy
        \rVert_{L^p}
        \Bigr ).
    \end{equation}
    In particular, for $0<t_0<T$, there exists another constant $K>0$ (depending on $t_0$ and $T$) such that 
    \begin{equation}\label{eq:errorEstimateSmoothWithoutGeometric}
        \sup_{t_0\leq \indexTime\timeStep\leq T}
        \lVert
        \momentLetter_1^{\indexTime}
        -
        \averagingOperator
        \solutionCauchy(\indexTime\timeStep, \cdot)
        \rVert_{\ell^p_\spaceStepOldNotation}
        \leq 
        K
        \spaceStepOldNotation^{\min(\orderInitialization, \orderScheme)}
        \lVert
            \initialDatumCauchy
        \rVert_{W^{\orderScheme+1, p}}
        .
    \end{equation}
\end{theorem}
The three terms on the right-hand side of \eqref{eq:errorEstimateSmoothWithGeometric} estimate the \strong{three sources} of error mentioned in \Cref{sec:introduction}.
\begin{enumerate}
    \item The first one is analogous to the one of a multi-step scalar scheme: errors due to the consistency symbol $\tangency{\timeShiftOperator}_1(\fourierShift)$ arise at each time step and may accumulate over time.
    \item A second one isolates the role of the choice of initialization within the eigenspace associated with consistency (\strong{i.e.} with $\tangency{\timeShiftOperator}_1(\fourierShift)$). This initial error is carried as is in time.
    \item A third one corresponds to data in the remaining generalized eigenspaces of total dimension $\numberVelocities - 1$, and carries spurious information not linked with consistency but with the ``numerical-only'' (or kinetic) part  of the solution. 
    An initial layer, decaying geometrically in time thanks to \Cref{ass:stabilityAndContactPoints}, stems from this contribution. 
\end{enumerate}
With \eqref{eq:errorEstimateSmoothWithoutGeometric}, we look at errors outside an initial time layer, whence $t_0>0$.
Under an additional hypothesis, we can further estimate the third term in \eqref{eq:errorEstimateSmoothWithGeometric}, linked with the initial layer.
\begin{proposition}[Lax theorem for smooth data with kinetic transient estimate]\label{prop:laxKinetic}
    Let the assumptions of \Cref{thm:laxSmooth} hold and assume furthermore that there exists $\orderKinetic\in\naturals$ such that
    \begin{equation}\label{eq:smallKinetic}
        \transpose{\canonicalBasisVector{1}}
        \fourierTransformed{
        \schemeOperator}(e^{i\frequency})^{\indexFreeOne}
        (\identityMatrix{\numberVelocities}-\projector_1(e^{i\frequency}))
        \initializationOperatorVector(\frequency)
        =\bigO{\frequency^{\orderKinetic}}
        \qquad \text{as}
        \quad\frequency\to 0
        \qquad 
        \text{and for}
        \quad \indexFreeOne = 0, \dots, \numberVelocities-2.
    \end{equation}
    Then, there exists a constant $C>0$ and $\rho\in(0, 1)$ such that 
    \begin{equation*}
        \lVert
        \momentLetter_1^{\indexTime}
        -
        \averagingOperator
        \solutionCauchy(\indexTime\timeStep, \cdot)
        \rVert_{\ell^p_\spaceStepOldNotation}
        \leq 
        C\Bigl (
            (
        \indexTime\timeStep)
        \spaceStepOldNotation^{\orderScheme}
        \lVert
            \partial_\spaceVariable^{\orderScheme+1}
            \initialDatumCauchy
        \rVert_{L^p}
        +
        \spaceStepOldNotation^{\min(\orderInitialization, \orderScheme)}
        \lVert
            \partial_\spaceVariable^{\min(\orderInitialization, \orderScheme)}
            \initialDatumCauchy
        \rVert_{L^p}
        +
        \rho^\indexTime
        \spaceStepOldNotation^{\min(\orderKinetic, \orderScheme+1)}
        \lVert
            \partial_\spaceVariable^{\min(\orderKinetic, \orderScheme+1)}
            \initialDatumCauchy
        \rVert_{L^p}
        \Bigr ).
    \end{equation*}
\end{proposition}
We conclude with an analogue of \Cref{thm:laxSmooth} for initial data with too few derivatives in $L^p$ to achieve the full order of convergence.
\begin{theorem}[Lax theorem for lower-regularity data]\label{thm:laxNonSmooth}
    Let Assumptions \ref{ass:stabilityAndContactPoints}, \ref{ass:bulkOrder}, and \ref{ass:initialization} hold.
    Fix $p\in [1, \infty]$ and suppose \Cref{ass:stabilityLp} holds for this $p$.
    Assume that $\initialDatumCauchy\in W^{\sigma, p}(\reals)$ with $0<\sigma\leq \orderScheme+1$, where $\orderScheme$ is the order of the scheme. 
    Recall that $\orderInitialization$ is the order of the initialization.
    Then, there exists a constant $C>0$ and $\rho \in (0, 1)$ such that 
    \begin{equation}\label{eq:errorEstimateNonSmoothWithGeometric}
        \lVert
        \momentLetter_1^{\indexTime}
        -
        \averagingOperator
        \solutionCauchy(\indexTime\timeStep, \cdot)
        \rVert_{\ell^p_\spaceStepOldNotation}
        \leq 
        C\Bigl (
            \Bigl ( 
        \spaceStepOldNotation^{\min(\orderInitialization, \orderScheme,\sigma)}
        +
        (
            1+
        \indexTime\timeStep)
        \spaceStepOldNotation^{\sigma\frac{\orderScheme}{\orderScheme+1}}
        \Bigr )
        \lVert
            \initialDatumCauchy
        \rVert_{W^{\sigma, p}}
        +
        \rho^\indexTime
        \lVert
            \initialDatumCauchy
        \rVert_{L^p}
        \Bigr ).
    \end{equation}
\end{theorem}

Sections \ref{sec:proofOfLax} and \ref{sec:proofLaxNonSmooth} below contain the proofs of these three results.

\subsection{Proof of \Cref{thm:laxSmooth} and \Cref{prop:laxKinetic}}\label{sec:proofOfLax}

We introduce the shorthands $\schemeOperatorFourier(\frequency)
    := 
    \fourierTransformed{\schemeOperator}(e^{i\frequency})$ and $\exactPropagator(\frequency)
    :=
    e^{i\courantNumber\frequency}$, defined for $\frequency\in [-\pi, \pi]$.
For (potentially complex) frequencies $\frequency$ close to zero, we let 
\begin{equation*}
    \eigenvalueConsistency(\frequency)
    :=
    \tangency{\timeShiftOperator}_1(e^{i\frequency}), 
    \qquad 
    \projectorConsistency(\frequency)
    :=
    \projector_{1}(e^{i\frequency}), \qquad 
    \text{and}
    \qquad 
    \projectorNonConsistency(\frequency)
    :=
    \identityMatrix{\numberVelocities}
    -
    \projector_{1}(e^{i\frequency}), 
\end{equation*}
holomorphic for $|\frequency|<\eta$ with $0<\eta \leq \pi$.
Introduce the operator $(\translationOperator{y}\solutionCauchy)(x) = \solutionCauchy(x-y)$, so that the exact solution of \eqref{eq:targetPDE}--\eqref{eq:initialConditionPDE} reads $\solutionCauchy(\timeVariable, \spaceVariable) = (\translationOperator{\transportVelocity\timeVariable}\initialDatumCauchy)(\spaceVariable)$.
Let 
\begin{equation*}
    U^\indexTime
    :=
    \averagingOperator
    \solutionCauchy(\indexTime\timeStep, \cdot)
    =
    \averagingOperator
    \translationOperator{\indexTime\courantNumber\spaceStepOldNotation}
    \initialDatumCauchy.
\end{equation*}
A useful result that compares $\ell^p_{\spaceStepOldNotation}$ norms of averaged data with $L^p$ norms of the data reads as
\begin{equation}\label{eq:averagingAndLP}
    \lVert
        \averagingOperator
    \solutionCauchy
    \rVert_{\ell^p_{\spaceStepOldNotation}}
    \leq 
    \lVert
        \solutionCauchy
    \rVert_{L^p(\reals)}.
\end{equation}
Let us introduce, for several future uses, the cutoff $\smoothCutoff\in C_c^{\infty}(-1, 1)$ such that 
\begin{enumerate}
    \item $0\leq \smoothCutoff\leq 1$; 
    \item $\smoothCutoff(\spaceFrequency)=1$ for $|\spaceFrequency|\leq \tfrac{1}{2}$;
    \item the function is even: $\smoothCutoff(\spaceFrequency)=\smoothCutoff(-\spaceFrequency)$;
\end{enumerate}
and set $\smoothCutoffDiscrete = \smoothCutoffDiscrete(\frequency) := \smoothCutoff(\frequency/\eta)$.
Introduce the decomposition
\begin{equation}\label{eq:tmp3}
    \initializationOperatorVector
    =
    \smoothCutoffDiscrete
    \initializationOperatorVector
    +
    (1-\smoothCutoffDiscrete) \initializationOperatorVector
    =
    \smoothCutoffDiscrete
    \projectorConsistency
    \initializationOperatorVector
    +
    \smoothCutoffDiscrete
    \projectorNonConsistency
    \initializationOperatorVector
    +
    (1-\smoothCutoffDiscrete) \initializationOperatorVector,
\end{equation}
where $\smoothCutoffDiscrete$ ensures that the terms involving $\projectorConsistency$ and $\projectorNonConsistency$ are well-defined.
By \eqref{eq:tmp3} and the triangle inequality, 
\begin{multline}
    \lVert
    \momentLetter_1^\indexTime
    -
    U^\indexTime
    \rVert_{\ell_\spaceStepOldNotation^p}
    =
    \lVert
    \transpose{\canonicalBasisVector{1}}
    \schemeOperator^{\star\indexTime}
    \star
    \transpose{(\initializationOperator_1, \dots, \initializationOperator_\numberVelocities)}
    \star 
    \averagingOperator
    \initialDatumCauchy
    -
    U^\indexTime
    \rVert_{\ell_\spaceStepOldNotation^p}
    =
    \lVert
        \transpose{\canonicalBasisVector{1}}
    \fourierTransformDiscrete^{-1}
    [
    \schemeOperatorFourier^\indexTime
    \initializationOperatorVector
    ]
    \star 
    \initialDatumDiscrete
    -
    U^\indexTime
    \rVert_{\ell_\spaceStepOldNotation^p}\\
    \leq
    \underbrace{
    \lVert
        \transpose{\canonicalBasisVector{1}}
    \fourierTransformDiscrete^{-1}
    [
        \smoothCutoffDiscrete
    \schemeOperatorFourier^\indexTime
    \projectorConsistency
    \initializationOperatorVector
    ]
    \star 
    \initialDatumDiscrete
    -
    \transpose{\canonicalBasisVector{1}}
    \fourierTransformDiscrete^{-1}
    [
    \smoothCutoffDiscrete
    \projectorConsistency
    \initializationOperatorVector
    ]
    \star 
    U^n
    \rVert_{\ell_\spaceStepOldNotation^p}}_{=a^\indexTime}
    +
    \underbrace{\lVert
    \transpose{\canonicalBasisVector{1}}
    \fourierTransformDiscrete^{-1}
    [
        \smoothCutoffDiscrete
    \schemeOperatorFourier^\indexTime
    \projectorNonConsistency
    \initializationOperatorVector
    ]
    \star 
    \initialDatumDiscrete
    \rVert_{\ell_\spaceStepOldNotation^p}}_{=b^\indexTime}\\
    +
    \underbrace{
    \lVert
    \transpose{\canonicalBasisVector{1}}
    \fourierTransformDiscrete^{-1}
    [
        (1-\smoothCutoffDiscrete) 
    \schemeOperatorFourier^\indexTime
    \initializationOperatorVector
    ]
    \star 
    \initialDatumDiscrete
    \rVert_{\ell_\spaceStepOldNotation^p}}_{=c^\indexTime}
    +
    \underbrace{
    \lVert
    \fourierTransformDiscrete^{-1}
    [
        \transpose{\canonicalBasisVector{1}}
    \smoothCutoffDiscrete
    \projectorConsistency
    \initializationOperatorVector
    ]
    \star 
    U^n
    -
    U^\indexTime
    \rVert_{\ell_\spaceStepOldNotation^p}}_{=d^\indexTime}.\label{eq:errorSplitting}
\end{multline}
We now estimate and discuss the terms $a^\indexTime$, $b^\indexTime$, $c^\indexTime$, and $d^\indexTime$.

\subsubsection{Estimation of $a^\indexTime$}
Preliminarily, note that $a^\indexTime
    =
    \lVert
        \transpose{\canonicalBasisVector{1}}
    \fourierTransformDiscrete^{-1}
    [
        \smoothCutoffDiscrete
    \eigenvalueConsistency^\indexTime
    \projectorConsistency
    \initializationOperatorVector
    ]
    \star 
    \initialDatumDiscrete
    -
    \transpose{\canonicalBasisVector{1}}
    \fourierTransformDiscrete^{-1}
    [
    \smoothCutoffDiscrete
    \projectorConsistency
    \initializationOperatorVector
    ]
    \star 
    U^n
    \rVert_{\ell_\spaceStepOldNotation^p}$, since $\schemeOperatorFourier^\indexTime\projectorConsistency = \eigenvalueConsistency^\indexTime\projectorConsistency$ within the support of $\smoothCutoffDiscrete$.
Let us consider the vector-valued sequence, a sort of \strong{local truncation error}, defined by
\begin{equation*}
    \matricial{\epsilon}^\indexTime
    :=
    \fourierTransformDiscrete^{-1}
    [
    \smoothCutoffDiscrete
    \eigenvalueConsistency
    \projectorConsistency
    \initializationOperatorVector
    ]
    \star 
    U^\indexTime
    -
    \fourierTransformDiscrete^{-1}
    [
    \smoothCutoffDiscrete
    \projectorConsistency
    \initializationOperatorVector
    ]
    \star 
    U^{\indexTime+1},
\end{equation*}
where we forced the exact solution, ``aligned'' along $\projectorConsistency
    \initializationOperatorVector$, into one step of the pseudo-scheme represented by $\eigenvalueConsistency$.
Since the problem is real-valued, we have 
\begin{equation*}
    \schemeOperatorFourier(-\frequency)
    =
    \overline{\schemeOperatorFourier(\frequency)}, 
    \qquad 
    \initializationOperatorVector(-\frequency)
    =
    \overline{\initializationOperatorVector(\frequency)},
    \qquad
    \eigenvalueConsistency(-\frequency)
    =
    \overline{\eigenvalueConsistency(\frequency)},
    \qquad 
    \projectorConsistency(-\frequency)
    =
    \overline{\projectorConsistency(\frequency)},
    \quad 
    \text{and}
    \quad
    \projectorNonConsistency(-\frequency)
    =
    \overline{\projectorNonConsistency(\frequency)}
\end{equation*}
in the support of the even function $\smoothCutoffDiscrete$.
As initial data are real-valued,  $\matricial{\epsilon}^\indexTime$ is real-valued, so it is possible to consider real-valued data in \Cref{ass:stabilityLp}.
We denote $ \matricial{\alpha}
    :=
    \fourierTransformDiscrete^{-1}
    [
    \smoothCutoffDiscrete
    \eigenvalueConsistency
    \projectorConsistency
    \initializationOperatorVector
    ]$ and $\matricial{\beta}
    :=
    \fourierTransformDiscrete^{-1}
    [
    \smoothCutoffDiscrete
    \projectorConsistency
    \initializationOperatorVector
    ]$.

It is elementary to prove that for every $\indexSpace, \indexFreeOne\in\relatives$:
\begin{equation}\label{eq:averageAndShift}
    (\averagingOperator\solutionCauchy)_{\indexSpace-\indexFreeOne}
    =
    (\averagingOperator\translationOperator{\indexFreeOne\spaceStepOldNotation}\solutionCauchy)_\indexSpace.
\end{equation}
For every $\indexSpace\in\relatives$, using \eqref{eq:averageAndShift} and the expression of the exact solution, we have 
\begin{align*}
    \matricial{\epsilon}^\indexTime_\indexSpace
    &=
    \sum_{\indexFreeOne\in\relatives}
    \matricial{\alpha}_{\indexFreeOne}
    U^{\indexTime}_{\indexSpace-\indexFreeOne}
    -
    \sum_{\indexFreeOne\in\relatives}
    \matricial{\beta}_{\indexFreeOne}
    U^{\indexTime + 1}_{\indexSpace-\indexFreeOne}
    =
    \sum_{\indexFreeOne\in\relatives}
    \matricial{\alpha}_{\indexFreeOne}
    (\averagingOperator\translationOperator{\indexFreeOne\spaceStepOldNotation}\solutionCauchy(\indexTime\timeStep, \cdot))_\indexSpace
    -
    \sum_{\indexFreeOne\in\relatives}
    \matricial{\beta}_{\indexFreeOne}
    (\averagingOperator\translationOperator{(\courantNumber + \indexFreeOne)\spaceStepOldNotation}\solutionCauchy(\indexTime\timeStep, \cdot))_\indexSpace\\
    &=
    \averagingOperator
    \Biggl [
\sum_{\indexFreeOne\in\relatives}
    \matricial{\alpha}_{\indexFreeOne}
    \translationOperator{\indexFreeOne\spaceStepOldNotation}\solutionCauchy(\indexTime\timeStep, \cdot)
    -
    \sum_{\indexFreeOne\in\relatives}
    \matricial{\beta}_{\indexFreeOne}
    \translationOperator{(\courantNumber + \indexFreeOne)\spaceStepOldNotation}\solutionCauchy(\indexTime\timeStep, \cdot)
    \Biggr ]_\indexSpace
\end{align*}
using the linearity of the extension of  $\averagingOperator$ to vector-valued functions.
This shows that 
\begin{equation}\label{eq:localtruncationerror}
    \matricial{\epsilon}^\indexTime
    =
    \averagingOperator
    \Biggl [
\sum_{\indexFreeOne\in\relatives}
    \matricial{\alpha}_{\indexFreeOne}
    \translationOperator{\indexFreeOne\spaceStepOldNotation}\solutionCauchy(\indexTime\timeStep, \cdot)
    -
    \sum_{\indexFreeOne\in\relatives}
    \matricial{\beta}_{\indexFreeOne}
    \translationOperator{(\courantNumber + \indexFreeOne)\spaceStepOldNotation}\solutionCauchy(\indexTime\timeStep, \cdot)
    \Biggr ].
\end{equation}
Now consider that, by \Cref{ass:bulkOrder},
\begin{equation*}
    \smoothCutoffDiscrete(\frequency)
    (
    \eigenvalueConsistency(\frequency)
    -
    \exactPropagator(\frequency)
    )
    \projectorConsistency(\frequency)
    \initializationOperatorVector(\frequency)
    =
    \sum_{\indexFreeOne\in\relatives}
    \matricial{\alpha}_{\indexFreeOne}
    e^{i\indexFreeOne\frequency}
    -
    \sum_{\indexFreeOne\in\relatives}
    \matricial{\beta}_{\indexFreeOne}
    e^{i(\courantNumber+\indexFreeOne)\frequency}
    =
    \bigO{\frequency^{\orderScheme + 1}},
\end{equation*}
with smooth left-hand side.
Differentiating it $\indexFreeTwo = 0, \dots, \orderScheme$ times and evaluating at $\frequency = 0$ provides, thanks to smoothness:
\begin{equation}\label{eq:consistencyMoments}
    \sum_{\indexFreeOne\in\relatives}
    \matricial{\alpha}_{\indexFreeOne}
    \indexFreeOne^\indexFreeTwo
    -
    \sum_{\indexFreeOne\in\relatives}
    \matricial{\beta}_{\indexFreeOne}
    (\courantNumber+\indexFreeOne)^\indexFreeTwo
    =
    \matricial{0}
    \qquad 
    \text{for}\quad
    \indexFreeTwo=0, \dots, \orderScheme.
\end{equation}
Indeed, the coefficients $\matricial{\alpha}_{\indexFreeOne}$ and $\matricial{\beta}_{\indexFreeOne}$ decay faster than any inverse power of $|\indexFreeOne|$, which can be seen by integrations by parts on their smooth periodic symbols.
Since we assume $\initialDatumCauchy\in W^{\orderScheme+1, p}(\reals)$, we have that $v := \solutionCauchy(\indexTime\timeStep, \cdot)\in W^{\orderScheme+1, p}(\reals)$.
Then, for almost every $\spaceVariable\in\reals$, by Taylor expansions
\begin{multline*}
    \Bigl ( 
    \sum_{\indexFreeOne\in\relatives}
    \matricial{\alpha}_{\indexFreeOne}
    \translationOperator{\indexFreeOne\spaceStepOldNotation}v
    -
    \sum_{\indexFreeOne\in\relatives}
    \matricial{\beta}_{\indexFreeOne}
    \translationOperator{(\courantNumber + \indexFreeOne)\spaceStepOldNotation}v
    \Bigr )(\spaceVariable)
    =
    \sum_{\indexFreeTwo = 0}^{\orderScheme}
    \frac{(-\spaceStepOldNotation)^\indexFreeTwo}{\indexFreeTwo!}
    v^{(\indexFreeTwo)}(\spaceVariable)
    \overbrace{\Bigl(
    \sum_{\indexFreeOne\in\relatives}
    \matricial{\alpha}_{\indexFreeOne}
    \indexFreeOne^\indexFreeTwo
    -
    \sum_{\indexFreeOne\in\relatives}
    \matricial{\beta}_{\indexFreeOne}
    (\courantNumber+\indexFreeOne)^\indexFreeTwo
    \Bigr )}^{=0\;\text{by \eqref{eq:consistencyMoments}}}\\
    +
    \spaceStepOldNotation^{\orderScheme+1}
    \Biggl ( 
    \sum_{\indexFreeOne\in\relatives}
    \matricial{\alpha}_{\indexFreeOne}
    \frac{(-\indexFreeOne)^{\orderScheme+1}}{\orderScheme!}
    \int_0^1
    (1-y)^\orderScheme
    v^{(\orderScheme+1)}
    (\spaceVariable-\indexFreeOne \spaceStepOldNotation y)
    \differential{y}
    \\-
    \sum_{\indexFreeOne\in\relatives}
    \matricial{\beta}_{\indexFreeOne}
    \frac{(-(\courantNumber+\indexFreeOne))^{\orderScheme+1}}{\orderScheme!}
    \int_0^1
    (1-y)^\orderScheme
    v^{(\orderScheme+1)}
    (\spaceVariable-(\courantNumber+\indexFreeOne) \spaceStepOldNotation y)
    \differential{y}
    \Biggr ).
\end{multline*}
Sums of the form $\sum_{\indexFreeOne\in\relatives}
    \matricial{\alpha}_{\indexFreeOne}
    {(-\indexFreeOne)^{\orderScheme+1}}$ are absolutely convergent for all $\orderScheme \in\naturals$ thanks to the smoothness of $\smoothCutoffDiscrete
    \eigenvalueConsistency
    \projectorConsistency
    \initializationOperatorVector$.
The generalization of \eqref{eq:averagingAndLP} to vector-valued sequences gives from \eqref{eq:localtruncationerror}:
\begin{equation*}
    \lVert
    \matricial{\epsilon}^\indexTime
    \rVert_{\ell^p_\spaceStepOldNotation}
    \leq 
    C
    \spaceStepOldNotation^{\orderScheme + 1}
    \lVert 
        \partial_{\spaceVariable}^{\orderScheme+1}
    \initialDatumCauchy
    \rVert_{L^p(\reals)}
    ,
\end{equation*}
where $C>0$ denotes a constant that depends on the scheme.
Everywhere below, $C$  denotes a positive constant that can change from line to line and may depend on the scheme/initialization.
Telescoping gives that $\fourierTransformDiscrete^{-1}
    [
        \smoothCutoffDiscrete
    \eigenvalueConsistency^\indexTime
    \projectorConsistency
    \initializationOperatorVector
    ]
    \star 
    \initialDatumDiscrete
    -
    \fourierTransformDiscrete^{-1}
    [
    \smoothCutoffDiscrete
    \projectorConsistency
    \initializationOperatorVector
    ]
    \star 
    U^n
    =
    \sum_{\indexFreeOne = 0}^{\indexTime - 1}
    \schemeOperator^{\star(\indexTime-1-\indexFreeOne)}
    \star 
    \matricial{\epsilon}^\indexFreeOne$, so \Cref{ass:stabilityLp} ensures that 
\begin{equation*}
    \lVert 
\fourierTransformDiscrete^{-1}
    [
        \smoothCutoffDiscrete
    \eigenvalueConsistency^\indexTime
    \projectorConsistency
    \initializationOperatorVector
    ]
    \star 
    \initialDatumDiscrete
    -
    \fourierTransformDiscrete^{-1}
    [
    \smoothCutoffDiscrete
    \projectorConsistency
    \initializationOperatorVector
    ]
    \star 
    U^n
    \rVert_{\ell^p_{\spaceStepOldNotation}(\relatives; \reals^{\numberVelocities})}
    \leq 
    C \indexTime 
    \spaceStepOldNotation^{\orderScheme + 1}
    \lVert 
        \partial_{\spaceVariable}^{\orderScheme+1}
    \initialDatumCauchy
    \rVert_{L^p(\reals)}
    =
    C (\indexTime 
    \timeStep)
    \spaceStepOldNotation^{\orderScheme}
    \lVert 
        \partial_{\spaceVariable}^{\orderScheme+1}
    \initialDatumCauchy
    \rVert_{L^p(\reals)}.
\end{equation*}
Keeping only the first component, we have shown that $a^{\indexTime}
    \leq 
    C (\indexTime 
    \timeStep)
    \spaceStepOldNotation^{\orderScheme}
    \lVert 
        \partial_{\spaceVariable}^{\orderScheme+1}
    \initialDatumCauchy
    \rVert_{L^p(\reals)}$.

\subsubsection{Estimation of $b^{\indexTime}$}\label{sec:estimationB}

Pick $\rho\in (0, 1)$ strictly larger than $\max_{\zeta\in\textnormal{sp}\,\schemeOperatorFourier(0)\smallsetminus\{1\}} |\zeta|\in [0, 1)$.
By possibly reducing $\eta$, we can assume that the circle of radius $\rho$ encloses all eigenvalues of $\schemeOperatorFourier(\frequency)$ but $\eigenvalueConsistency(\frequency)$ for $\frequency$ in the support of $\smoothCutoffDiscrete$.
Therefore 
\begin{equation*}
    \smoothCutoffDiscrete(\frequency)
    \schemeOperatorFourier(\frequency)^\indexTime
    \projectorNonConsistency(\frequency)
    =
    \frac{\smoothCutoffDiscrete(\frequency)}{2\pi i}
    \oint_{|\zeta|=\rho}
    \zeta^\indexTime
    (\zeta\identityMatrix{\numberVelocities}-\schemeOperatorFourier(\frequency))^{-1}
    \differential{\zeta}
\end{equation*}
By smoothness of $\schemeOperatorFourier$, we obtain that $\sup_{|\zeta|=\rho, |\frequency|<\eta}
    \lVert
    \partial_{\frequency}^{\indexFreeOne}
    (\zeta\identityMatrix{\numberVelocities}-\schemeOperatorFourier(\frequency))^{-1}
    \rVert
    \leq C$ for $\indexFreeOne = 0, 1, 2$.
This entails 
\begin{equation*}
    \sup_{\frequency}
    \lVert
        \partial_\frequency^{\indexFreeOne}
        (
    \smoothCutoffDiscrete(\frequency)
    \schemeOperatorFourier(\frequency)^\indexTime
    \projectorNonConsistency(\frequency)
        )
    \rVert
    \leq C\rho^\indexTime
    \qquad 
    \text{for}
    \quad
    \indexFreeOne = 0, 1, 2.
\end{equation*}
Let us abbreviate by $g^{\indexTime}
    =
    \transpose{\canonicalBasisVector{1}}
        \smoothCutoffDiscrete
    \schemeOperatorFourier^\indexTime
    \projectorNonConsistency
    \initializationOperatorVector$.
Therefore, $\lVert g^{\indexTime} \rVert_{L^\infty}\leq C \rho^\indexTime$, $\lVert (g^{\indexTime})' \rVert_{L^\infty}\leq C \rho^\indexTime$, and $\lVert (g^{\indexTime})'' \rVert_{L^\infty}\leq C \rho^\indexTime$.
We thus have 
\begin{equation*}
    |\fourierTransformDiscrete^{-1}[g^{\indexTime}]_0|\leq \lVert g^{\indexTime} \rVert_{L^\infty}\leq C \rho^\indexTime,
\end{equation*}
and for  $\indexFreeOne\neq 0$, two integrations by parts yield
\begin{equation*}
    \fourierTransformDiscrete^{-1}[g^{\indexTime}]_\indexFreeOne
    =
    -\frac{1}{2\pi\indexFreeOne^2}
    \int_{-\pi}^{\pi}
    (g^\indexTime)''(\frequency)e^{-i\indexFreeOne\frequency}
    \differential{\frequency}, 
    \qquad \text{thus}
    \qquad 
    |
    \fourierTransformDiscrete^{-1}[g^{\indexTime}]_\indexFreeOne
    |\leq \frac{C}{\indexFreeOne^2}\rho^\indexTime.
\end{equation*}
This gives $\lVert
        \fourierTransformDiscrete^{-1}[g^{\indexTime}]
    \rVert_{\ell^1}
    \leq C\rho^{\indexTime}$.
Using Young's inequality and \Cref{ass:stabilityLp}, eventually $b^{\indexTime}
    \leq C \rho^\indexTime
    \lVert
        \initialDatumCauchy
    \rVert_{L^p(\reals)}$.

\subsubsection{Estimation of $c^\indexTime$}\label{sec:estimationC}
By Young's inequality and \Cref{ass:stabilityLp}, $c^\indexTime
    \leq 
    C
    \lVert
        \fourierTransformDiscrete^{-1}[1-\smoothCutoffDiscrete]
        \star
        \initialDatumDiscrete
    \rVert_{\ell^p_\spaceStepOldNotation}$.
The estimation continues analogously to that of $a^\indexTime$: since the symbol $1-\smoothCutoffDiscrete$ identically vanishes in a neighborhood of $\frequency=0$, we obtain by differentiating its Fourier series that 
\begin{equation*}
    \sum_{\indexFreeOne\in\relatives}
    \indexFreeOne^\indexFreeTwo
     \fourierTransformDiscrete^{-1}[1-\smoothCutoffDiscrete]_\indexFreeOne
     =0
     \qquad
    \text{for}\quad 
    \indexFreeTwo = 0, \dots, \min(\orderScheme, \orderInitialization)-1,
\end{equation*} 
so using Taylor expansions, \eqref{eq:averagingAndLP}, and \Cref{ass:stabilityLp}, we obtain that $c^\indexTime
    \leq 
    C
    \spaceStepOldNotation^{\min(\orderScheme, \orderInitialization)}
    \lVert 
        \partial_{\spaceVariable}^{\min(\orderScheme, \orderInitialization)}
    \initialDatumCauchy
    \rVert_{L^p(\reals)}$.

\subsubsection{Estimation of $d^\indexTime$}

Since close to $\frequency=0$, we have that $\smoothCutoffDiscrete(\frequency) = 1$, we have here that $\transpose{\canonicalBasisVector{1}}
    \smoothCutoffDiscrete
    \projectorConsistency
    \initializationOperatorVector - 1
    =\transpose{\canonicalBasisVector{1}}
    \projectorConsistency
    \initializationOperatorVector - 1= \bigO{\frequency^{\orderInitialization}}$ by \Cref{ass:initialization}.
Proceeding as for $a^\indexTime$ and $c^\indexTime$, we gain
\begin{equation*}
    \sum_{\indexFreeOne\in\relatives}
    \indexFreeOne^{\indexFreeTwo}
    \fourierTransformDiscrete^{-1}[
    \transpose{\canonicalBasisVector{1}}    
    \smoothCutoffDiscrete
    \projectorConsistency
    \initializationOperatorVector - 1]_\indexFreeOne
    =
    0
    \qquad
    \text{for}
    \quad
    \indexFreeTwo = 0, \dots, \min(\orderScheme, \orderInitialization)-1.
\end{equation*}
This entails, with usual arguments, that $d^\indexTime
    \leq 
    C
    \spaceStepOldNotation^{\min(\orderScheme, \orderInitialization)}
    \lVert 
        \partial_{\spaceVariable}^{\min(\orderScheme, \orderInitialization)}
    \initialDatumCauchy
    \rVert_{L^p(\reals)}$.

\subsubsection{End of the proof of \Cref{thm:laxSmooth}}

Equation \eqref{eq:errorEstimateSmoothWithGeometric} follows from the estimates on $a^\indexTime$, $b^\indexTime$, $c^\indexTime$, and $d^\indexTime$.
Equation \eqref{eq:errorEstimateSmoothWithoutGeometric} is obtained by absorbing the geometric term into the remaining ones.

\subsubsection{Proof of \Cref{prop:laxKinetic}}

We need to further estimate the term $b^\indexTime$ in \eqref{eq:errorSplitting}.
Let the characteristic polynomial of $\schemeOperatorFourier(\frequency)$ be given by $\textnormal{det}(X\identityMatrix{\numberVelocities}-\schemeOperatorFourier(\frequency)) = (X-\eigenvalueConsistency(\frequency))R(\frequency, X)$ for $\frequency$ small enough.
Note that $R(\frequency, X)$ is a monic polynomial of degree $\numberVelocities - 1$ in $X$.
The Cayley-Hamilton theorem gives that $(\schemeOperatorFourier(\frequency)-\eigenvalueConsistency(\frequency)\identityMatrix{\numberVelocities})R(\frequency, \schemeOperatorFourier(\frequency)) = \zeroMatrix{\numberVelocities}$.
This means that $\textnormal{im}(R(\frequency, \schemeOperatorFourier(\frequency)))\subset \textnormal{ker}(\schemeOperatorFourier(\frequency)-\eigenvalueConsistency(\frequency)\identityMatrix{\numberVelocities}) = \textnormal{im}(\projectorConsistency(\frequency))$, therefore $\projectorNonConsistency(\frequency) R(\frequency, \schemeOperatorFourier(\frequency)) = \zeroMatrix{\numberVelocities}$.
Since $\projectorNonConsistency(\frequency)$ commutes with $\schemeOperatorFourier(\frequency)$, it does so with $R(\frequency, \schemeOperatorFourier(\frequency))$ (which contains combinations of powers of $\schemeOperatorFourier$ and the identity matrix), giving $R(\frequency, \schemeOperatorFourier(\frequency))\projectorNonConsistency(\frequency)  = \zeroMatrix{\numberVelocities}$.
Hypothesis \eqref{eq:smallKinetic} ensures that 
\begin{equation*}
    \transpose{\canonicalBasisVector{1}}
    \schemeOperatorFourier(\frequency)^\indexFreeOne
    \projectorNonConsistency(\frequency)
    \initializationOperatorVector(\frequency)
    =
    \bigO{\frequency^{\orderKinetic}}
    \qquad 
    \text{for}
    \quad
    \indexFreeOne = 0,\dots, \numberVelocities-2,
\end{equation*}
thus $R(\frequency, \schemeOperatorFourier(\frequency))\projectorNonConsistency(\frequency)  = \zeroMatrix{\numberVelocities}$ (coefficients in $R(\frequency, \schemeOperatorFourier(\frequency))$ are smooth for small $\frequency$) gives 
\begin{equation*}
    \transpose{\canonicalBasisVector{1}}
    \schemeOperatorFourier(\frequency)^\indexFreeOne
    \projectorNonConsistency(\frequency)
    \initializationOperatorVector(\frequency)
    =
    \bigO{\frequency^{\min(\orderKinetic, \orderScheme+1)}}
    \qquad 
    \text{for}
    \quad\indexFreeOne \in\naturals.
\end{equation*}
One sets, as in \Cref{sec:estimationB}, $g^{\indexTime}
    =
    \transpose{\canonicalBasisVector{1}}
        \smoothCutoffDiscrete
    \schemeOperatorFourier^\indexTime
    \projectorNonConsistency
    \initializationOperatorVector$, and bounds the maximum norms of its derivatives up to order $\min(\orderKinetic, \orderScheme+1)+2$ exactly as in \Cref{sec:estimationB} by terms proportional to $\rho^\indexTime$.
By the same procedure as \Cref{sec:estimationC}, we arrive at 
\begin{equation*}
    \sum_{\indexFreeOne\in\relatives}
    \indexFreeOne^{\indexFreeTwo}
    \fourierTransformDiscrete^{-1}[g^{\indexTime}]_\indexFreeOne
    =
    0 \qquad 
    \text{for}
    \quad
    \indexFreeTwo = 0, \dots,\min(\orderKinetic, \orderScheme+1)-1, 
\end{equation*}
thus $b^\indexTime
    \leq C
    \rho^\indexTime
    \spaceStepOldNotation^{\min(\orderKinetic, \orderScheme+1)}
    \lVert \partial_\spaceVariable^{\min(\orderKinetic, \orderScheme+1)}
    \initialDatumCauchy
    \rVert_{L^p}$.

\subsection{Proof of \Cref{thm:laxNonSmooth}}\label{sec:proofLaxNonSmooth}

We regularize the initial datum as in \cite{despres2008finite} and \cite[Section 2.2.2]{courtes2017analyse}.
Let $\varphi:\reals\to\reals$ be the function whose Fourier transform is $\smoothCutoff$, introduced in \Cref{sec:proofOfLax}.
For $\epsilon>0$, let $\varphi^{\epsilon}(\spaceVariable):= \frac{1}{\epsilon}\varphi(\spaceVariable/\epsilon)$ and the regularized initial datum 
\begin{equation*}
    \initialDatumCauchyRegularized
    :=
    \initialDatumCauchy
    * 
    \varphi^{\epsilon},
\end{equation*}
where $*$ denotes the convolution of functions.
We have the following.
\begin{lemma}\label{lemma:estimatesRegularized}
    Let $\initialDatumCauchy\in W^{\sigma, p}$ with $\sigma> 0$.
    Then, there exists a constant $C>0$ independent of $\epsilon$ such that 
    \begin{equation}\label{eq:approximationEllp}
        \lVert
            \initialDatumCauchy
            -
            \initialDatumCauchyRegularized
        \rVert_{L^p(\reals)}
        \leq C
        \epsilon^{\sigma}
        \lVert
            \initialDatumCauchy
        \rVert_{W^{\sigma, p}(\reals)}.
    \end{equation}
    Also, there exists a constant $C>0$ independent of $\epsilon$ such that 
    \begin{equation}\label{eq:Young}
        \lVert
            \initialDatumCauchyRegularized
        \rVert_{L^p(\reals)}
        \leq C
        \lVert
            \initialDatumCauchy
        \rVert_{L^{p}(\reals)}.
    \end{equation}
    Finally, for $m\in\naturals$, we have that there exists a constant $C>0$ independent of $\epsilon$ such that 
        \begin{equation}\label{eq:approximationDerivatives}
        \lVert
            \partial_{\spaceVariable}^{m}
            \initialDatumCauchyRegularized
        \rVert_{L^p(\reals)}
        \leq C
        \epsilon^{\min(\sigma-m, 0)}
        \lVert
            \initialDatumCauchy
        \rVert_{W^{\sigma, p}(\reals)}.
    \end{equation}
\end{lemma}
\begin{proof}[Proof of \Cref{lemma:estimatesRegularized}]
    Equation \eqref{eq:Young} is elementary by Young's inequality.

    Let $k\in\naturals$ such that $k<\sigma\leq k+1$.
    Denote the Taylor polynomial of $\initialDatumCauchy$ at $x$, evaluated at $x-y$, by
    \begin{equation*}
        P_k(x, -y)
        =
        \sum_{m=0}^k
        \frac{(-y)^m}{m!}
        \partial_\spaceVariable^m \initialDatumCauchy(\spaceVariable).
    \end{equation*}
    Using \cite[Theorem 1.2]{del2020estimates}, we obtain 
    \begin{equation}\label{eq:taylorRemEst}
        \lVert 
            \initialDatumCauchy(\cdot -y)
            -
            P_k(\cdot, -y)
        \rVert_{L^p}
        \leq C
        |y|^{\sigma}
         \lVert 
            \initialDatumCauchy
        \rVert_{W^{\sigma, p}}
    \end{equation}
    Since the Fourier transform of $\varphi$ is $\smoothCutoff$ which equals one close to zero, we have that $\int_\reals \varphi^{\epsilon}(\spaceVariable)\differential{\spaceVariable} = 1$ and that all its positive-order moments vanish.
    Therefore, integrating $P_k(x, -y)$ against $\varphi^{\epsilon}$ yields $\initialDatumCauchy(x)$, so
    \begin{align}
        \lVert
            \initialDatumCauchy
            -
            \initialDatumCauchyRegularized
        \rVert_{L^p(\reals)}
        &=
        \Bigl \lVert
        \int_{\reals}
        (P_k(\cdot, -y)
        -
        \initialDatumCauchy(\cdot-y))
        \varphi^{\epsilon}(y)
        \differential{y}
        \Bigr \rVert_{L^p}
        \leq
        \int_{\reals}
        \lVert
        P_k(\cdot, -y)
        -
        \initialDatumCauchy(\cdot-y)
        \rVert_{L^p}
        |\varphi^{\epsilon}(y)|
        \differential{y}\nonumber \\
        &\leq
        C
        \lVert 
            \initialDatumCauchy
        \rVert_{W^{\sigma, p}}
        \int_{\reals}
        |y|^{\sigma}
        |\varphi^{\epsilon}(y)|
        \differential{y}
        =
        C
        \lVert 
            \initialDatumCauchy
        \rVert_{W^{\sigma, p}}
        \epsilon^{\sigma}
        \int_\reals
        |y|^{\sigma}
        |\varphi(y)|
        \differential{y}
        \leq C
        \epsilon^{\sigma}
        \lVert 
            \initialDatumCauchy
        \rVert_{W^{\sigma, p}},\label{eq:mink}
    \end{align}
    with the first inequality due to Minkowski's integral inequality and the second one by \eqref{eq:taylorRemEst}.
    This is \eqref{eq:approximationEllp}.

    To prove \eqref{eq:approximationDerivatives}, first suppose that $m>\sigma$.
    This also gives that $m>k$.
    An integration by parts provides
    \begin{equation*}
        \int_\reals
        \partial_y^m
        \varphi^{\epsilon}(y)
        P_k(x, -y)
        \differential{y}
        =
        (-1)^m
        \int_\reals
        \varphi^{\epsilon}(y)
        \partial_y^m
        P_k(x, -y)
        \differential{y}
        = 0
    \end{equation*}
    since $m>k$, so that analogously to \eqref{eq:mink}:
    \begin{equation*}
        \lVert
            \partial_{\spaceVariable}^{m}
            \initialDatumCauchyRegularized
        \rVert_{L^p(\reals)}
        =
        \Bigl \lVert
        \int_{\reals}
        (P_k(\cdot, -y)
        -
        \initialDatumCauchy(\cdot-y))
        \partial_y^m
        \varphi^{\epsilon}(y)
        \differential{y}
        \Bigr \rVert_{L^p}
        \leq 
        C
        \epsilon^{\sigma-m}
         \lVert
            \initialDatumCauchy
        \rVert_{W^{\sigma, p}}.
    \end{equation*}
    For $m\leq \sigma$, Young's inequality applied to $\partial_x^m\initialDatumCauchyRegularized = \varphi^{\epsilon} * \partial_x^m\initialDatumCauchy$, gives \eqref{eq:approximationDerivatives}.
\end{proof}



Let us denote by $\momentLetter_1^{\indexTime, \epsilon}$ the first component of the numerical solution obtained using $\initialDatumDiscreteRegularized := \averagingOperator\initialDatumCauchyRegularized$ as initial datum.
Indeed, $\momentLetter_1^{\indexTime, \epsilon}=\transpose{\canonicalBasisVector{1}}\schemeOperator^{\star\indexTime}\star\transpose{(\initializationOperator_1, \dots, \initializationOperator_{\numberVelocities})}\star \initialDatumDiscreteRegularized $.
The exact solution of \eqref{eq:targetPDE} starting from $\initialDatumCauchyRegularized$ is denoted $\solutionCauchy^{\epsilon} = \translationOperator{\transportVelocity\timeVariable}\initialDatumCauchyRegularized$.
We write 
\begin{equation*}
    \lVert
        \momentLetter_1^{\indexTime}
        -
        \averagingOperator
        \solutionCauchy(\indexTime\timeStep, \cdot)
        \rVert_{\ell^p_\spaceStepOldNotation}
        \leq 
    \lVert
        \momentLetter_1^{\indexTime}
        -
        \momentLetter_1^{\indexTime, \epsilon}
        \rVert_{\ell^p_\spaceStepOldNotation}
    +
    \lVert
        \momentLetter_1^{\indexTime, \epsilon}
        -
        \averagingOperator
        \solutionCauchy^{\epsilon}(\indexTime\timeStep, \cdot)
        \rVert_{\ell^p_\spaceStepOldNotation}
    +
    \lVert
        \averagingOperator
        \solutionCauchy^{\epsilon}(\indexTime\timeStep, \cdot)
        -
        \averagingOperator
        \solutionCauchy(\indexTime\timeStep, \cdot)
        \rVert_{\ell^p_\spaceStepOldNotation}.
\end{equation*}
By \Cref{ass:stabilityLp}, \eqref{eq:averagingAndLP}, and \eqref{eq:approximationEllp}, we obtain, absorbing the impact of the initialization operators into the constant, $\lVert
        \momentLetter_1^{\indexTime}
        -
        \momentLetter_1^{\indexTime, \epsilon}
        \rVert_{\ell^p_\spaceStepOldNotation}\leq C\epsilon^{\sigma}
        \lVert
            \initialDatumCauchy
        \rVert_{W^{\sigma, p}(\reals)}$.
By \eqref{eq:averagingAndLP} and \eqref{eq:approximationEllp}, using that transport preserves $L^p$ norms, we gain $\lVert
        \averagingOperator
        \solutionCauchy^{\epsilon}(\indexTime\timeStep, \cdot)
        -
        \averagingOperator
        \solutionCauchy(\indexTime\timeStep, \cdot)
        \rVert_{\ell^p_\spaceStepOldNotation}
        \leq C\epsilon^{\sigma}
        \lVert
            \initialDatumCauchy
        \rVert_{W^{\sigma, p}(\reals)}$.
For the middle term, we can apply \eqref{eq:errorEstimateSmoothWithGeometric} from \Cref{thm:laxSmooth} to obtain
\begin{multline*}
        \lVert
        \momentLetter_1^{\indexTime, \epsilon}
        -
        \averagingOperator
        \solutionCauchy^{\epsilon}(\indexTime\timeStep, \cdot)
        \rVert_{\ell^p_\spaceStepOldNotation}
        \leq 
        C\Bigl (
        \spaceStepOldNotation^{\min(\orderInitialization, \orderScheme)}
        \lVert
            \partial_\spaceVariable^{\min(\orderInitialization, \orderScheme)}
            \initialDatumCauchyRegularized
        \rVert_{L^p}
        +
        (
        \indexTime\timeStep)
        \spaceStepOldNotation^{\orderScheme}
        \lVert
            \partial_\spaceVariable^{\orderScheme+1}
            \initialDatumCauchyRegularized
        \rVert_{L^p}
        +
        \rho^\indexTime
        \lVert
            \initialDatumCauchyRegularized
        \rVert_{L^p}
        \Bigr )\\
        \leq 
        C\Bigl (
        \spaceStepOldNotation^{\min(\orderInitialization, \orderScheme)}
        \epsilon^{\min(\sigma-\min(\orderInitialization, \orderScheme), 0)}
        \lVert
            \initialDatumCauchy
        \rVert_{W^{\sigma, p}}
        +
        (
        \indexTime\timeStep)
        \spaceStepOldNotation^{\orderScheme}
        \epsilon^{\sigma-\orderScheme-1}
        \lVert
            \initialDatumCauchy
        \rVert_{W^{\sigma, p}}
        +
        \rho^\indexTime
        \lVert
            \initialDatumCauchy
        \rVert_{L^p}
        \Bigr ),
    \end{multline*}
    where the second inequality comes from \eqref{eq:approximationDerivatives} and \eqref{eq:Young}, changing constants.
    This overall yields 
    \begin{equation*}
        \lVert
        \momentLetter_1^{\indexTime}
        -
        \averagingOperator
        \solutionCauchy(\indexTime\timeStep, \cdot)
        \rVert_{\ell^p_\spaceStepOldNotation}
        \leq
        C\Bigl (
            \Bigl ( 
            \epsilon^{\sigma}
        +
        \spaceStepOldNotation^{\min(\orderInitialization, \orderScheme)}
        \epsilon^{\min(\sigma-\min(\orderInitialization, \orderScheme), 0)}
        +
        (
        \indexTime\timeStep)
        \spaceStepOldNotation^{\orderScheme}
        \epsilon^{\sigma-\orderScheme-1}
        \Bigr )
        \lVert
            \initialDatumCauchy
        \rVert_{W^{\sigma, p}}
        +
        \rho^\indexTime
        \lVert
            \initialDatumCauchy
        \rVert_{L^p}
        \Bigr ).
    \end{equation*}
    To select $\epsilon$, we balance $\epsilon^{\sigma}$ with $\spaceStepOldNotation^{\orderScheme}
        \epsilon^{\sigma-\orderScheme-1}$, obtaining $\epsilon=
        \spaceStepOldNotation^{\frac{\orderScheme}{\orderScheme+1}}$.
        Since $\spaceStepOldNotation\leq \epsilon=
        \spaceStepOldNotation^{\frac{\orderScheme}{\orderScheme+1}}$, we obtain that  $\spaceStepOldNotation^{\min(\orderInitialization, \orderScheme)}
        \epsilon^{\min(\sigma-\min(\orderInitialization, \orderScheme), 0)}\leq   \spaceStepOldNotation^{\min(\orderInitialization, \orderScheme, \sigma)} $.
We finally obtain \eqref{eq:errorEstimateNonSmoothWithGeometric}.

\section{Long-time behavior of Green functions and numerical solutions, and sufficient conditions for $\ell^p$ stability}\label{sec:longTimeGreenAndStability}

We now clarify how to practically ascertain the $\ell^p$ stability of vectorial numerical schemes.
In doing so, we provide precise estimates for the long-time behavior of Green functions and wave-packets.

We start by quantifying that, under the spectral \Cref{ass:stabilityAndContactPoints}, no ``wave'' carried by a symbol touching $\unitCircle$ can go faster than what is prescribed by the \strong{domain of dependence}, yielding a sort of Courant-Friedrichs-Lewy (CFL) condition.
This is also connected with Bernstein-type inequalities for trigonometric polynomials, see \cite{strang1962trigonometric, queffelec2019bernstein}, and generalizes \cite[Lemma 3.1]{coulombel2022generalized} to the vectorial case without supposing that the scheme behaves dissipatively (see \Cref{ass:thomeeTaylorExpansion} below).
A proof is given in \Cref{sec:proofprop:CFL}.
\begin{proposition}[Domain of dependence]\label{prop:CFL}
    Let \Cref{ass:stabilityAndContactPoints} be fulfilled.
    Moreover, for every $\indexContactPoints = 1, \dots, \numberOfContactPoints$, denote  $\driftVelocity_{\indexContactPoints}\in \reals$, a ``drift'' or ``group'' velocity, such that 
    \begin{equation}
        \eigenvalueFunctionTangency_{\indexContactPoints}(\tangency{\fourierShift}_{\indexContactPoints}e^{i\frequency})
        =
        \tangency{\timeShiftOperator}_{\indexContactPoints}
        \exp
        \bigl ( 
            i\driftVelocity_{\indexContactPoints}\frequency
            +\bigO{\frequency^{2}}
        \bigr )
        \qquad \text{as}
        \quad
        \frequency\to 0.
    \end{equation}
    Then
    \begin{equation}\label{eq:domainOFDep}
        -\stencilRight
        <
        \driftVelocity_\indexContactPoints
        <
        \stencilLeft \qquad 
        \text{for}
        \quad
        \indexContactPoints=1, \dots, \numberOfContactPoints.
    \end{equation}
\end{proposition}

\begin{assumption}[Dissipativity at the contact points]\label{ass:thomeeTaylorExpansion}
    \Cref{ass:stabilityAndContactPoints} is fulfilled.
    Moreover, for every $\indexContactPoints = 1, \dots, \numberOfContactPoints$, there exist
    \begin{itemize}
        \item $\driftVelocity_{\indexContactPoints}\in \reals$, a ``drift'' or ``group'' velocity;  
        \item $\dissipationCoefficient_{\indexContactPoints}\in\complex$ such that $\realPart{\dissipationCoefficient_{\indexContactPoints}}>0$, a ``dissipation'' coefficient; and
        \item $\dissipationOrder_{\indexContactPoints}\in\naturalsWithoutZero$, a ``dissipation'' order, 
    \end{itemize} 
    such that
    \begin{equation}\label{eq:taylorExpansionOnTangencyPoint}
        \eigenvalueFunctionTangency_{\indexContactPoints}(\tangency{\fourierShift}_{\indexContactPoints}e^{i\frequency})
        =
        \tangency{\timeShiftOperator}_{\indexContactPoints}
        \exp
        \Bigl ( 
            i\driftVelocity_{\indexContactPoints}\frequency
            -\dissipationCoefficient_{\indexContactPoints}\frequency^{2\dissipationOrder_{\indexContactPoints}}
            +\bigO{\frequency^{2\dissipationOrder_{\indexContactPoints}+1}}
        \Bigr )
        \qquad \text{as}
        \quad
        \frequency\to 0.
    \end{equation}
\end{assumption}

\subsection{Long-time behavior of Green functions}

We now adapt \cite[Theorem 4]{coulombel2024local} to vectorial iterations, retaining only the leading terms.
\begin{theorem}\label{thm:oulombelFaye}
    Let Assumptions \ref{ass:stabilityAndContactPoints} and \ref{ass:thomeeTaylorExpansion} hold.
    For every $\indexContactPoints = 1, \dots, \numberOfContactPoints$ and every $u, v = 1, \dots, \numberVelocities$, write
    \begin{itemize}
        \item $\amplitudeProjector_{\indexContactPoints, uv} \in \complex$, an ``amplitude''; 
        \item the order of differentiation
        \begin{equation*}
            \orderDerivativeProjector_{\indexContactPoints, uv}:=
            \begin{cases}
            \orderOfVanishing (\transpose{\canonicalBasisVector{u}}\,
        \projector_{\indexContactPoints}
    (\tangency{\fourierShift}_{\indexContactPoints}  e^{i\cdot})
    \,
    \canonicalBasisVector{v}), \qquad &\text{if finite}, \\
    0, \qquad &\text{otherwise},
            \end{cases}
        \end{equation*}
    \end{itemize}
    such that 
    \begin{equation}\label{eq:taylorProjector}
        \transpose{\canonicalBasisVector{u}}\,
        \projector_{\indexContactPoints}
    (\tangency{\fourierShift}_{\indexContactPoints}  e^{i\frequency})
    \,
    \canonicalBasisVector{v}
    =
    \amplitudeProjector_{\indexContactPoints, uv}
    (-i\frequency)^{\orderDerivativeProjector_{\indexContactPoints, uv}}
    +
    \bigO{\frequency^{\orderDerivativeProjector_{\indexContactPoints, uv}+1}}
    \qquad \text{as}
        \quad
        \frequency\to 0.
    \end{equation}
    Whenever $\transpose{\canonicalBasisVector{u}}\,
        \projector_{\indexContactPoints}
    (\tangency{\fourierShift}_{\indexContactPoints}  e^{i\frequency})
    \,
    \canonicalBasisVector{v} \equiv 0$ in a neighborhood of zero, we conventionally take $\orderDerivativeProjector_{\indexContactPoints, uv} = 0$ and $\amplitudeProjector_{\indexContactPoints, uv} = 0$.

    Let $u, v = 1, \dots, \numberVelocities$.
    Then, there exist two constants $c, C>0$ such that for every $\indexTime\in\naturalsWithoutZero$ and $\indexSpace\in\relatives$:
    \begin{multline*}
        \Biggl |
        \transpose{\canonicalBasisVector{u}}\,
    (\vectorial{E}^{\star \indexTime})_{\indexSpace}
    \,
    \canonicalBasisVector{v}
    -
    \sum_{\indexContactPoints=1}^{\numberOfContactPoints}
    \amplitudeProjector_{\indexContactPoints, uv}
    \frac{(\tangency{\timeShiftOperator}_{\indexContactPoints})^{\indexTime}(\tangency{\fourierShift}_{\indexContactPoints})^{-\indexSpace}}{\indexTime^{(1+\orderDerivativeProjector_{\indexContactPoints, uv})/(2\dissipationOrder_{\indexContactPoints})}}
    \frac{\differential{}^{\orderDerivativeProjector_{\indexContactPoints, uv}}H^{\dissipationCoefficient_{\indexContactPoints}}_{2\dissipationOrder_{\indexContactPoints}}}{\differential{x}^{\orderDerivativeProjector_{\indexContactPoints, uv}}}
    \Bigl (
        \frac{\indexSpace-\driftVelocity_{\indexContactPoints}\indexTime}{\indexTime^{1/(2\dissipationOrder_{\indexContactPoints})}}
    \Bigr )
    \Biggr |\\
    \leq 
    C
    \sum_{\indexContactPoints=1}^{\numberOfContactPoints}
    \frac{1}{\indexTime^{(2+\orderDerivativeProjector_{\indexContactPoints, uv})/(2\dissipationOrder_{\indexContactPoints})}}
    \exp
    \Biggl ( 
    -c
    \Bigl ( 
    \frac{|\indexSpace-\driftVelocity_{\indexContactPoints}\indexTime|}{\indexTime^{1/(2\dissipationOrder_{\indexContactPoints})}}
    \Bigr )^{\frac{2\dissipationOrder_{\indexContactPoints}}{2\dissipationOrder_{\indexContactPoints}-1}}
    \Biggr ),
    \end{multline*}
    where 
    \begin{equation*}
        H_{2\mu}^{\beta}(x)
        :=
        \frac{1}{2\pi}
        \int_{-\infty}^{+\infty}
        e^{-i x \frequency}
        e^{-\beta\frequency^{2\mu}}
        \differential{\frequency}.
    \end{equation*}
\end{theorem}

\subsection{Long-time behavior of wave packets}\label{sec:longTimeWavePackets}

As pointed out by \cite{coulombel2024local}, \Cref{thm:oulombelFaye} gives a more rigorous justification of the fact that \strong{modified equations} \cite{warming1974modified} describe the behavior of numerical schemes, since \eqref{eq:modifiedEquation} involves the fundamental solution of some parabolic equation.
We formally show below that \Cref{thm:oulombelFaye} justifies the generalization of the modified equations introduced in \cite[Section 5.8]{morton2005numerical} and \cite{li2009local}, see also \cite[Section 5.3]{strikwerda2004finite}, which boils down to using the ansatz $\timeShiftOperator^\indexTime \fourierShift^\indexSpace \mathscr{E}(\indexTime\timeStep, \indexSpace\spaceStep)$ with $\timeShiftOperator, \fourierShift\in\unitCircle$ and smooth $\mathscr{E}$ into the numerical scheme.

Select a tangency point indexed by $\indexContactPoints=1, \dots, \numberOfContactPoints$, a component $v = 1, \dots, \numberVelocities$, and the following wave-packet initial datum:
\begin{equation*}
    \vectorial{\momentLetter}^0_\indexSpace
    =
    \cos( \textnormal{arg}(\tangency{\fourierShift}_{\indexContactPoints}) 
    \,\indexSpace)
    \mathscr{E}(\epsilon 
    \,\indexSpace)
    \canonicalBasisVector{v}, 
\end{equation*}
with $0<\epsilon\ll 1$ and $\mathscr{E}$ a real-valued function with smooth Fourier transform.
Here, $\cos( \textnormal{arg}(\tangency{\fourierShift}_{\indexContactPoints})\,\indexSpace)$ represents a \strong{carrier} (or a monochromatic wave in space, which could oscillate at the grid-scale), whereas $\mathscr{E}$ is an \strong{envelope}, so $\mathscr{E}(\epsilon \indexSpace)$ varies over $\bigO{1/\epsilon}$ lattice cells.
Assuming here that the scheme has real coefficients, Green functions are real-valued, and for a component $u = 1, \dots, \numberVelocities$, by \Cref{thm:oulombelFaye},
\begin{align}
    \transpose{\canonicalBasisVector{u}}
    \vectorial{\momentLetter}^\indexTime_\indexSpace
    &=
    \realPartWord
    \Biggl ( 
    \sum_{\indexFreeOne \in\relatives}
    \transpose{\canonicalBasisVector{u}}\,
    (\vectorial{\schemeOperator}^{\star \indexTime})_{\indexSpace - \indexFreeOne}
    \,
    \canonicalBasisVector{v}
    (\tangency{\fourierShift}_{\indexContactPoints})^{-\indexFreeOne}
    \mathscr{E}(\epsilon 
    \,\indexFreeOne)
    \Biggr )\nonumber\\
    &\approx
    \realPartWord
    \Biggl ( 
    \amplitudeProjector_{\indexContactPoints, uv}
    \frac{(\tangency{\timeShiftOperator}_{\indexContactPoints})^{\indexTime}(\tangency{\fourierShift}_{\indexContactPoints})^{-\indexSpace}}{\indexTime^{(1+\orderDerivativeProjector_{\indexContactPoints, uv})/(2\dissipationOrder_{\indexContactPoints})}}
    \sum_{\indexFreeOne \in\relatives}
    \frac{\differential{}^{\orderDerivativeProjector_{\indexContactPoints, uv}}H^{\dissipationCoefficient_{\indexContactPoints}}_{2\dissipationOrder_{\indexContactPoints}}}{\differential{x}^{\orderDerivativeProjector_{\indexContactPoints, uv}}}
    \Bigl (
        \frac{\indexSpace-\driftVelocity_{\indexContactPoints}\indexTime - \indexFreeOne}{\indexTime^{1/(2\dissipationOrder_{\indexContactPoints})}}
    \Bigr )
    \mathscr{E}(\epsilon 
    \,\indexFreeOne)
    \Biggr ),\label{eq:tmp2}
\end{align}
where we do not wish to make  the $\approx$ sign precise.
By \Cref{ass:stabilityAndContactPoints}, only the $\indexContactPoints$-th term in the leading order contribution from \Cref{thm:oulombelFaye} matters---as the initial datum is centered around its spatial frequency.
We introduce the rescaled moving coordinate $X$ and the rescaled time $T$ given by 
\begin{equation*}
    X
    :=
    \epsilon
    (\indexSpace-\driftVelocity_{\indexContactPoints}\indexTime), 
    \qquad
    T := \epsilon^{2\dissipationOrder_{\indexContactPoints}}
    \indexTime, 
    \qquad\text{and}\qquad
    K_T(X)
    :=
    \frac{1}{T^{1/(2\dissipationOrder_{\indexContactPoints})}}
    H^{\dissipationCoefficient_{\indexContactPoints}}_{2\dissipationOrder_{\indexContactPoints}}
    \Bigl ( \frac{X}{T^{1/(2\dissipationOrder_{\indexContactPoints})}}\Bigr ).
\end{equation*}
With this coordinates, \eqref{eq:tmp2} becomes
\begin{equation*}
    \transpose{\canonicalBasisVector{u}}
    \vectorial{\momentLetter}^\indexTime_\indexSpace
    \approx
    \realPartWord
    \Bigl ( 
    \amplitudeProjector_{\indexContactPoints, uv}
    {(\tangency{\timeShiftOperator}_{\indexContactPoints})^{\indexTime}(\tangency{\fourierShift}_{\indexContactPoints})^{-\indexSpace}}
    \epsilon^{\orderDerivativeProjector_{\indexContactPoints, uv}}
    \sum_{\indexFreeOne \in\relatives}
    \epsilon
    \,
    K_T^{(\orderDerivativeProjector_{\indexContactPoints, uv})}
    (X-\epsilon\, \indexFreeOne)
    \mathscr{E}(\epsilon 
    \,\indexFreeOne)
    \Bigr ).
\end{equation*}
The sum above is a Riemann sum with interval size $\epsilon$, so if $T$ is of order one (long-time limit), we get
\begin{equation*}
    \transpose{\canonicalBasisVector{u}}
    \vectorial{\momentLetter}^\indexTime_\indexSpace
    \approx
    \epsilon^{\orderDerivativeProjector_{\indexContactPoints, uv}}
    \realPartWord
    \Bigl ( 
    \amplitudeProjector_{\indexContactPoints, uv}
    {(\tangency{\timeShiftOperator}_{\indexContactPoints})^{\indexTime}(\tangency{\fourierShift}_{\indexContactPoints})^{-\indexSpace}}
    (
    K_T^{(\orderDerivativeProjector_{\indexContactPoints, uv})}
    * \mathscr{E})(X)
    \Bigr )
    =
    \epsilon^{\orderDerivativeProjector_{\indexContactPoints, uv}}
    \realPartWord
    \bigl ( 
    \amplitudeProjector_{\indexContactPoints, uv}
    {(\tangency{\timeShiftOperator}_{\indexContactPoints})^{\indexTime}(\tangency{\fourierShift}_{\indexContactPoints})^{-\indexSpace}}
    \mathscr{E}_{\indexContactPoints, uv}(T, X)
    \bigr ),
\end{equation*}
where $\mathscr{E}_{\indexContactPoints, uv}$ satisfies the effective Cauchy problem
\begin{align}
        &\partial_T \mathscr{E}_{\indexContactPoints, uv}(T, X)
        +
        \dissipationCoefficient_\indexContactPoints
        (-\partial_{XX})^{\dissipationOrder_\indexContactPoints}
        \mathscr{E}_{\indexContactPoints, uv}(T, X) = 0, \label{eq:modifiedEquation}\\
        &\mathscr{E}_{\indexContactPoints, uv}(0, X) = 
        \mathscr{E}^{(\orderDerivativeProjector_{\indexContactPoints, uv})}(X).
\end{align}
This means that, in the long-time limit, the discrete solution is well-approximated by a carrier times an envelope that, in a frame of reference moving at a \strong{group velocity} $\driftVelocity_\indexContactPoints$, satisfies the equivalent \strong{linear parabolic equation} \eqref{eq:modifiedEquation}.

\subsection{Sufficient conditions for $\ell^p$ stability}

We now use \Cref{thm:oulombelFaye} to derive a sufficient condition for $\ell^p$ stability.
The crucial observation is that Young's inequality entails, using \eqref{eq:schemeIteratedConvolution}, that 
\begin{equation*}
    \lVert
    \vectorial{\momentLetter}^{\indexTime}
    \rVert_{\ell^p}
    \leq
    \lVert
    \schemeOperator^{\star\indexTime}
    \rVert_{\ell^1}
    \lVert
    \vectorial{\momentLetter}^{0}
    \rVert_{\ell^p}
    \qquad 
    \text{for}
    \quad 1\leq p\leq \infty.
\end{equation*}
If we manage to prove that there exists a constant $C>0$ such that $\lVert \schemeOperator^{\star\indexTime} \rVert_{\ell^1}\leq C$ for all $\indexTime\in\naturals$, we obtain the stability of the scheme for any $\ell^p$ norm with $1\leq p\leq \infty$.
We prove this bound in \Cref{app:cor:ellPStab}.
\begin{corollary}\label{cor:ellPStab}
    Let \Cref{ass:stabilityAndContactPoints} and \ref{ass:thomeeTaylorExpansion} hold.
    Then, there exists $C>0$ such that $\lVert \schemeOperator^{\star\indexTime} \rVert_{\ell^1}\leq C$ for all $\indexTime\in\naturals$.
    Therefore, the scheme is stable in $\ell^p$ for every $p\in[1, +\infty]$.
\end{corollary}

\subsection{Proof of \Cref{prop:CFL}}\label{sec:proofprop:CFL}

\begin{lemma}\label{lemma:maximumPrinciple}
    Let $\matricial{A}:\closedUnitDisk\to\matrixSpace{\numberVelocities}{\complex}$ be continuous on $\closedUnitDisk$ and holomorphic in $\unitDisk$.
    Then 
    \begin{equation*}
        \max_{\fourierShift\in\closedUnitDisk}
        \rho(\matricial{A}(\fourierShift))
        =
        \max_{\fourierShift\in\unitCircle}
        \rho(\matricial{A}(\fourierShift)),
    \end{equation*}
    where $\rho$ denotes the spectral radius.
\end{lemma}
\begin{proof}[Proof of \Cref{lemma:maximumPrinciple}]
    By \cite{vesentini68} (see also \cite[Theorem 2]{mathieu2013interplay}), the map $\unitDisk\ni \fourierShift\mapsto \rho(\matricial{A}(\fourierShift))$ is sub-harmonic on $\unitDisk$.
    As $\vectorial{A}$ is continuous on $\closedUnitDisk$ and the spectral radius is continuous on $\matrixSpace{\numberVelocities}{\complex}$, the maximum principle of sub-harmonic functions yields the claim.
\end{proof}
\begin{lemma}\label{lemma:signDerivative}
    Let $f$ be holomorphic in a neighborhood of $0$ and such that $f(0) = 1$. Assume that for some $\epsilon>0$, we have 
    \begin{equation*}
        |
        f(s)
        |\leq 1
        \qquad 
        \text{for}
        \qquad
        |s|<\epsilon
        \quad \text{and}\quad 
        \realPart{s}<0.
    \end{equation*}
    Then, either $f\equiv 1$ in a neighborhood of $0$, or $f'(0)>0$.
\end{lemma}
\begin{proof}[Proof of \Cref{lemma:signDerivative}]
    Assume that $f$ is non-constant. 
    By the maximum modulus principle, we obtain 
    \begin{equation*}
        |
        f(s)
        |< 1 
        \qquad 
        \text{for}
        \qquad
        |s|<\epsilon
        \quad \text{and}\quad 
        \realPart{s}<0.
    \end{equation*}
    Therefore, 
    \begin{equation}\label{eq:tmp4}
        \realPart{f(s)}
        <
        1 = f(0)
        =
        \realPart{f(0)}
        \qquad 
        \text{for}
        \qquad
        |s|<\epsilon
        \quad \text{and}\quad 
        \realPart{s}<0.
    \end{equation}
    By holomorphy, the function $\realPart{f}$ is harmonic  close to $0$.
    We can use \cite[Lemma 3.4]{gilbarg2001strong}, since with their notations $ \Omega = \{(x, y)\in\reals^2\; :\; \sqrt{x^2+y^2}<\epsilon
        \; \text{and}\; 
        x<0 \}$, the point $(0, 0)\in \partial\Omega$, assumption (i) is fulfilled since $\realPart{f}$ is continuous at $s=0$, assumption (ii) is \eqref{eq:tmp4}, and assumption (iii) is met.
    This gives 
    \begin{equation}\label{eq:tmp5}
        \partial_{\realPart{s}}\realPart{f}(0) >0.
    \end{equation}
    On the other hand, for $y\in\reals$ sufficiently close to zero, we have $\realPart{f}(i y)\leq 1$, thus the function $\reals\ni y \mapsto \realPart{f}(i y)$ has a local maximum at $y=0$, thus 
    \begin{equation}\label{eq:tmp6}
        \partial_{\imagPart{s}}\realPart{f}(0) =0.
    \end{equation}
    By the Cauchy-Riemann equations, we obtain
    \begin{equation*}
        f'(0)
        =
        \partial_{\realPart{s}}
        \realPart{f}(0)
        +
        i
        \partial_{\realPart{s}}
        \imagPart{f}(0)
        =
        \partial_{\realPart{s}}
        \realPart{f}(0)
        -
        i
        \partial_{\imagPart{s}}
        \realPart{f}(0),
    \end{equation*}
    therefore \eqref{eq:tmp5} and \eqref{eq:tmp6} provide $f'(0)>0$.
    This ends the proof, as the case of constant $f$ gives $f\equiv 1$.
\end{proof}

The proof is quite similar to the one of \cite[Lemma 3.1]{coulombel2022generalized}.
We introduce the matrix polynomials
\begin{equation*}
    \matricial{A}_{{R}}
    (\fourierShift)
    :=
    \fourierShift^{\stencilRight}
    \fourierTransformed{\schemeOperator}
    (\fourierShift)
    =
    \sum_{\indexFreeOne = -\stencilRight}^{\stencilLeft}
    \schemeOperator_{\indexFreeOne}
    \fourierShift^{\indexFreeOne+\stencilRight}
    \qquad \text{and}
    \qquad 
    \matricial{A}_{{L}}
    (\fourierShift)
    :=
    \fourierShift^{\stencilLeft}
    \fourierTransformed{\schemeOperator}
    (\fourierShift^{-1})
    =
    \sum_{\indexFreeOne = -\stencilRight}^{\stencilLeft}
    \schemeOperator_{\indexFreeOne}
    \fourierShift^{-\indexFreeOne + \stencilLeft}.
\end{equation*}
Let us prove one bound in \eqref{eq:domainOFDep} using $\matricial{A}_{{R}}$, as the other one is obtained analogously from $\matricial{A}_{{L}}$.
For $\fourierShift\in\unitCircle$, $\rho(\matricial{A}_{{R}}
    (\fourierShift)) = \rho(\fourierTransformed{\schemeOperator}(\fourierShift))\leq 1$, thanks to \Cref{ass:stabilityAndContactPoints}.
So \Cref{lemma:maximumPrinciple} ensures that $\max_{\fourierShift\in\closedUnitDisk}
        \rho(\matricial{A}_{{R}}(\fourierShift))
        \leq 1$.
Now, consider a fixed $\indexContactPoints = 1, \dots, \numberOfContactPoints$.
Close to $\tangency{\fourierShift}_\indexContactPoints$, an eigenvalue of $\matricial{A}_{{R}}(\fourierShift)$ is $\fourierShift^{\stencilRight} \tangency{\timeShiftOperator}_\indexContactPoints(\fourierShift)$.
We introduce
\begin{equation*}
    f_{{\indexContactPoints, R}}(s)
    :=
    \frac{(\tangency{\fourierShift}_\indexContactPoints e^{s})^{\stencilRight} \tangency{\timeShiftOperator}_\indexContactPoints(\tangency{\fourierShift}_\indexContactPoints e^{s})}{(\tangency{\fourierShift}_\indexContactPoints)^{\stencilRight} \tangency{\timeShiftOperator}_\indexContactPoints(\tangency{\fourierShift}_\indexContactPoints)}
    =
    e^{\stencilRight s} 
    \frac{\tangency{\timeShiftOperator}_\indexContactPoints(\tangency{\fourierShift}_\indexContactPoints e^{s})}{\tangency{\timeShiftOperator}_\indexContactPoints},
\end{equation*}
holomorphic in a neighborhood of $0$.
Moreover, $f_{{\indexContactPoints, R}}(0)= 1$.
We have $|\tangency{\fourierShift}_\indexContactPoints e^{s}|
    =
    |\tangency{\fourierShift}_\indexContactPoints| |e^{s}|
    =
    e^{\realPart{s}}$, hence $\tangency{\fourierShift}_\indexContactPoints e^{s}\in \unitDisk$ if $\realPart{s}<0$.
Therefore, for $s$ close to zero with $\realPart{s}<0$, we have 
\begin{equation*}
    |
    f_{{\indexContactPoints, R}}(s)
    |
    =
    |
    (\tangency{\fourierShift}_\indexContactPoints e^{s})^{\stencilRight} \tangency{\timeShiftOperator}_\indexContactPoints(\tangency{\fourierShift}_\indexContactPoints e^{s})
    |
    \leq 
    \max_{\fourierShift\in\closedUnitDisk}
        \rho(\matricial{A}_{{R}}(\fourierShift))
        \leq 1.
\end{equation*}
We can then apply \Cref{lemma:signDerivative}, where the case $f_{{\indexContactPoints, R}}\equiv 1$ cannot happen since the contact point is isolated.
We obtain that $f_{{\indexContactPoints, R}}'(0) >0$ and a computation ensures $f_{{\indexContactPoints, R}}'(0) 
    =
    \stencilRight
    +
    \driftVelocity_\indexContactPoints>0$, thus the claim.

\subsection{Proof of \Cref{thm:oulombelFaye}}

Choose $\sizeNeighborhoodFrequency>0$ as in \cite[Section 3.2.1]{coulombel2024local}, 
reducing it if needed so that the holomorphic functions used below are defined in the relevant neighborhoods.
This $\sizeNeighborhoodFrequency$ is the width of the frequency-neighborhoods of the tangency points of the spectrum of the iteration matrix to $\unitCircle$.
To avoid neighborhoods ``straddling'' across the endpoints of the period $[-\pi, \pi]$ in \eqref{eq:inverseFourier}, pick $\startingFrequency\in\reals$ such that $e^{i\startingFrequency}\notin 
    \cup_{\indexContactPoints=1}^{\numberOfContactPoints}
     \{
    \tangency{\fourierShift}_{\indexContactPoints}e^{i\frequency}
    \,:\,
    \frequency\in[-\sizeNeighborhoodFrequency, \sizeNeighborhoodFrequency]    
     \}$.
We rewrite \eqref{eq:fourierPowers} in the form
\begin{equation}\label{eq:fourierPowersRecentered}
    (\vectorial{E}^{\star \indexTime})_{\indexSpace}
    =
    \frac{1}{{2\pi}}
    \int_{\startingFrequency}^{\startingFrequency + 2\pi}
    e^{-i\indexSpace\frequency}
    \fourierTransformed{\schemeOperator}(e^{i\frequency})^{\indexTime}
    \differential{\frequency}.
\end{equation}
For every $\indexContactPoints = 1, \dots, \numberOfContactPoints$, we denote by $\frequencyContactPoint_{\indexContactPoints}\in\reals$ the frequency such that $\frequencyContactPoint_{\indexContactPoints} \in (\startingFrequency, \startingFrequency+2\pi)$ and $\tangency{\fourierShift}_{\indexContactPoints} = e^{i\frequencyContactPoint_{\indexContactPoints}}$.
Possibly reducing $\sizeNeighborhoodFrequency$, we have that $(\frequencyContactPoint_{\indexContactPoints}-\sizeNeighborhoodFrequency, \frequencyContactPoint_{\indexContactPoints}+\sizeNeighborhoodFrequency)\subset (\startingFrequency, \startingFrequency+2\pi)$.
Introducing the set of frequencies for which eigenvalues are all ``far away'' from $\unitCircle$, that is $ \Phi
    := 
    [\startingFrequency, \startingFrequency+2\pi]
    \smallsetminus
    \cup_{\indexContactPoints=1}^{\numberOfContactPoints}
    (\frequencyContactPoint_{\indexContactPoints}-\sizeNeighborhoodFrequency, \frequencyContactPoint_{\indexContactPoints}+\sizeNeighborhoodFrequency)$, we rewrite \eqref{eq:fourierPowersRecentered} as the sum of two contributions:
\begin{equation}\label{eq:fourierPowersRecenteredCloseAndFar}
    (\vectorial{E}^{\star \indexTime})_{\indexSpace}
    =
    \sum_{\indexContactPoints = 1}^{\numberOfContactPoints}
    \frac{1}{{2\pi}}
    \int_{\frequencyContactPoint_{\indexContactPoints}-\sizeNeighborhoodFrequency}^{\frequencyContactPoint_{\indexContactPoints}+\sizeNeighborhoodFrequency}
    e^{-i\indexSpace\frequency}
    \fourierTransformed{\schemeOperator}(e^{i\frequency})^{\indexTime}
    \differential{\frequency}
    +
    \underbrace{
    \frac{1}{{2\pi}}
    \int_{\Phi}
    e^{-i\indexSpace\frequency}
    \fourierTransformed{\schemeOperator}(e^{i\frequency})^{\indexTime}
    \differential{\frequency}}_{=:\matricial{I}_{\Phi}}.
\end{equation}
Using the locally defined holomorphic projector $\projector_{\indexContactPoints}$, we obtain 
\begin{multline*}
    (\vectorial{E}^{\star \indexTime})_{\indexSpace} 
    =
    \sum_{\indexContactPoints = 1}^{\numberOfContactPoints}
    \frac{(\tangency{\fourierShift}_{\indexContactPoints})^{-\indexSpace}}{{2\pi}}
    \int_{-\sizeNeighborhoodFrequency}^{+\sizeNeighborhoodFrequency}
    e^{-i\indexSpace\frequency}
    \eigenvalueFunctionTangency_{\indexContactPoints}(\tangency{\fourierShift}_{\indexContactPoints}  e^{i\frequency})^{\indexTime}
    \projector_{\indexContactPoints}
    (\tangency{\fourierShift}_{\indexContactPoints}  e^{i\frequency})
    \differential{\frequency}\\
    +
    \underbrace{
    \sum_{\indexContactPoints = 1}^{\numberOfContactPoints}
    \frac{(\tangency{\fourierShift}_{\indexContactPoints})^{-\indexSpace}}{{2\pi}}
    \int_{-\sizeNeighborhoodFrequency}^{+\sizeNeighborhoodFrequency}
    e^{-i\indexSpace\frequency}
    \Bigl (
    \fourierTransformed{\schemeOperator}(\tangency{\fourierShift}_{\indexContactPoints}  e^{i\frequency}) (\identityMatrix{\numberVelocities} - \projector_{\indexContactPoints}
    (\tangency{\fourierShift}_{\indexContactPoints}  e^{i\frequency}))\Bigr )^{\indexTime}
    \differential{\frequency}}_{=:\matricial{D}}
    +
    \matricial{I}_{\Phi}.
\end{multline*}
By holomorphy of $\eigenvalueFunctionTangency_{\indexContactPoints}(\tangency{\fourierShift}_{\indexContactPoints}  e^{i\frequency})$ and \eqref{eq:taylorExpansionOnTangencyPoint}, for small $\frequency$, we have the convergent power series expansion
\begin{equation}
    \eigenvalueFunctionTangency_{\indexContactPoints}(\tangency{\fourierShift}_{\indexContactPoints}e^{i\frequency})
        =
        \tangency{\timeShiftOperator}_{\indexContactPoints}
        \exp
        \Biggl ( 
            i\driftVelocity_{\indexContactPoints}\frequency
            -\dissipationCoefficient_{\indexContactPoints}\frequency^{2\dissipationOrder_{\indexContactPoints}}
            +
            \sum_{\nu=2\dissipationOrder_{\indexContactPoints}+1}^{+\infty}
            \frac{\gamma_{\indexContactPoints, \nu}}{\nu!}(i\frequency)^{\nu}
        \Biggr ).
\end{equation}
With this, we obtain
\begin{multline*}
    (\vectorial{E}^{\star \indexTime})_{\indexSpace}  = 
    \sum_{\indexContactPoints = 1}^{\numberOfContactPoints}
    \frac{(\tangency{\timeShiftOperator}_{\indexContactPoints})^{\indexTime}(\tangency{\fourierShift}_{\indexContactPoints})^{-\indexSpace}}{{2\pi}}
    \int_{-\sizeNeighborhoodFrequency}^{+\sizeNeighborhoodFrequency}
    e^{-i(\indexSpace-\indexTime\driftVelocity_{\indexContactPoints})\frequency}
    e^{-\indexTime\dissipationCoefficient_{\indexContactPoints}\frequency^{2\dissipationOrder_{\indexContactPoints}}}
    \exp
        \Bigl ( 
        \indexTime\sum_{\nu=2\dissipationOrder_{\indexContactPoints}+1}^{+\infty}
            \frac{\gamma_{\indexContactPoints, \nu}}{\nu!}(i\frequency)^{\nu}
        \Bigr )
    \projector_{\indexContactPoints}
    (\tangency{\fourierShift}_{\indexContactPoints}  e^{i\frequency})
    \differential{\frequency}
    +
    \matricial{D}
    +
    \matricial{I}_{\Phi}
    \\
    =
     \sum_{\indexContactPoints = 1}^{\numberOfContactPoints}
    \frac{(\tangency{\timeShiftOperator}_{\indexContactPoints})^{\indexTime}(\tangency{\fourierShift}_{\indexContactPoints})^{-\indexSpace}}{2\pi \indexTime^{1/(2\dissipationOrder_{\indexContactPoints})}}
    \int_{-\sizeNeighborhoodFrequency\indexTime^{1/(2\dissipationOrder_{\indexContactPoints})}}^{+\sizeNeighborhoodFrequency\indexTime^{1/(2\dissipationOrder_{\indexContactPoints})}}
    e^{-i\frac{\indexSpace-\indexTime\driftVelocity_{\indexContactPoints}}{\indexTime^{1/(2\dissipationOrder_{\indexContactPoints})}}\frequency}
    e^{-\dissipationCoefficient_{\indexContactPoints}\frequency^{2\dissipationOrder_{\indexContactPoints}}}\\
    \times
    \exp
        \Biggl ( 
        \sum_{\nu=2\dissipationOrder_{\indexContactPoints}+1}^{+\infty}
        \frac{1}{\indexTime^{\nu/(2\dissipationOrder_{\indexContactPoints})-1}}
            \frac{\gamma_{\indexContactPoints, \nu}}{\nu!}(i\frequency)^{\nu}
        \Biggr )
    \projector_{\indexContactPoints}
    (\tangency{\fourierShift}_{\indexContactPoints}  e^{i\frequency/\indexTime^{1/(2\dissipationOrder_{\indexContactPoints})}})
    \differential{\frequency}
    +
    \matricial{D}
    +
    \matricial{I}_{\Phi}.
\end{multline*}
Fix $u, v=1, \dots, \numberVelocities$. We have
\begin{multline}\label{eq:almostDone}
    \Biggl |
    \transpose{\canonicalBasisVector{u}}\,
    (\vectorial{E}^{\star \indexTime})_{\indexSpace}\,
    \canonicalBasisVector{v}
    -
    \sum_{\indexContactPoints = 1}^{\numberOfContactPoints}
    \frac{(\tangency{\timeShiftOperator}_{\indexContactPoints})^{\indexTime}(\tangency{\fourierShift}_{\indexContactPoints})^{-\indexSpace}}{2\pi \indexTime^{1/(2\dissipationOrder_{\indexContactPoints})}}
    \int_{-\sizeNeighborhoodFrequency\indexTime^{1/(2\dissipationOrder_{\indexContactPoints})}}^{+\sizeNeighborhoodFrequency\indexTime^{1/(2\dissipationOrder_{\indexContactPoints})}}
    e^{-i\frac{\indexSpace-\indexTime\driftVelocity_{\indexContactPoints}}{\indexTime^{1/(2\dissipationOrder_{\indexContactPoints})}}\frequency}
    e^{-\dissipationCoefficient_{\indexContactPoints}\frequency^{2\dissipationOrder_{\indexContactPoints}}}\\
    \times
    \exp
        \Biggl ( 
        \sum_{\nu=2\dissipationOrder_{\indexContactPoints}+1}^{+\infty}
        \frac{1}{\indexTime^{\nu/(2\dissipationOrder_{\indexContactPoints})-1}}
            \frac{\gamma_{\indexContactPoints, \nu}}{\nu!}(i\frequency)^{\nu}
        \Biggr )
    \transpose{\canonicalBasisVector{u}}\,
    \projector_{\indexContactPoints}
    (\tangency{\fourierShift}_{\indexContactPoints}  e^{i\frequency/\indexTime^{1/(2\dissipationOrder_{\indexContactPoints})}})
    \,
    \canonicalBasisVector{v}
    \differential{\frequency}
    \Biggr | \leq Ce^{-c\indexTime},
\end{multline}
where the right-hand side, uniform in $\indexTime$ and $\indexSpace$, follows from the fact that the spectrum of $\fourierTransformed{\schemeOperator}(e^{i\frequency})$ lies in $\unitDisk$ for $\frequency\in\Phi$, which controls $\matricial{I}_{\Phi}$; and that the spectrum of each $\fourierTransformed{\schemeOperator}(\tangency{\fourierShift}_{\indexContactPoints}  e^{i\frequency})$ (except for $\eigenvalueFunctionTangency_k(\tangency{\fourierShift}_{\indexContactPoints}  e^{i\frequency})$) is uniformly in $\unitDisk$ for $|\frequency|\leq \sizeNeighborhoodFrequency$, which controls $\matricial{D}$.
By \eqref{eq:taylorProjector} and holomorphy, the projector entry in \eqref{eq:almostDone} equals 
\begin{equation}\label{eq:tmp1}
    \transpose{\canonicalBasisVector{u}}\,
    \projector_{\indexContactPoints}
    (\tangency{\fourierShift}_{\indexContactPoints}  e^{i\frequency/\indexTime^{1/(2\dissipationOrder_{\indexContactPoints})}})
    \,
    \canonicalBasisVector{v}
    =
    \amplitudeProjector_{\indexContactPoints, uv}
    (-i 
    \,\indexTime^{-1/(2\dissipationOrder_{\indexContactPoints})}
    \frequency )^{\orderDerivativeProjector_{\indexContactPoints, uv}}
    +
    \bigO{(\indexTime^{-1/(2\dissipationOrder_{\indexContactPoints})}
    \frequency)^{\orderDerivativeProjector_{\indexContactPoints, uv}+1}}
\end{equation}
for $\indexTime^{-1/(2\dissipationOrder_{\indexContactPoints})}
    \frequency$ sufficiently close to zero.
We then replace the term written as an exponential in \eqref{eq:almostDone} by its Taylor expansion at order zero, which equals one, and the term $\transpose{\canonicalBasisVector{u}}\,
    \projector_{\indexContactPoints}
    (\tangency{\fourierShift}_{\indexContactPoints}  e^{i\frequency/\indexTime^{1/(2\dissipationOrder_{\indexContactPoints})}})
    \,
    \canonicalBasisVector{v}$ by its leading order in \eqref{eq:tmp1}.
This yields two error terms.
\begin{enumerate}
    \item The term featuring 
    \begin{equation*}
        \bigO{(\indexTime^{-1/(2\dissipationOrder_{\indexContactPoints})}
    \frequency)^{\orderDerivativeProjector_{\indexContactPoints, uv}+1}}\times
    \exp
        \Biggl ( 
            -i\frac{\indexSpace-\indexTime\driftVelocity_{\indexContactPoints}}{\indexTime^{1/(2\dissipationOrder_{\indexContactPoints})}}\frequency
            -\dissipationCoefficient_{\indexContactPoints}\frequency^{2\dissipationOrder_{\indexContactPoints}}
            +
        \sum_{\nu=2\dissipationOrder_{\indexContactPoints}+1}^{+\infty}
        \frac{1}{\indexTime^{\nu/(2\dissipationOrder_{\indexContactPoints})-1}}
            \frac{\gamma_{\indexContactPoints, \nu}}{\nu!}(i\frequency)^{\nu}
        \Biggr ).
    \end{equation*}
    The first term in the previous product supplies $(\indexTime^{-1/(2\dissipationOrder_{\indexContactPoints})}
    )^{\orderDerivativeProjector_{\indexContactPoints, uv}+1}$.
    \item The term featuring 
    \begin{equation*}
        \amplitudeProjector_{\indexContactPoints, uv}
    (-i 
    \,\indexTime^{-1/(2\dissipationOrder_{\indexContactPoints})}
    \frequency )^{\orderDerivativeProjector_{\indexContactPoints, uv}}
    \times 
    \Biggl (
    \exp
        \Biggl ( 
        \sum_{\nu=2\dissipationOrder_{\indexContactPoints}+1}^{+\infty}
        \frac{1}{\indexTime^{\nu/(2\dissipationOrder_{\indexContactPoints})-1}}
            \frac{\gamma_{\indexContactPoints, \nu}}{\nu!}(i\frequency)^{\nu}
        \Biggr )
        -1
    \Biggr ).
    \end{equation*}
    The first term in the previous product supplies $(\indexTime^{-1/(2\dissipationOrder_{\indexContactPoints})}
    )^{\orderDerivativeProjector_{\indexContactPoints, uv}}$, whereas the second gives, like in \cite[Equation (12)]{coulombel2024local}, $\indexTime^{-1/(2\dissipationOrder_{\indexContactPoints})}$.
\end{enumerate}
Both contributions are thus of order $(\indexTime^{-1/(2\dissipationOrder_{\indexContactPoints})}
    )^{\orderDerivativeProjector_{\indexContactPoints, uv}+1}$. 
Moreover, remaining powers in $\frequency$ are absorbed in the exponential bounds on deformed contours like in \cite[Section 3.2.2]{coulombel2024local}.
Finally, we replace the leading order integrals on $[-\sizeNeighborhoodFrequency\indexTime^{1/(2\dissipationOrder_{\indexContactPoints})}, \sizeNeighborhoodFrequency\indexTime^{1/(2\dissipationOrder_{\indexContactPoints})}]$ by integrals on $\reals$, which costs a factor $\bigO{e^{-c\indexTime}}$.
This gives
\begin{multline}
    \Biggl |
    \transpose{\canonicalBasisVector{u}}\,
    (\vectorial{E}^{\star \indexTime})_{\indexSpace}\,
    \canonicalBasisVector{v}
    -
    \sum_{\indexContactPoints = 1}^{\numberOfContactPoints}
    \amplitudeProjector_{\indexContactPoints, uv}
    \frac{(\tangency{\timeShiftOperator}_{\indexContactPoints})^{\indexTime}(\tangency{\fourierShift}_{\indexContactPoints})^{-\indexSpace}}{2\pi \indexTime^{(1+\orderDerivativeProjector_{\indexContactPoints, uv})/(2\dissipationOrder_{\indexContactPoints})}}
    \int_{-\infty}^{+\infty}
    (-i\frequency)^{\orderDerivativeProjector_{\indexContactPoints, uv}}
    e^{-i\frac{\indexSpace-\indexTime\driftVelocity_{\indexContactPoints}}{\indexTime^{1/(2\dissipationOrder_{\indexContactPoints})}}\frequency}
    e^{-\dissipationCoefficient_{\indexContactPoints}\frequency^{2\dissipationOrder_{\indexContactPoints}}}
    \differential{\frequency}
    \Biggr | \\
    \leq Ce^{-c\indexTime} +
    C
    \sum_{\indexContactPoints=1}^{\numberOfContactPoints}
    \frac{1}{\indexTime^{(2+\orderDerivativeProjector_{\indexContactPoints, uv})/(2\dissipationOrder_{\indexContactPoints})}}
    \exp
    \Biggl ( 
    -c
    \Bigl ( 
    \frac{|\indexSpace-\driftVelocity_{\indexContactPoints}\indexTime|}{\indexTime^{1/(2\dissipationOrder_{\indexContactPoints})}}
    \Bigr )^{\frac{2\dissipationOrder_{\indexContactPoints}}{2\dissipationOrder_{\indexContactPoints}-1}}
    \Biggr ),
\end{multline}
for $|\indexSpace|\leq L\indexTime$ with $L>\max(\finiteStencil, |\driftVelocity_1|, \dots, |\driftVelocity_\numberOfContactPoints|)$ fixed.
Through a change of constants as illustrated at the end of \cite[Section 3.2.2]{coulombel2024local}, the term $Ce^{-c\indexTime}$ can be absorbed into the second one.
With other constants, this gives 
\begin{multline}\label{eq:final}
        \Biggl |
        \transpose{\canonicalBasisVector{u}}\,
    (\vectorial{E}^{\star \indexTime})_{\indexSpace}
    \,
    \canonicalBasisVector{v}
    -
    \sum_{\indexContactPoints=1}^{\numberOfContactPoints}
    \amplitudeProjector_{\indexContactPoints, uv}
    \frac{(\tangency{\timeShiftOperator}_{\indexContactPoints})^{\indexTime}(\tangency{\fourierShift}_{\indexContactPoints})^{-\indexSpace}}{\indexTime^{(1+\orderDerivativeProjector_{\indexContactPoints, uv})/(2\dissipationOrder_{\indexContactPoints})}}
    \frac{\differential{}^{\orderDerivativeProjector_{\indexContactPoints, uv}}H^{\dissipationCoefficient_{\indexContactPoints}}_{2\dissipationOrder_{\indexContactPoints}}}{\differential{x}^{\orderDerivativeProjector_{\indexContactPoints, uv}}}
    \Bigl (
        \frac{\indexSpace-\driftVelocity_{\indexContactPoints}\indexTime}{\indexTime^{1/(2\dissipationOrder_{\indexContactPoints})}}
    \Bigr )
    \Biggr |\\
    \leq 
    C
    \sum_{\indexContactPoints=1}^{\numberOfContactPoints}
    \frac{1}{\indexTime^{(2+\orderDerivativeProjector_{\indexContactPoints, uv})/(2\dissipationOrder_{\indexContactPoints})}}
    \exp
    \Biggl ( 
    -c
    \Bigl ( 
    \frac{|\indexSpace-\driftVelocity_{\indexContactPoints}\indexTime|}{\indexTime^{1/(2\dissipationOrder_{\indexContactPoints})}}
    \Bigr )^{\frac{2\dissipationOrder_{\indexContactPoints}}{2\dissipationOrder_{\indexContactPoints}-1}}
    \Biggr ),
    \end{multline}
for $|\indexSpace|\leq L\indexTime$.
When $|\indexSpace|> L\indexTime$, \Cref{lemma:finiteSpeed} gives that $\transpose{\canonicalBasisVector{u}}\,
    (\vectorial{E}^{\star \indexTime})_{\indexSpace}\,
    \canonicalBasisVector{v} = 0$.
Therefore, 
\begin{multline*}
    \Biggl |
        \transpose{\canonicalBasisVector{u}}\,
    (\vectorial{E}^{\star \indexTime})_{\indexSpace}
    \,
    \canonicalBasisVector{v}
    -
    \sum_{\indexContactPoints=1}^{\numberOfContactPoints}
    \amplitudeProjector_{\indexContactPoints, uv}
    \frac{(\tangency{\timeShiftOperator}_{\indexContactPoints})^{\indexTime}(\tangency{\fourierShift}_{\indexContactPoints})^{-\indexSpace}}{\indexTime^{(1+\orderDerivativeProjector_{\indexContactPoints, uv})/(2\dissipationOrder_{\indexContactPoints})}}
    \frac{\differential{}^{\orderDerivativeProjector_{\indexContactPoints, uv}}H^{\dissipationCoefficient_{\indexContactPoints}}_{2\dissipationOrder_{\indexContactPoints}}}{\differential{x}^{\orderDerivativeProjector_{\indexContactPoints, uv}}}
    \Bigl (
        \frac{\indexSpace-\driftVelocity_{\indexContactPoints}\indexTime}{\indexTime^{1/(2\dissipationOrder_{\indexContactPoints})}}
    \Bigr )
    \Biggr |\\
    =
    \Biggl |
    \sum_{\indexContactPoints=1}^{\numberOfContactPoints}
    \amplitudeProjector_{\indexContactPoints, uv}
    \frac{(\tangency{\timeShiftOperator}_{\indexContactPoints})^{\indexTime}(\tangency{\fourierShift}_{\indexContactPoints})^{-\indexSpace}}{\indexTime^{(1+\orderDerivativeProjector_{\indexContactPoints, uv})/(2\dissipationOrder_{\indexContactPoints})}}
    \frac{\differential{}^{\orderDerivativeProjector_{\indexContactPoints, uv}}H^{\dissipationCoefficient_{\indexContactPoints}}_{2\dissipationOrder_{\indexContactPoints}}}{\differential{x}^{\orderDerivativeProjector_{\indexContactPoints, uv}}}
    \Bigl (
        \frac{\indexSpace-\driftVelocity_{\indexContactPoints}\indexTime}{\indexTime^{1/(2\dissipationOrder_{\indexContactPoints})}}
    \Bigr )
    \Biggr |\\
    \leq
    \sum_{\indexContactPoints=1}^{\numberOfContactPoints}
    \underbrace{|\amplitudeProjector_{\indexContactPoints, uv}|}_{\leq C}
    \frac{\overbrace{|(\tangency{\timeShiftOperator}_{\indexContactPoints})^{\indexTime}(\tangency{\fourierShift}_{\indexContactPoints})^{-\indexSpace}|}^{=1}}{\indexTime^{(1+\orderDerivativeProjector_{\indexContactPoints, uv})/(2\dissipationOrder_{\indexContactPoints})}}
    \Biggl |
    \frac{\differential{}^{\orderDerivativeProjector_{\indexContactPoints, uv}}H^{\dissipationCoefficient_{\indexContactPoints}}_{2\dissipationOrder_{\indexContactPoints}}}{\differential{x}^{\orderDerivativeProjector_{\indexContactPoints, uv}}}
    \Bigl (
        \frac{\indexSpace-\driftVelocity_{\indexContactPoints}\indexTime}{\indexTime^{1/(2\dissipationOrder_{\indexContactPoints})}}
    \Bigr )
    \Biggr |.
\end{multline*}
In this context, we have that $|\indexSpace - \driftVelocity_{\indexContactPoints}\indexTime|\geq |\indexSpace| - |\driftVelocity_{\indexContactPoints}|\indexTime> (L - |\driftVelocity_{\indexContactPoints}|)\indexTime$.
Using \cite[Lemma 9]{coeuret2025local}, we obtain that 
\begin{multline*}
    \Biggl |
    \frac{\differential{}^{\orderDerivativeProjector_{\indexContactPoints, uv}}H^{\dissipationCoefficient_{\indexContactPoints}}_{2\dissipationOrder_{\indexContactPoints}}}{\differential{x}^{\orderDerivativeProjector_{\indexContactPoints, uv}}}
    \Bigl (
        \frac{\indexSpace-\driftVelocity_{\indexContactPoints}\indexTime}{\indexTime^{1/(2\dissipationOrder_{\indexContactPoints})}}
    \Bigr )
    \Biggr |
    \leq 
    C_\indexContactPoints
    \exp\Biggl ( 
    -c_\indexContactPoints
    \Bigl |
        \frac{\indexSpace-\driftVelocity_{\indexContactPoints}\indexTime}{\indexTime^{1/(2\dissipationOrder_{\indexContactPoints})}}
    \Bigr |^{\frac{2\dissipationOrder_{\indexContactPoints}}{2\dissipationOrder_{\indexContactPoints}-1}}
    \Biggr )\\
    \leq 
    C_\indexContactPoints
    \exp\Biggl ( 
    -\frac{c_\indexContactPoints}{2}
    \Bigl |
        \frac{\indexSpace-\driftVelocity_{\indexContactPoints}\indexTime}{\indexTime^{1/(2\dissipationOrder_{\indexContactPoints})}}
    \Bigr |^{\frac{2\dissipationOrder_{\indexContactPoints}}{2\dissipationOrder_{\indexContactPoints}-1}}
    \Biggr )
    \exp\Biggl ( 
    -\frac{c_\indexContactPoints}{2}
    (L - |\driftVelocity_{\indexContactPoints}|)^{\frac{2\dissipationOrder_{\indexContactPoints}}{2\dissipationOrder_{\indexContactPoints}-1}} \,\indexTime
    \Biggr )\\
    \leq 
    {C}_\indexContactPoints
    \exp\Biggl ( 
    -\frac{c_\indexContactPoints}{2}
    \Bigl |
        \frac{\indexSpace-\driftVelocity_{\indexContactPoints}\indexTime}{\indexTime^{1/(2\dissipationOrder_{\indexContactPoints})}}
    \Bigr |^{\frac{2\dissipationOrder_{\indexContactPoints}}{2\dissipationOrder_{\indexContactPoints}-1}}
    \Biggr )
    \indexTime^{-1/(2\dissipationOrder_{\indexContactPoints})},
\end{multline*}
where the last line uses that, up to changing the constant, $\exp ( 
    -\frac{c_\indexContactPoints}{2}
    (L - |\driftVelocity_{\indexContactPoints}|)^{\frac{2\dissipationOrder_{\indexContactPoints}}{2\dissipationOrder_{\indexContactPoints}-1}} \,\indexTime
     )\lesssim  \indexTime^{-1/(2\dissipationOrder_{\indexContactPoints})}$ for all $\indexTime\in\naturals$.
After adjusting the constants, we see that \eqref{eq:final} holds also for $|\indexSpace|> L\indexTime$.

\section{An important class of iterations: lattice Boltzmann schemes for the transport equation}\label{sec:lbmForTransport}

The \strong{lattice Boltzmann} schemes considered here feature $\numberVelocities$ numerical unknowns, either distribution functions $\vectorial{\distributionFunction}$ or moments $\vectorial{\momentLetter}$, linked by $\vectorial{\momentLetter} = \momentMatrix\vectorial{\distributionFunction}$, where $\momentMatrix$ is a non-singular real matrix of size $\numberVelocities$.
From an initial vector of moments $\vectorial{\momentLetter}^{0}_{\indexSpace}$ with $\indexSpace \in\relatives$,  an iteration of the algorithm works as follows.
Let $\indexTime\in\naturals$.
\begin{itemize}
    \item \strong{Relaxation}.
    \begin{align*}
        \momentLetter_{1, \indexSpace}^{\indexTime+\frac{1}{2}}
        =
        \momentLetter_{1, \indexSpace}^{\indexTime}, 
        \quad 
        \dots
        \quad
        \momentLetter_{\numberConservedMoments, \indexSpace}^{\indexTime+\frac{1}{2}}
        =
        \momentLetter_{\numberConservedMoments, \indexSpace}^{\indexTime}, 
        \quad 
        \momentLetter_{\numberConservedMoments+1, \indexSpace}^{\indexTime+\frac{1}{2}}
        &=
        (1-\relaxationParameter_1)
        \momentLetter_{\numberConservedMoments+1, \indexSpace}^{\indexTime}
        +\relaxationParameter_1
        \momentLetter_{\numberConservedMoments+1}^{\atEquilibrium}
        (\momentLetter_{1, \indexSpace}^{\indexTime}, \dots, \momentLetter_{\numberConservedMoments, \indexSpace}^{\indexTime}), \\
        &\dots\\
        \momentLetter_{\numberVelocities, \indexSpace}^{\indexTime+\frac{1}{2}}
        &=
        (1-\relaxationParameter_{\numberVelocities-\numberConservedMoments})
        \momentLetter_{\numberVelocities, \indexSpace}^{\indexTime}
        +\relaxationParameter_{\numberVelocities-\numberConservedMoments}
        \momentLetter_{\numberVelocities}^{\atEquilibrium}
        (\momentLetter_{1, \indexSpace}^{\indexTime}, \dots, \momentLetter_{\numberConservedMoments, \indexSpace}^{\indexTime}),
    \end{align*}
    where $\numberConservedMoments\in\naturalsWithoutZero$ gives the number of \strong{conserved moments}.
    The functions $\momentLetter^{\atEquilibrium}_{\numberConservedMoments + 1}, \dots, \momentLetter^{\atEquilibrium}_{\numberVelocities}:\reals^{\numberConservedMoments}\to\reals$ are called ``\strong{equilibria}''.
    The numbers $\relaxationParameter_1, \dots, \relaxationParameter_{\numberVelocities-\numberConservedMoments}\in\reals$ are called ``\strong{relaxation parameters}''.
    \item \strong{Transport}. For every $\indexFreeOne=1, \dots, \numberVelocities$
    \begin{equation*}
        \distributionFunction_{\indexFreeOne, \indexSpace}^{\indexTime + 1}
        =
        \distributionFunction_{\indexFreeOne, \indexSpace-\dimensionlessDiscreteVelocity_{\indexFreeOne}}^{\indexTime + \frac{1}{2}},
    \end{equation*}
    with $\dimensionlessDiscreteVelocity_{\indexFreeOne}\in\relatives$ the ``\strong{discrete velocities}'', associated with the distribution functions.
\end{itemize}

We consider linear problems and schemes, thus the equilibria are given, for $\indexFreeOne = \numberConservedMoments + 1, \dots, \numberVelocities$, by
\begin{equation*}
    \momentLetter_{\indexFreeOne}^{\atEquilibrium}
        (\momentLetter_{1}, \dots, \momentLetter_{\numberConservedMoments})
        =
    \equilibriumCoefficient_{\indexFreeOne, 1} \momentLetter_{1}
    +\dots+
    \equilibriumCoefficient_{\indexFreeOne, \numberConservedMoments} \momentLetter_{\numberConservedMoments}, 
\end{equation*}
with $\equilibriumCoefficient_{\indexFreeOne, 1}, \dots, \equilibriumCoefficient_{\indexFreeOne, \numberConservedMoments}\in\reals$.
The Fourier-transformed matrix associated with the scheme on the moments is
\begin{equation*}
    \fourierTransformed{\schemeOperator}(\fourierShift)
    =
    \momentMatrix
    \text{\textbf{diag}}
    (\fourierShift^{\dimensionlessDiscreteVelocity_1}, 
    \dots, 
    \fourierShift^{\dimensionlessDiscreteVelocity_{\numberVelocities}}
    )
    \momentMatrix^{-1}
    \left (
    \begin{array}{c|c}
        \identityMatrix{\numberConservedMoments} & \zeroMatrix{\numberConservedMoments\times \numberVelocities-\numberConservedMoments}\\
        \hline
        \begin{array}{ccc}
            \relaxationParameter_1\equilibriumCoefficient_{\numberConservedMoments+1, 1} & \cdots & \relaxationParameter_{1}\equilibriumCoefficient_{\numberConservedMoments+1,\numberConservedMoments}\\
            \vdots & & \vdots \\
            \relaxationParameter_{\numberVelocities-\numberConservedMoments}\equilibriumCoefficient_{\numberVelocities, 1} & \cdots & \relaxationParameter_{\numberVelocities-\numberConservedMoments}\equilibriumCoefficient_{\numberVelocities,\numberConservedMoments}
        \end{array}
        & \text{\textbf{diag}}(1-\relaxationParameter_1, \dots, 1-\relaxationParameter_{\numberVelocities-\numberConservedMoments})
    \end{array}
    \right ),
\end{equation*}
thus
\begin{equation*}
    \spectrum(\fourierTransformed{\schemeOperator}(1))
    =
    \{
    \underbrace{1, \dots, 1}_{\numberConservedMoments\text{ times}},
    1-\relaxationParameter_{1}, 
    \dots, 
    1-\relaxationParameter_{\numberVelocities-\numberConservedMoments}    
    \}.
\end{equation*}
Consequently, \Cref{ass:stabilityAndContactPoints} imposes the following restrictions on $\numberConservedMoments$ and the relaxation parameters:
\begin{equation*}
    \numberConservedMoments = 1
    \qquad \text{and} \qquad 
    \relaxationParameter_1, \dots, \relaxationParameter_{\numberVelocities-\numberConservedMoments}\in (0, 2).
\end{equation*}
Whenever  \Cref{ass:stabilityAndContactPoints} is met, we have $(\tangency{\timeShiftOperator}_1, \tangency{\fourierShift}_1) = (1, 1)$.
We define the vector of equilibrium coefficients $\vectorial{\equilibriumCoefficient} :=\transpose{(1, \equilibriumCoefficient_{2, 1},\dots,  \equilibriumCoefficient_{\numberVelocities, 1})}$.
One easily finds the right (respectively, left) eigenvector $\tangency{\vectorial{v}}_1(1)$ (respectively, $\transpose{\tangency{\vectorial{w}}_1(1)}$) of $\fourierTransformed{\schemeOperator}(1)$ associated to its simple eigenvalue $\tangency{\timeShiftOperator}_1 = 1$: $\transpose{\tangency{\vectorial{v}}_1(1)}
    =
    \alpha
    (1, \equilibriumCoefficient_{2, 1}, \dots, \equilibriumCoefficient_{\numberVelocities, 1})$ and $\transpose{\tangency{\vectorial{w}}_1(1)} = \alpha^{-1}(1, 0, \dots, 0)$ for arbitrary $\alpha\neq 0$.
This yields the following first-order Taylor expansion:
\begin{equation*}
    \tangency{\timeShiftOperator}_1(e^{i\frequency})
    =
    1
    +
    i
    \transpose{\canonicalBasisVector{1}}    
    \momentMatrix
    \text{\textbf{diag}}
    (\dimensionlessDiscreteVelocity_1, 
    \dots, 
    \dimensionlessDiscreteVelocity_{\numberVelocities})
    \momentMatrix^{-1}
    \vectorial{\equilibriumCoefficient}
    \frequency
    +
    \bigO{\frequency^2}.
\end{equation*}
Consistency with \eqref{eq:targetPDE} (that is the existence of $\orderScheme\in\naturalsWithoutZero$ in \Cref{ass:bulkOrder}) is thus equivalent to 
\begin{equation}\label{eq:consistencyConditionLBM}
    \transpose{\canonicalBasisVector{1}}    
    \momentMatrix
    \text{\textbf{diag}}
    (\dimensionlessDiscreteVelocity_1, 
    \dots, 
    \dimensionlessDiscreteVelocity_{\numberVelocities})
    \momentMatrix^{-1}
    \vectorial{\equilibriumCoefficient}
    =\courantNumber,
\end{equation}
where $\courantNumber$ is the Courant number, in which case $\driftVelocity_1
    =
    \courantNumber$.
We also have that $\projector_1(1) = \vectorial{\equilibriumCoefficient}\transpose{\canonicalBasisVector{1}}$, and the a result on sufficient conditions for first- and second-order consistency of the initialization, \strong{cf.} \cite{bellotti2024initialisation}.
\begin{lemma}[Order of the initialization]\label{lemma:initLBM}
    If 
    \begin{equation}\label{eq:orderOneIniti}
        \sum_{\indexFreeOne\in\relatives}
        \initializationOperator_{1,\indexFreeOne} = 1,
    \end{equation}
    then $\orderInitialization\geq 1$.
    If moreover, 
    \begin{equation*}
        \sum_{\indexFreeOne\in\relatives}
        \indexFreeOne\,
        \initializationOperator_{1,\indexFreeOne} = 0
        \qquad 
        \text{and}\qquad 
        \sum_{\indexFreeOne\in\relatives}
        \initializationOperator_{\indexFreeTwo,\indexFreeOne}
        =
        \equilibriumCoefficient_{\indexFreeTwo, 1}
        \quad \text{for}
        \quad \indexFreeTwo = 2, \dots, \numberVelocities,
    \end{equation*}
    then $\orderInitialization\geq 2$.
\end{lemma}
\begin{proof}[Proof of \Cref{lemma:initLBM}]
    Set $\projectorConsistency(\frequency)
    :=
    \projector_{1}(e^{i\frequency})$ for small $\frequency$. We have $\projectorConsistency(0) =  \vectorial{\equilibriumCoefficient}\transpose{\canonicalBasisVector{1}}$ and $\transpose{\canonicalBasisVector{1}} \projectorConsistency(0) = \transpose{\canonicalBasisVector{1}}$. Thus $\transpose{\canonicalBasisVector{1}}
    \projector_1(1)
    \initializationOperatorVector(0)
    =
    \sum_{\indexFreeOne\in\relatives}
        \initializationOperator_{1,\indexFreeOne}$.
    Having $\sum_{\indexFreeOne\in\relatives}
        \initializationOperator_{1,\indexFreeOne} = 1$ ensures, by smoothness of  $\transpose{\canonicalBasisVector{1}}
    \projector_1(e^{i\frequency})
    \initializationOperatorVector(\frequency)$, that $\transpose{\canonicalBasisVector{1}}
    \projector_1(e^{i\frequency})
    \initializationOperatorVector(\frequency) = 1 + \bigO{\frequency}$.

    Assume from now on that $\sum_{\indexFreeOne\in\relatives}
        \initializationOperator_{1,\indexFreeOne} = 1$.
    Differentiating the identity $\projectorConsistency^2 = \projectorConsistency$ yields $\projectorConsistency'\projectorConsistency + \projectorConsistency\projectorConsistency' = \projectorConsistency'$, so $\projectorConsistency(0)\projectorConsistency'(0)\projectorConsistency(0)=\matricial{0}$.
    Therefore, using that $\projectorConsistency(0) \vectorial{\equilibriumCoefficient} =
         \vectorial{\equilibriumCoefficient}$ and $\transpose{\canonicalBasisVector{1}} \projectorConsistency(0) = \transpose{\canonicalBasisVector{1}}$, we obtain
    \begin{equation*}
        0=
        \transpose{\canonicalBasisVector{1}}
        \projectorConsistency(0)
        \projectorConsistency'(0)\projectorConsistency(0) \vectorial{\equilibriumCoefficient} =
        \transpose{\canonicalBasisVector{1}}
        \projectorConsistency(0)
        \projectorConsistency'(0) \vectorial{\equilibriumCoefficient}
        =
        \transpose{\canonicalBasisVector{1}}
        \projectorConsistency'(0) \vectorial{\equilibriumCoefficient}
    \end{equation*}
    We then have, assuming that $\sum_{\indexFreeOne\in\relatives}
        \initializationOperator_{\indexFreeTwo,\indexFreeOne}
        =
        \equilibriumCoefficient_{\indexFreeTwo, 1}
        $ for $\indexFreeTwo = 2, \dots, \numberVelocities$, that $\initializationOperatorVector(0) =  \vectorial{\equilibriumCoefficient}$, thus 
    \begin{equation*}
        (
    \transpose{\canonicalBasisVector{1}}
    \projector_1(e^{i\frequency})
    \initializationOperatorVector(\frequency)    
        )'(0)
        =
        \transpose{\canonicalBasisVector{1}}
        \projectorConsistency'(0)\initializationOperatorVector(0)
        +
        \transpose{\canonicalBasisVector{1}}
        \projectorConsistency(0)\initializationOperatorVector'(0)
        =
        \transpose{\canonicalBasisVector{1}}
        \projectorConsistency'(0) \vectorial{\equilibriumCoefficient}
        +
        \transpose{\canonicalBasisVector{1}}
        \initializationOperatorVector'(0)
        =
        \transpose{\canonicalBasisVector{1}}
        \initializationOperatorVector'(0)
        =i
        \sum_{\indexFreeOne\in\relatives}
        \indexFreeOne\,
        \initializationOperator_{1, \indexFreeOne}.
    \end{equation*}
    Letting $\sum_{\indexFreeOne\in\relatives}
        \indexFreeOne\,
        \initializationOperator_{1, \indexFreeOne} = 0$ gives, by smoothness, that $\transpose{\canonicalBasisVector{1}}
    \projector_1(e^{i\frequency})
    \initializationOperatorVector(\frequency) = 1 +\bigO{\frequency^2}$.
\end{proof}

\subsection{Schemes with monotone relaxation}

We now consider the specific case of lattice Boltzmann schemes whose relaxation, written on the distribution function $\vectorial{\distributionFunction}$, is \strong{monotone} \cite{aregba2024convergence}.
This concept is, to some extent, a transcription of monotonicity for finite difference schemes \cite{harten1976finite} to the present framework.
The following result is proved in \Cref{app:prop:monotoneContact}.
\begin{proposition}[Monotone relaxations and \Cref{ass:stabilityAndContactPoints}]\label{prop:monotoneContact}
    Let $\numberConservedMoments = 1$, $\transpose{\canonicalBasisVector{1}}\momentMatrix = (1, \dots, 1)$, and $\relaxationParameter_1, \dots, \relaxationParameter_{\numberVelocities-\numberConservedMoments}\in (0, 2)$.
    Denote the relaxation matrix and the coefficients of the equilibria on the distribution functions by 
    \begin{equation*}
        \matricial{R}
        :=
        \momentMatrix^{-1}
        (\identityMatrix{\numberVelocities}
        -\textbf{\textup{diag}}(0, \relaxationParameter_1, \dots, \relaxationParameter_{\numberVelocities-1})(\identityMatrix{\numberVelocities}-
        \vectorial{\equilibriumCoefficient}\transpose{\canonicalBasisVector{1}})
        )
        \momentMatrix
        \qquad 
        \text{and}
        \qquad 
        \vectorial{\zeta}
        :=
        \momentMatrix^{-1}
\vectorial{\equilibriumCoefficient}.
    \end{equation*}
If $\matricial{R}\geq \matricial{0}$, then $\vectorial{\zeta}\geq\vectorial{0}$.
This means that a monotone relaxation phase entails monotone equilibria.

Now, let $\mathcal{M}_{>0} := \{\indexFreeOne = 1, \dots, \numberVelocities \;:\; \zeta_{\indexFreeOne}>0\}$.
If furthermore
\begin{enumerate}
    \item $R_{uv}> 0$ for all $u, v \in \mathcal{M}_{>0}$, 
    \item there exist $\indexFreeOne, \indexFreeTwo\in\mathcal{M}_{>0}$ such that $\dimensionlessDiscreteVelocity_{\indexFreeOne}\neq \dimensionlessDiscreteVelocity_{\indexFreeTwo}$,
\end{enumerate}
then \Cref{ass:stabilityAndContactPoints} holds true with
\begin{multline*}
            \{\tangency{\fourierShift}_1, \dots,\tangency{\fourierShift}_\numberOfContactPoints \}
            =
            \{\fourierShift\in\unitCircle
            \;:\; \fourierShift^{\dimensionlessDiscreteVelocity_\indexFreeOne} = \fourierShift^{\dimensionlessDiscreteVelocity_\indexFreeTwo}
            \quad\text{for all}\quad \indexFreeOne, \indexFreeTwo\in\mathcal{M}_{>0}\}
            \\
            \text{and}
            \qquad 
            \tangency{\timeShiftOperator}_\indexContactPoints
            =
            (\tangency{\fourierShift}_\indexContactPoints)^{\dimensionlessDiscreteVelocity_\indexFreeOne}
            \qquad 
            \text{for}
            \quad \indexFreeOne\in\mathcal{M}_{>0}, 
            \quad \indexContactPoints=1, \dots, \numberOfContactPoints.
        \end{multline*}
\end{proposition}
Under the hypotheses of \Cref{prop:monotoneContact}, the contact $\fourierShift$'s correspond to the $d$-th roots of unity, where $d$ is the greatest common divisor of the differences between velocities indexed in $\mathcal{M}_{>0}$.
This allows non-real contact points when $d\geq 3$. 
By \Cref{prop:monotoneContact}, the contact points remain fixed as the scheme parameters (relaxation parameters and equilibrium coefficients) vary, provided that the set $\mathcal{M}_{>0}$ remains unchanged.

\begin{figure}
    \begin{center}
        \includegraphics[width=.75\textwidth]{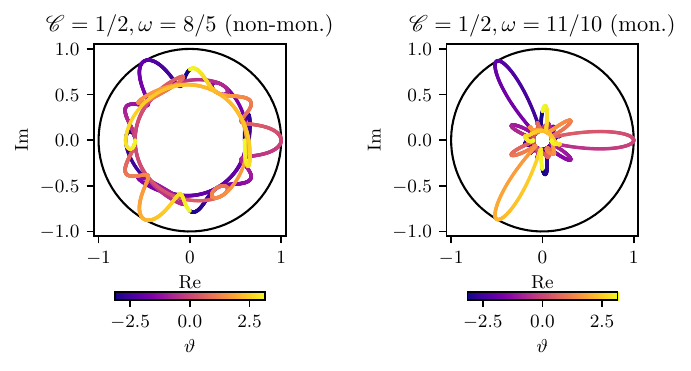}
    \end{center}
    \caption{\label{fig:D1Q4-fancy-contact}Spectrum of $\fourierTransformed{\schemeOperator}(e^{i\frequency})$ of the scheme in \Cref{ex:fancyD1Q4}.}
\end{figure}

\begin{example}\label{ex:fancyD1Q4}
    Consider $\numberVelocities = 4$ with $\dimensionlessDiscreteVelocity_1 = -4$, $\dimensionlessDiscreteVelocity_2 = -1$, $\dimensionlessDiscreteVelocity_3 = 2$, and $\dimensionlessDiscreteVelocity_4 = 5$. Let the moment matrix $\momentMatrix$ be the column-wise Vandermonde matrix associated with the discrete velocities.
    Let the equilibria be given by $\equilibriumCoefficient_{2, 1} = \courantNumber$, $\equilibriumCoefficient_{3, 1} = 11+\courantNumber$, and $\equilibriumCoefficient_{4, 1} = \tfrac{13}{2}+21\courantNumber$.
    Consider $\relaxationParameter_1 = \relaxationParameter_2 = \relaxationParameter_3 = \relaxationParameter$.
    Relaxation is monotone if and only if 
    \begin{equation*}
        |2\courantNumber-1|\leq \frac{9}{2}
        \qquad \text{and}\qquad 
        0<\relaxationParameter\leq 
        \frac{36}{27 + 2|2\courantNumber-1|}.
    \end{equation*}
    When both inequalities are strict, every entry of $\matricial{R}$ is strictly positive.
    The right panel of \Cref{fig:D1Q4-fancy-contact} shows a spectrum in a setting fulfilling the assumptions of \Cref{prop:monotoneContact}.
    We observe that contact $\fourierShift$'s and the corresponding eigenvalues on $\unitCircle$ are the 3rd roots of unity.
\end{example}

The following, proved in \Cref{app:prop:monotoneFirstOrder}, is a linear lattice Boltzmann analogue of the classical result on finite differences: ``\strong{monotone schemes are at most first-order accurate}'' \cite{harten1976finite}.
\begin{proposition}[Monotone relaxations and first-order accuracy]\label{prop:monotoneFirstOrder}
    Let all the assumptions of \Cref{prop:monotoneContact} and \eqref{eq:consistencyConditionLBM} be fulfilled.
    Then $\orderScheme = 1$.
    Moreover, for $\frequency$ small enough, 
    \begin{equation}\label{eq:sameSymbol}
            \tangency{\timeShiftOperator}_\indexContactPoints(\tangency{\fourierShift}_\indexContactPoints e^{i\frequency})
            =
            \tangency{\timeShiftOperator}_\indexContactPoints
            \tangency{\timeShiftOperator}_1(e^{i\frequency})
            \qquad \text{for}\quad 
            \indexContactPoints=1, \dots, \numberOfContactPoints,
        \end{equation}
    thus \Cref{ass:thomeeTaylorExpansion} is fulfilled with $\driftVelocity_\indexContactPoints = \courantNumber$, $\dissipationOrder_\indexContactPoints = 1$, and $\dissipationCoefficient_\indexContactPoints = \dissipationCoefficient_1>0$ for every $\indexContactPoints=1, \dots, \numberOfContactPoints$.

    Further assuming that $\vectorial{\zeta}>\vectorial{0}$, we have, for small $\frequency$, that 
    \begin{equation}\label{eq:sameProjector}
        \projector_\indexContactPoints(\tangency{\fourierShift}_\indexContactPoints e^{i\frequency}) = \projector_1(e^{i\frequency})
        \qquad \text{for}\quad 
            \indexContactPoints=1, \dots, \numberOfContactPoints.
    \end{equation}
\end{proposition}
\Cref{prop:monotoneFirstOrder} also states that, under additional assumptions, lattice Boltzmann schemes with monotone relaxation move every ``wave'' at the same dimensionless group velocity $\courantNumber$, and each of them diffuses with the same diffusion coefficient.
More generally, normalized symbols \eqref{eq:sameSymbol} and spectral projectors \eqref{eq:sameProjector} at contact points are all the same.
These schemes thus behave \strong{extremely rigidly}, which is well-illustrated by the evident symmetries in \Cref{fig:D1Q4-fancy-contact}.

We conclude with an analogue of the main result of \cite{tang1995sharpness}, which establishes that Kuznetsov’s $\sqrt{\spaceStepOldNotation}$-order-of-convergence in the $\ell^1$-norm for linear monotone difference schemes is sharp for initial data with jumps.
The sharpness of Kuznetsov’s bound for non-linear problems has been lately proved in \cite{sabac1997optimal}.
\begin{corollary}\label{cor:Kuznetsov}
    Let $1\leq p<\infty$.
     Let all the assumptions of \Cref{prop:monotoneContact}, \eqref{eq:consistencyConditionLBM}, and \eqref{eq:orderOneIniti} be fulfilled.
     Let $M>0$ and $\initialDatumCauchy$ be given by $\initialDatumCauchy(\spaceVariable)=\frac{M}{2} \indicatorFunction{\spaceVariable<0} - \frac{M}{2} \indicatorFunction{\spaceVariable>0}$, transferred to the scheme by cell averages using $\averagingOperator$.
    By finite speed of propagation, the error $\momentLetter_1^\indexTime - \averagingOperator\solutionCauchy(\indexTime\timeStep, \cdot)$ is compactly supported.
    Let $\timeStep = \spaceStepOldNotation/\latticeVelocity$ with fixed $\latticeVelocity>0$. For fixed $\indexTime\timeStep>0$, as $\spaceStepOldNotation\to 0^+$, we have 
    \begin{equation}\label{eq:Kuznetsov}
        \lVert
            \momentLetter_1^\indexTime - \averagingOperator\solutionCauchy(\indexTime\timeStep, \cdot)
        \rVert_{\ell^p_\spaceStepOldNotation}
        =
        M
        \Bigl (
            4\sqrt{\latticeVelocity\dissipationCoefficient_1}
            \int_0^{+\infty}
            \bigl (
            \tfrac{1}{2}
            \textnormal{erfc}(y)
            \bigr )^p
            \differential{y}
        \Bigr )^{\frac{1}{p}}
        (\indexTime\timeStep)^{\frac{1}{2p}}
        \spaceStepOldNotation^{\frac{1}{2p}}
        +
        o(\spaceStepOldNotation^{\frac{1}{2p}}).
    \end{equation}
\end{corollary}
The proof of \Cref{cor:Kuznetsov} is deferred to \Cref{app:cor:Kuznetsov}.
Concerning it, let us just notice that although several contact frequencies  may contribute to the leading order expansion in \Cref{thm:oulombelFaye}, only $(\tangency{\timeShiftOperator}_1, \tangency{\fourierShift}_1)=(1, 1)$ impacts \eqref{eq:Kuznetsov} at leading order.
The other contact points yield oscillatory contributions that cancel, at leading-order, due to the particular form of initial datum.



\section{Examples and numerical experiments}\label{sec:examplesAndExperiments}

To illustrate the previous findings, we consider three classes of lattice Boltzmann schemes according to the number of discrete velocities: two in \Cref{sec:D1Q2}, three in \Cref{sec:D1Q3}, and five in \Cref{sec:D1Q5}.

In Sections \ref{sec:D1Q2}, \ref{sec:D1Q3magic}, and \ref{sec:D1Q5}, the spectral analysis essentially reduces to solving a quadratic equation.
This allows us to rigorously determine how $\ell^p$ stability and the Green functions depend on the scheme parameters.
On the other hand, some observations in Sections \ref{sec:D1Q3LaxWendroff} and \ref{sec:curiousTangency} are supported only by numerical evidence, and aim at showing peculiar behaviors, \strong{e.g.} complex-conjugate tangency points.
For the convergence tests and other purposes, we consider, for $1\leq p\leq \infty$ and $\sigma\geq 1/p$, the functions
\begin{equation*}
    u^{\sigma, p}
    (\spaceVariable)
    :=
    \cos(\pi\spaceVariable)^{\sigma-\frac{1}{p}}
    \indicatorFunction{\bigl [0, \tfrac{1}{2} \bigr )}(|\spaceVariable|),
\end{equation*}
chosen so that $u^{\sigma, p}\in W^{s, p}(\reals)$ for all $0\leq s<\sigma$, whereas $u^{\sigma, p}\notin W^{s, p}(\reals)$ for every $s>\sigma$.

\subsection{The \lbmScheme{1}{2} scheme}\label{sec:D1Q2}

The scheme corresponds to $\numberVelocities = 2$,  $\dimensionlessDiscreteVelocity_1 = 1$, $\dimensionlessDiscreteVelocity_2 = -1$, and $\momentMatrix$ given by the column-wise Vandermonde matrix in the discrete velocities.
To ensure consistency with \eqref{eq:targetPDE}, we take $\equilibriumCoefficient_{2, 1} = \courantNumber$ as prescribed by \eqref{eq:consistencyConditionLBM}.
We simply denote $\relaxationParameter_1$ by $\relaxationParameter$.
In \cite{bellotti2026perfectly}, we have shown the following.
\begin{lemma}\label{lemma:D1Q2}
    Let $\relaxationParameter \in (0, 2)$ and $\courantNumber\in (-1, 1)$.
    Then, the \lbmScheme{1}{2} scheme above satisfies \Cref{ass:stabilityAndContactPoints} with  $\numberOfContactPoints = 2$, $(\tangency{\timeShiftOperator}_{1},\tangency{\fourierShift}_1) = (1, 1)$, and $(\tangency{\timeShiftOperator}_{2},\tangency{\fourierShift}_2) = (-1, -1)$.
    Moreover, \Cref{ass:thomeeTaylorExpansion} holds with
\begin{equation}\label{eq:expD1Q2}
    \driftVelocity_{\indexContactPoints} = \courantNumber, 
    \qquad 
    \dissipationCoefficient_{\indexContactPoints}=
    (1-\courantNumber^2)
    \Bigl ( \frac{1}{\relaxationParameter}- \frac{1}{2}\Bigr ), 
    \qquad 
    \text{and}
    \qquad 
    \dissipationOrder_{\indexContactPoints} = 1 
    \qquad \text{for}\qquad 
    \indexContactPoints = 1, 2.
\end{equation}
\end{lemma}
Equation \eqref{eq:expD1Q2} is not surprising, since all the assumptions of \Cref{prop:monotoneFirstOrder} are fulfilled, for example, when $\courantNumber\in (-1, 1)$ and $0<\relaxationParameter<\frac{2}{1+|\courantNumber|}$.
Outside this regime, the same holds since $\fourierTransformed{\schemeOperator}(-\fourierShift) = -\fourierTransformed{\schemeOperator}(\fourierShift)$.

\subsubsection{Convergence}\label{sec:D1Q2convergence}
Under the conditions of \Cref{lemma:D1Q2}, we can apply \Cref{cor:ellPStab} and thus deduce that the scheme is $\ell^p$ stable for every $p\in [1,\infty]$.
Moreover, the scheme is of order $\orderScheme = 1$.

\begin{figure}
    \begin{center}
        \includegraphics[width=0.75\textwidth]{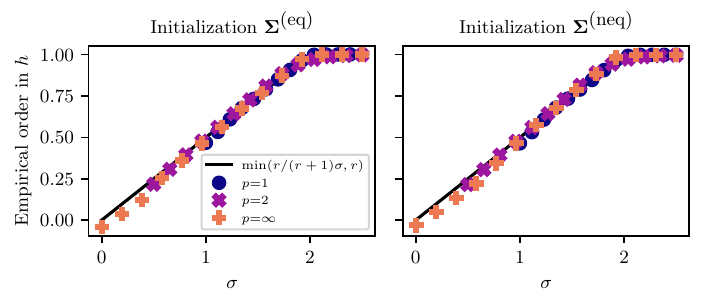}
    \end{center}
    \caption{\label{fig:D1Q2-convergence}Empirical order of convergence for the \lbmScheme{1}{2} scheme as a function of the regularity of the initial datum, for $p=1, 2, \infty$.}
\end{figure}

We consider two initializations, denoted by $ \initializationOperatorVector^{(\text{eq})}(\frequency)
    =
    \transpose{(1, \courantNumber)}$ and $\initializationOperatorVector^{(\text{neq})}(\frequency)
    =
    \transpose{(1, 0)}$.
Both ensure that $\orderInitialization\geq 1$ by \Cref{lemma:initLBM}.
The first one, featuring local equilibrium, also gives that $\orderInitialization\geq 2$.
More precisely, 
\begin{align}
    \transpose{\canonicalBasisVector{1}}
    \projector_1(e^{i\frequency})
    \initializationOperatorVector^{(\text{eq})}(\frequency)
    -
    1 &= 
    \frac{(\relaxationParameter-1)(\courantNumber^2-1)}{\relaxationParameter^2}
    \frequency^2 + \bigO{\frequency^3}, \label{eq:tmp7}\\
    \transpose{\canonicalBasisVector{1}}
    \projector_1(e^{i\frequency})
    \initializationOperatorVector^{(\text{neq})}(\frequency)
    -
    1 &= 
    i
    \frac{(\relaxationParameter-1)\courantNumber}{\relaxationParameter}
    \frequency + \bigO{\frequency^2},\label{eq:tmp8}
\end{align}
so, for $\courantNumber\neq 0$,
\begin{equation*}
    \text{for}
    \quad 
    \initializationOperatorVector^{(\text{eq})}
    \qquad 
    \orderInitialization
    =
    \begin{cases}
        2, \qquad &\text{if}\quad\relaxationParameter\neq 1,\\
        +\infty, \qquad &\text{if}\quad\relaxationParameter= 1,\\
    \end{cases}
    \qquad \qquad 
    \text{for}
    \quad 
    \initializationOperatorVector^{(\text{neq})}
    \qquad 
    \orderInitialization
    =
    \begin{cases}
        1, \qquad &\text{if}\quad\relaxationParameter\neq 1,\\
        +\infty, \qquad &\text{if}\quad\relaxationParameter= 1.\\
    \end{cases}
\end{equation*}
We consider $\transportVelocity = \tfrac{1}{2}$, $\latticeVelocity = 1$, and final time $T = \tfrac{1}{2}$.
The relaxation parameter is taken as $\relaxationParameter = \tfrac{3}{2}$, so the relaxation is not monotone.
This demonstrates that $\ell^{\infty}$-stability is generally weaker than monotonicity, as it does not prevent oscillations (Gibbs phenomena) in the solution, but just ensures that they are kept under control.
Computations are performed on the bounded domain $[-1, 1]$ endowed with periodic boundary conditions, discretized with $J$ control volumes.
For each choice of $p$ and $\sigma$, the initial datum is $u^{\sigma, p}$.
In \Cref{fig:D1Q2-convergence}, we present empirical orders of convergence  with respect to $\spaceStep$, estimated by comparing $\lVert
        \momentLetter_1^{\lfloor T/\timeStep\rfloor}
        -
        \averagingOperator
        \solutionCauchy(\lfloor T/\timeStep\rfloor\timeStep, \cdot)
        \rVert_{\ell^p_\spaceStepOldNotation}$ computed with $J=1024$ against the one computed using $J=2048$.
        The results are consistent with Theorems \ref{thm:laxSmooth} and \ref{thm:laxNonSmooth}.

\begin{figure}
    \begin{center}
        \includegraphics[width=0.75\textwidth]{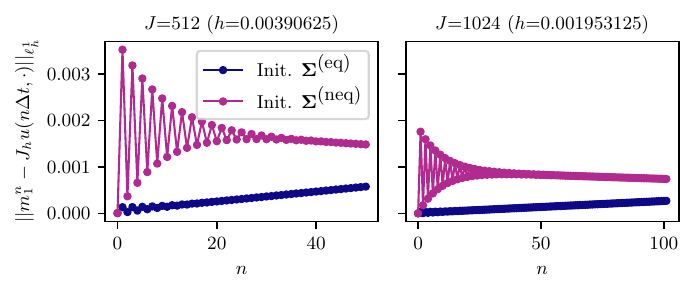}
    \end{center}
    \caption{\label{fig:D1Q2-initial-layer}$\ell^1$-error as a function of time for the \lbmScheme{1}{2} scheme with two different space resolutions.}
\end{figure}

Moreover, see \Cref{prop:laxKinetic}, we have from \eqref{eq:tmp7}--\eqref{eq:tmp8} that 
    \begin{align*}
        \transpose{\canonicalBasisVector{1}}
        (\identityMatrix{\numberVelocities}-\projector_1(e^{i\frequency}))
        \initializationOperatorVector^{(\text{eq})}(\frequency) &= 
        -
        \frac{(\relaxationParameter-1)(\courantNumber^2-1)}{\relaxationParameter^2}
    \frequency^2 + \bigO{\frequency^3}, \\
     \transpose{\canonicalBasisVector{1}}
        (\identityMatrix{\numberVelocities}-\projector_1(e^{i\frequency}))
        \initializationOperatorVector^{(\text{neq})}(\frequency) &= 
        -
        i
        \frac{(\relaxationParameter-1)\courantNumber}{\relaxationParameter}
    \frequency + \bigO{\frequency^2},
    \end{align*}
which gives, except for $\relaxationParameter = 1$, transients with $\orderKinetic = 2$ for $\initializationOperatorVector^{(\text{eq})}$ and $\orderKinetic = 1$ for $\initializationOperatorVector^{(\text{neq})}$.
This is checked in the same setting except for $\relaxationParameter = \tfrac{19}{10}$ and $u^{10, 1}$ as initial datum.
The results of \Cref{fig:D1Q2-initial-layer} confirm \Cref{prop:laxKinetic}: there is a kinetic transient (indeed, optimal $\rho$'s are of order $|1-\relaxationParameter|$) with amplitude guided by $\spaceStepOldNotation^{\min(\orderKinetic, \orderScheme+1)}$.

\begin{figure}
    \begin{center}
        \includegraphics[width=0.75\textwidth]{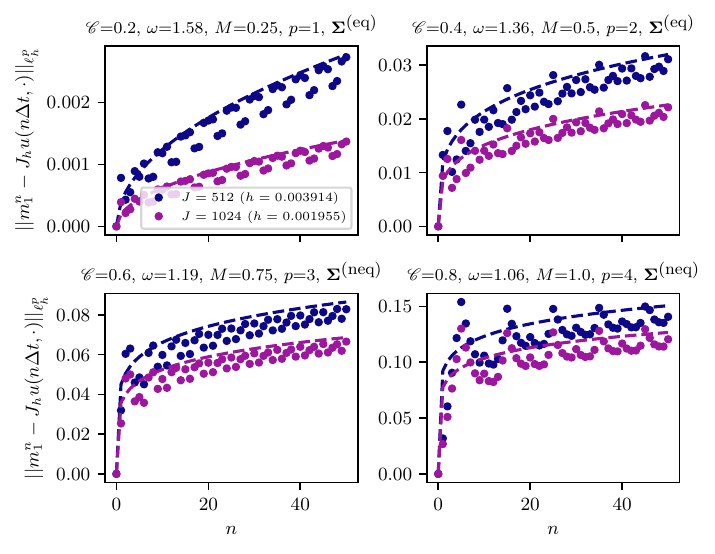}
    \end{center}
    \caption{\label{fig:D1Q2-kuzetsov}Error for the \lbmScheme{1}{2} scheme with monotone relaxation phase with a jump initial datum of amplitude $M$. The dashed lines show the leading order on the right-hand side of \eqref{eq:Kuznetsov}.}
\end{figure}

To test \Cref{cor:Kuznetsov}, we consider parameters ensuring that its assumptions are satisfied.
Let $\latticeVelocity = 1$.
We vary the Courant number, the relaxation parameter, the initializations, the jump amplitude, and the exponent $p$.
\Cref{fig:D1Q2-kuzetsov} shows the results obtained with extrapolated boundary conditions.
They fully agree with \eqref{eq:Kuznetsov}, where we observe that the approximation at leading order qualitatively worsens with increasing $p$ due to the importance of the neglected residuals.

\subsubsection{Green functions}

In the notation of \Cref{thm:oulombelFaye}, assuming $\courantNumber\neq 0$ and $\relaxationParameter\neq 1$, the matrices of orders and amplitudes are
\begin{equation*}
    \matricial{\orderDerivativeProjector}_{\indexContactPoints}
    =
    \begin{pmatrix}
        0 & 1\\ 
        0 & 1
    \end{pmatrix}
    \qquad \text{and}
    \qquad 
    \matricial{\amplitudeProjector}_{\indexContactPoints}
    =
    \begin{pmatrix}
        1 & 1-\frac{1}{\relaxationParameter}\\ 
        \courantNumber & \courantNumber
    \bigl (1-\frac{1}{\relaxationParameter} \bigr )
    \end{pmatrix}
    \qquad \text{for}\quad 
\indexContactPoints = 1, 2.
\end{equation*}
Again, the fact of having the same expressions for $\indexContactPoints =1$ and $\indexContactPoints = 2$ is expected, as all the assumptions of \Cref{prop:monotoneFirstOrder} are met when $\courantNumber\in (-1, 1)$ and $0<\relaxationParameter<\frac{2}{1+|\courantNumber|}$.
Beyond this setting, the same holds since $\fourierTransformed{\schemeOperator}(-\fourierShift) = -\fourierTransformed{\schemeOperator}(\fourierShift)$.
Looking at $\indexContactPoints = 1$ explains why the choice of $\initializationOperator_2$ does not undermine that first-order consistency of the method.
From \Cref{thm:oulombelFaye}, we obtain the uniform approximations 
\begin{align}
    \transpose{\canonicalBasisVector{1}}\,
    (\vectorial{E}^{\star \indexTime})_{\indexSpace}
    \,
    \canonicalBasisVector{1}
    &\approx 
    (1+(-1)^{\indexTime+\indexSpace})
    \frac{1}{\sqrt{2\pi}}
    \frac{1}{\sqrt{2\indexTime
    (1-\courantNumber^2)
    \bigl ( \frac{1}{\relaxationParameter}- \frac{1}{2}\bigr )}}
    \exp
    \Bigl ( -
    \frac{1}{2}
        \frac{(\indexSpace-\courantNumber\indexTime)^2}{2\indexTime
    (1-\courantNumber^2)
    \bigl ( \frac{1}{\relaxationParameter}- \frac{1}{2}\bigr )}
    \Bigr ), \label{eq:approxD1Q2-1}\\
    \transpose{\canonicalBasisVector{2}}\,
    (\vectorial{E}^{\star \indexTime})_{\indexSpace}
    \,
    \canonicalBasisVector{1}
    &\approx 
    \courantNumber
    (1+(-1)^{\indexTime+\indexSpace})
    \frac{1}{\sqrt{2\pi}}
    \frac{1}{\sqrt{2\indexTime
    (1-\courantNumber^2)
    \bigl ( \frac{1}{\relaxationParameter}- \frac{1}{2}\bigr )}}
    \exp
    \Bigl ( -
    \frac{1}{2}
        \frac{(\indexSpace-\courantNumber\indexTime)^2}{2\indexTime
    (1-\courantNumber^2)
    \bigl ( \frac{1}{\relaxationParameter}- \frac{1}{2}\bigr )}
    \Bigr ),\label{eq:approxD1Q2-2}
\end{align}
\begin{multline}\label{eq:approxD1Q2-3}
    \transpose{\canonicalBasisVector{1}}\,
    (\vectorial{E}^{\star \indexTime})_{\indexSpace}
    \,
    \canonicalBasisVector{2}
    \approx \Bigl ( \frac{1}{\relaxationParameter} - 1\Bigr )
    (1+(-1)^{\indexTime+\indexSpace})
    \frac{\indexSpace-\courantNumber\indexTime}{2\indexTime
    (1-\courantNumber^2)
    \bigl ( \frac{1}{\relaxationParameter}- \frac{1}{2}\bigr )}\\
    \times
    \frac{1}{\sqrt{2\pi}}
    \frac{1}{\sqrt{2\indexTime
    (1-\courantNumber^2)
    \bigl ( \frac{1}{\relaxationParameter}- \frac{1}{2}\bigr )}}
    \exp
    \Bigl ( -
    \frac{1}{2}
        \frac{(\indexSpace-\courantNumber\indexTime)^2}{2\indexTime
    (1-\courantNumber^2)
    \bigl ( \frac{1}{\relaxationParameter}- \frac{1}{2}\bigr )}
    \Bigr ),
\end{multline}
and
\begin{multline}\label{eq:approxD1Q2-4}
    \transpose{\canonicalBasisVector{2}}\,
    (\vectorial{E}^{\star \indexTime})_{\indexSpace}
    \,
    \canonicalBasisVector{2}
    \approx \courantNumber\Bigl ( \frac{1}{\relaxationParameter} - 1\Bigr )
    (1+(-1)^{\indexTime+\indexSpace})
    \frac{\indexSpace-\courantNumber\indexTime}{2\indexTime
    (1-\courantNumber^2)
    \bigl ( \frac{1}{\relaxationParameter}- \frac{1}{2}\bigr )}\\
    \times
    \frac{1}{\sqrt{2\pi}}
    \frac{1}{\sqrt{2\indexTime
    (1-\courantNumber^2)
    \bigl ( \frac{1}{\relaxationParameter}- \frac{1}{2}\bigr )}}
    \exp
    \Bigl ( -
    \frac{1}{2}
        \frac{(\indexSpace-\courantNumber\indexTime)^2}{2\indexTime
    (1-\courantNumber^2)
    \bigl ( \frac{1}{\relaxationParameter}- \frac{1}{2}\bigr )}
    \Bigr ).
\end{multline}

\begin{figure}
    \begin{center}
        \includegraphics[width=0.75\textwidth]{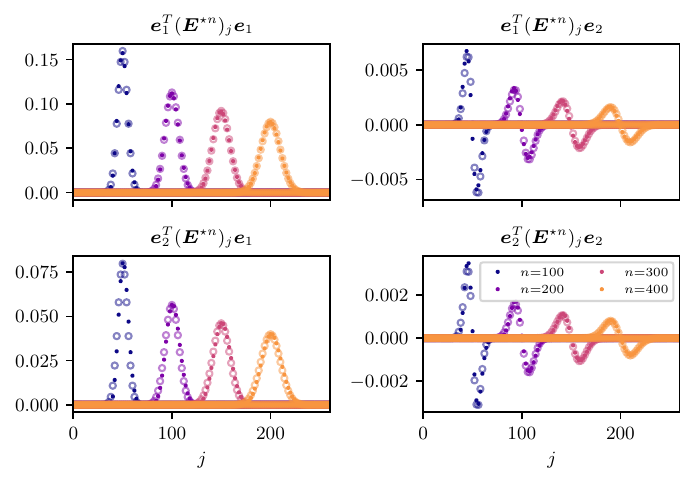}
    \end{center}
    \caption{\label{fig:D1Q2-Green}Green functions of the \lbmScheme{1}{2} scheme at different times (dots) and right-hand sides of the approximations \eqref{eq:approxD1Q2-1}, \eqref{eq:approxD1Q2-2}, \eqref{eq:approxD1Q2-3}, and \eqref{eq:approxD1Q2-4} (empty circles).}
\end{figure}
We simulate the case of $\courantNumber = \tfrac{1}{2}$ with $\relaxationParameter = \tfrac{3}{2}$, see \Cref{fig:D1Q2-Green}, which confirms the findings of \Cref{thm:oulombelFaye}.

\subsection{The \lbmScheme{1}{3} scheme}\label{sec:D1Q3}

This class of schemes corresponds to $\numberVelocities = 3$, $\dimensionlessDiscreteVelocity_1 = 1$, $\dimensionlessDiscreteVelocity_2 = -1$, $\dimensionlessDiscreteVelocity_3 = 0$, and $\momentMatrix$ given by the column-wise Vandermonde matrix in the discrete velocities.
Consistency with the transport equation is ensured by $\equilibriumCoefficient_{2, 1} = \courantNumber$.
Moreover, we denote $\equilibriumCoefficient_{3, 1}$ by $\thirdEquilbrim$, which is free in principle.

\subsubsection{The case $\relaxationParameter_1 + \relaxationParameter_2 = 2$}\label{sec:D1Q3magic}

As the characteristic equation of this scheme is \strong{a priori} a third-order one, we look at a setting where it is particularly simple \cite{bellotti2024initialisation}, which is when  $\relaxationParameter_1 + \relaxationParameter_2 = 2$.
In this setting, we indicate $\relaxationParameter_1$ by $\relaxationParameter$, and one eigenvalue is identically equal to $\relaxationParameter - 1$.
In \cite{bellotti2026perfectly}, we have shown the following.
\begin{lemma}\label{lemma:D1Q3Magic}
    Let $\relaxationParameter\in (0, 2)$, $\courantNumber\in (-1, 1)$ and $\thirdEquilbrim \in [\courantNumber^2, 1]\smallsetminus\{ 0 \}$.
    Then, the \lbmScheme{1}{3} scheme above satisfies \Cref{ass:stabilityAndContactPoints} as follows. 
    \begin{align*}
    \text{If}
    \quad 
    \thirdEquilbrim \in [\courantNumber^2, 1)\smallsetminus\{ 0 \}, 
    \quad &\text{then}\quad 
    \numberOfContactPoints = 1, 
    \quad 
    (\tangency{\timeShiftOperator}_{1},\tangency{\fourierShift}_1) = (1, 1); \\
    \text{if}
    \quad 
    \thirdEquilbrim =1, 
    \quad &\text{then}\quad 
    \numberOfContactPoints = 2, 
    \quad 
    (\tangency{\timeShiftOperator}_{1},\tangency{\fourierShift}_1) = (1, 1),
    \quad 
    \text{and}
    \quad
    (\tangency{\timeShiftOperator}_{2},\tangency{\fourierShift}_2) = (-1,-1).
\end{align*}
Moreover, \Cref{ass:thomeeTaylorExpansion} is fulfilled under the conditions above if we also assume that $\thirdEquilbrim \neq \courantNumber^2$.
In particular
\begin{align*}
    \text{if}
    \quad 
    \thirdEquilbrim \in (\courantNumber^2, 1)\smallsetminus\{ 0 \}, 
    \quad &\text{then}\quad 
    \driftVelocity_{1} = \courantNumber, 
    \qquad 
    \dissipationCoefficient_{1}=
    (\thirdEquilbrim-\courantNumber^2)
    \Bigl ( \frac{1}{\relaxationParameter}- \frac{1}{2}\Bigr ), 
    \qquad 
    \text{and}
    \qquad 
    \dissipationOrder_{1} = 1; \\
    \text{if}
    \quad 
    \thirdEquilbrim =1, 
    \quad &\text{then}\quad 
    \driftVelocity_{\indexContactPoints} = \courantNumber, \quad 
    \dissipationCoefficient_{\indexContactPoints}=
    (1-\courantNumber^2)
    \Bigl ( \frac{1}{\relaxationParameter}- \frac{1}{2}\Bigr ), 
    \quad 
    \text{and}
    \quad 
    \dissipationOrder_{\indexContactPoints} = 1
    \quad
    \text{for}
    \quad \indexContactPoints=1, 2.
\end{align*}
\end{lemma}

Excluding $\thirdEquilbrim = \courantNumber^2$ in the second part of \Cref{lemma:D1Q3Magic} (in which case the scheme is a generalization of the Lax-Wendroff scheme, discussed in \Cref{sec:D1Q3LaxWendroff}), gives by \Cref{cor:ellPStab} (with the other conditions of \Cref{lemma:D1Q3Magic}) that this first-order scheme is $\ell^p$ stable for every $p\in [1, \infty]$.
We omit empirical confirmations of Theorems \ref{thm:laxSmooth} and \ref{thm:laxNonSmooth}, which are analogous to those of \Cref{sec:D1Q2convergence}.

As far as \Cref{thm:oulombelFaye} is concerned, again considering $\courantNumber\neq 0$ and $\relaxationParameter\neq 1$, we have 
\begin{equation*}
    \matricial{\orderDerivativeProjector}_1
    =
    \begin{pmatrix}
        0 & 1 & 2\\
        0 & 1 & 2\\
        0 & 1 & 2
    \end{pmatrix}
    \qquad 
    \text{and}\qquad 
    \matricial{\amplitudeProjector}_1
    =
    \begin{pmatrix}
        1 & 1-\frac{1}{\relaxationParameter} & \tfrac{1}{2}\bigl ( 1-\frac{1}{\relaxationParameter} \bigr )\\
        \courantNumber & \courantNumber \bigl ( 1-\frac{1}{\relaxationParameter} \bigr ) &  \tfrac{\courantNumber}{2}\bigl ( 1-\frac{1}{\relaxationParameter} \bigr )\\
        \thirdEquilbrim & \thirdEquilbrim \bigl ( 1-\frac{1}{\relaxationParameter} \bigr ) &  \tfrac{\thirdEquilbrim}{2}\bigl ( 1-\frac{1}{\relaxationParameter} \bigr )
    \end{pmatrix},
\end{equation*}
and for the case $\thirdEquilbrim = 1$:
\begin{equation*}
    \matricial{\orderDerivativeProjector}_2
    =
    \begin{pmatrix}
        0 & 1 & 0\\
        0 & 1 & 0\\
        0 & 1 & 0
    \end{pmatrix}
    \qquad 
    \text{and}\qquad 
    \matricial{\amplitudeProjector}_2
    =
    \begin{pmatrix}
        \frac{2}{\relaxationParameter}-1 & 1-\frac{1}{\relaxationParameter} & 2\bigl ( 1-\frac{1}{\relaxationParameter} \bigr )\\
        \courantNumber\bigl ( \frac{2}{\relaxationParameter}-1 \bigr )& \courantNumber \bigl ( 1-\frac{1}{\relaxationParameter} \bigr ) &  2\courantNumber\bigl ( 1-\frac{1}{\relaxationParameter} \bigr ) \\
        \frac{2}{\relaxationParameter}-1 &   1-\frac{1}{\relaxationParameter}  &  2\bigl ( 1-\frac{1}{\relaxationParameter} \bigr )
    \end{pmatrix}.
\end{equation*}

\begin{figure}
    \begin{center}
        \includegraphics[width=1\textwidth]{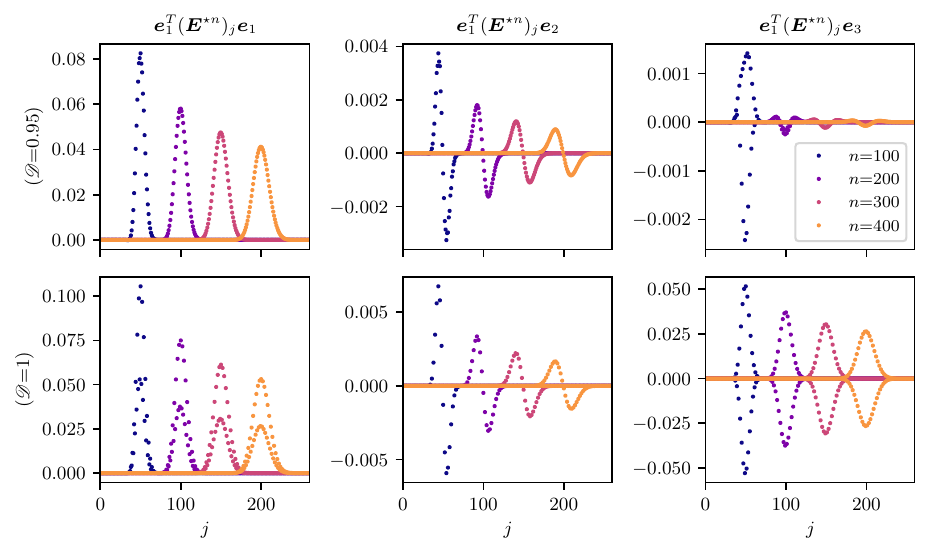}
    \end{center}
    \caption{\label{fig:D1Q3-magic-Green}Some Green functions of the \lbmScheme{1}{3} scheme with $\relaxationParameter_1+\relaxationParameter_2 = 2$ at different times.}
\end{figure}

Simulations are presented in \Cref{fig:D1Q3-magic-Green} with $\courantNumber=\tfrac{1}{2}$ and $\relaxationParameter = \tfrac{3}{2}$, considering $\thirdEquilbrim = 0.95$ in the first row and $\thirdEquilbrim = 1$ in the second one.
The results are consistent with \Cref{thm:oulombelFaye}: on the first row, there is only one monochromatic wave corresponding to $(\tangency{\timeShiftOperator}_1, \tangency{\fourierShift}_1)$ with an envelope that is a Gaussian for the first column, the derivative of a Gaussian for the second, and the second-order derivative of a Gaussian for the third.
On the second row, we see two monochromatic waves with a Gaussian envelope for the first column, the derivative of a Gaussian for the second, and again a Gaussian for the third.

\subsubsection{The case $\thirdEquilbrim = \courantNumber^2$: a generalized Lax-Wendroff scheme}\label{sec:D1Q3LaxWendroff}

\begin{figure}
    \begin{center}
        \includegraphics[width=1\textwidth]{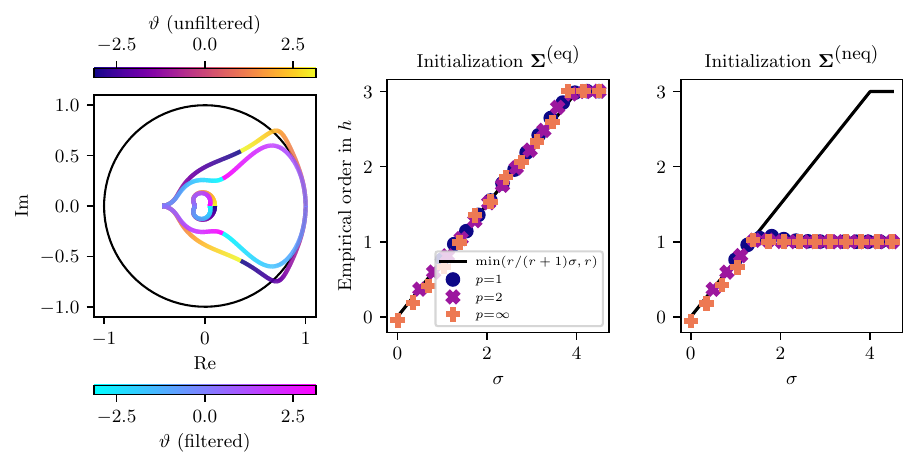}
    \end{center}
    \caption{\label{fig:D1Q3-third-filtered-convergence}Left panel: eigenvalues of $\fourierTransformed{\schemeOperator}(e^{i\frequency})$ (unfiltered) and $\fourierTransformed{\varsigma}(\frequency) \fourierTransformed{\schemeOperator}(e^{i\frequency})$ (filtered) for the \lbmScheme{1}{3} scheme made third-order accurate. Central and right panels: empirical order of convergence for the filtered scheme as a function of the regularity of the initial datum, for $p=1, 2, \infty$.}
\end{figure}

\begin{figure}
    \begin{center}
        \includegraphics[width=1\textwidth]{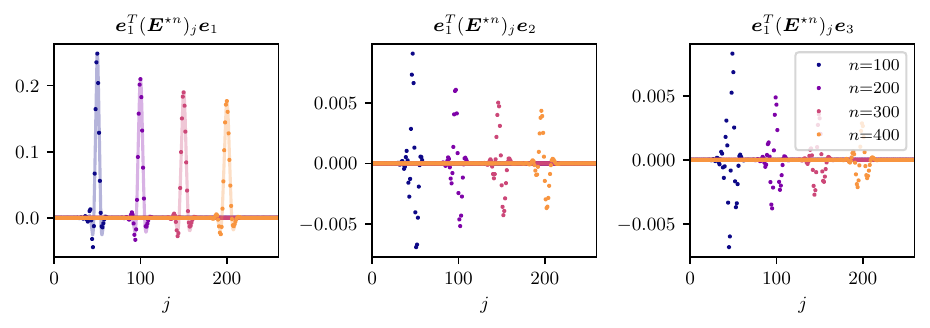}
    \end{center}
    \caption{\label{fig:D1Q3-third-filtered-Green}Some Green functions of the third-order accurate \lbmScheme{1}{3} scheme with filtering. On the left panel, the transparent line corresponds to $H_{2\dissipationOrder_1}^{\dissipationCoefficient_1}((\indexSpace-\tfrac{1}{2}\indexTime)/\indexTime^{1/(2\dissipationOrder_1)})$ (rescaled).}
\end{figure}

We now come back to considering arbitrary $\relaxationParameter_1,\relaxationParameter_2 \in (0, 2)$, yet select $\thirdEquilbrim = \courantNumber^2$.
This setting is that of \cite{bellotti2026numerical}, where the following has been shown.
\begin{lemma}\label{lemma:D1Q3LW}
    Under the conditions
    \begin{equation*}
        0<
    |
    \courantNumber
    |<1, 
    \qquad 
    \relaxationParameter_1\in (0, 2),
    \qquad \text{and}\qquad
    0
    <
    \relaxationParameter_2
    \leq 
    1+
    \frac{\relaxationParameter_1^2 - 8\relaxationParameter_1 + 8}{
        \sqrt{(\relaxationParameter_1^2 - 8\relaxationParameter_1+8)^2 + 4\relaxationParameter_1^2(2-\relaxationParameter_1)^2}
        +2\relaxationParameter_1(2-\relaxationParameter_1)
    },
\end{equation*}
the \lbmScheme{1}{3} scheme above satisfies \Cref{ass:stabilityAndContactPoints} with $\numberOfContactPoints = 1$ and $(\tangency{\timeShiftOperator}_1, \tangency{\fourierShift}_1) = (1, 1)$.
Thus, see \Cref{rem:assToL2}, the scheme is $\ell^2$-stable.
\end{lemma}
Of course, as it generalizes the Lax-Wendroff scheme (corresponding $\relaxationParameter_1 = \relaxationParameter_2 = 1$), we do not expect that the present lattice Boltzmann scheme be stable for $p\neq 2$ (although instabilities for the LW scheme are not easy to observe in practice, see \cite{estep1990boundedness}, and in particular $\lVert\schemeOperator^{\star\indexTime}\rVert_{\ell^p\to\ell^p} \asymp \indexTime^{\frac{1}{4}|\frac{1}{2}-\frac{1}{p}|}$, \strong{cf.} \cite{hedstrom1965near, brenner1970stability}).\footnote{The results of these papers can be adapted to the present vectorial setting. This is left for a future work.}
Numerical experiments showing convergence also with low-regularity are presented in \cite{bellotti2026numerical} and are thus not repeated here.
Here we rather consider the case of
\begin{equation*}
    \relaxationParameter_2 
    =
    2
    \Bigl ( \frac{1}{\relaxationParameter_1}-\frac{1}{2}\Bigr )
    \Bigl ( \frac{1}{\relaxationParameter_1}-\frac{1}{3}\Bigr )^{-1},
\end{equation*}
which yields a scheme of order $\orderScheme = 3$, which is however outside the scope of \Cref{lemma:D1Q3LW} and gives a strongly unstable scheme due to eigenvalues outside $\closedUnitDisk$ (see the left panel of \Cref{fig:D1Q3-third-filtered-convergence}).
For this reason, every moment of the scheme is filtered at each time step, considering a scheme with matrix 
\begin{equation*}
    \fourierTransformed{\varsigma}(\frequency)
    \fourierTransformed{\schemeOperator}(e^{i\frequency}), 
    \qquad \text{where}
    \quad 
    \fourierTransformed{\varsigma}(\frequency)
    =
    1-\gamma
    \bigl ( 
    \tfrac{3}{8}
    -
    \tfrac{1}{4}
    (e^{i\frequency} + e^{-i\frequency})
    +
    \tfrac{1}{16}
    (e^{2i\frequency} + e^{-2i\frequency})
    \bigr ),
\end{equation*}
see \cite[Equation (14)]{ricot2009lattice}, with $\gamma\in [0, 1]$.
Results for $\relaxationParameter_1 = \tfrac{11}{10}$ and $\gamma=\tfrac{1}{2}$, and otherwise under the same conditions as \Cref{sec:D1Q2convergence} are given in \Cref{fig:D1Q3-third-filtered-convergence}, where two kinds of initializations are considered: $\initializationOperatorVector^{(\text{eq})}(\frequency)
    =
    \transpose{(1, \courantNumber, \courantNumber^2)}$ and $\initializationOperatorVector^{(\text{neq})}(\frequency)
    =
    \transpose{(1, 0, 0)}$.
The case $\initializationOperatorVector^{(\text{neq})}$ gives only first-order convergence, due to $\orderInitialization = 1$.

The spectrum in \Cref{fig:D1Q3-third-filtered-convergence} suggests that \Cref{ass:stabilityAndContactPoints} holds with $\numberOfContactPoints = 1$ and $(\tangency{\timeShiftOperator}_1, \tangency{\fourierShift}_1) = (1, 1)$, where with the current parameters, we obtain $\dissipationOrder_1 = 2$ with $\dissipationCoefficient_1 = \frac{703}{38016}$.
Some Green functions are drawn in \Cref{fig:D1Q3-third-filtered-Green}, where the left-most panel compares with the rescaled function $H_{2\dissipationOrder_1}^{\dissipationCoefficient_1}((\indexSpace-\tfrac{1}{2}\indexTime)/\indexTime^{1/(2\dissipationOrder_1)})$.
This again illustrates \Cref{thm:oulombelFaye}.

\subsubsection{A case with curious tangency points}\label{sec:curiousTangency}

We fix $\courantNumber = \tfrac{1}{2}$ and $\relaxationParameter_1 = \relaxationParameter_2 = \tfrac{3}{2}$, and seek a value of $\thirdEquilbrim$ for which complex conjugate eigenvalues reach $\unitCircle$ at intermediate frequencies.
The original guess, looking at numerical spectra, was $\thirdEquilbrim = 0.429$.
Through the procedure described in \Cref{app:sec:curiousTangency}, we obtain that for $\thirdEquilbrim
    \approx
    0.4288998584172851$ the spectrum exhibits $\numberOfContactPoints = 3$ with $(\tangency{\timeShiftOperator}_1, \tangency{\fourierShift}_1) = (1, 1)$ featuring $\dissipationOrder_1 = 1$ (and of course $\driftVelocity_1 = \courantNumber =\tfrac{1}{2}$ and $\orderScheme=1$) and 
\begin{equation*}
    \tangency{\fourierShift}_2 = e^{i\frequencyContactPoint_{2}}
    \qquad 
    \text{and}
    \qquad 
    \tangency{\fourierShift}_3 = e^{-i\frequencyContactPoint_{2}},
    \qquad 
    \text{with}
    \qquad
    \frequencyContactPoint_2\approx
    1.9681006694977802.
\end{equation*}
Moreover, we numerically obtain $\driftVelocity_2 = \driftVelocity_3
    \approx
    0.2225791001910572$.
    Without surprise, as tangency points are not roots of unity, the relaxation matrix written on the distribution functions contains negative entries, \strong{cf.} \Cref{prop:monotoneContact}.

\begin{figure}
    \begin{center}
        \includegraphics[width=1\textwidth]{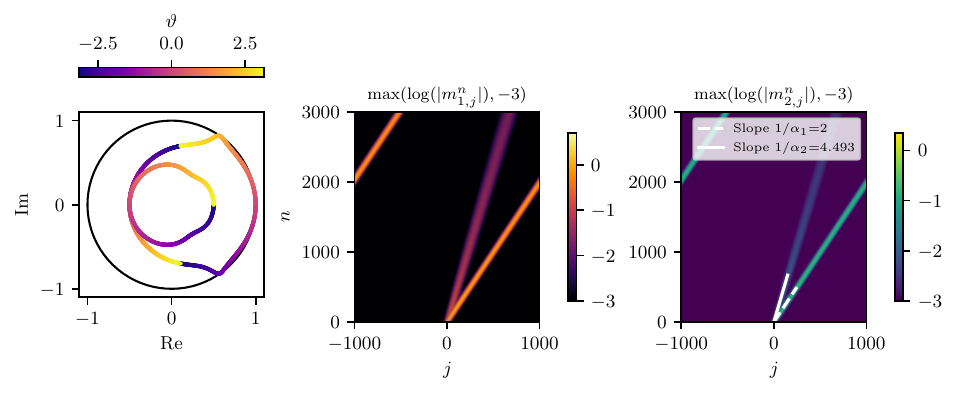}
    \end{center}
    \caption{\label{fig:D1Q3-strange-tangency}Left: spectrum of $\fourierTransformed{\schemeOperator}(e^{i\frequency})$ of the \lbmScheme{1}{3} scheme presented in \Cref{sec:curiousTangency}. Center and right: solutions. On the center, white lines illustrate the initial datum made up of two packets.
    On the right, white line correspond to the slope of the drift velocities $1/\driftVelocity_1$ and $1/\driftVelocity_2 = 1/\driftVelocity_3$.}
\end{figure}

To pursue the idea of \Cref{sec:longTimeWavePackets}, we propose a numerical simulation where the only non-zero initial datum has the form of two wave-packets: $\momentLetter_{1, \indexSpace}^0
    =
    \cos(1.9681006694977802 \, \indexSpace)
    u^{10, 1}(\epsilon\indexSpace)
    +
    u^{10, 1}(\epsilon\indexSpace)$ with $\epsilon = \tfrac{1}{200}$.
Results are presented in \Cref{fig:D1Q3-strange-tangency} and show propagation of the packets along with their spreading due to numerical diffusion, in accordance with \Cref{sec:longTimeWavePackets}.

\subsection{A third-order accurate \lbmScheme{1}{5} scheme}\label{sec:D1Q5}

\begin{figure}
    \begin{center}
        \includegraphics[width=0.75\textwidth]{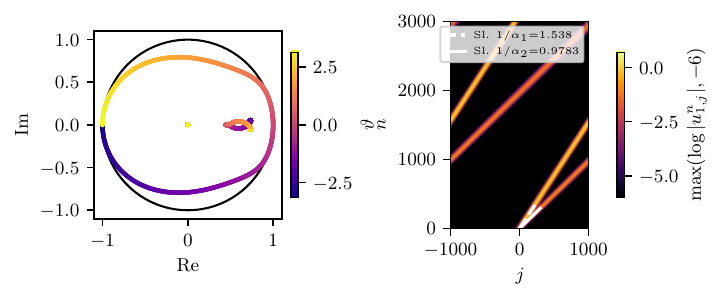}
    \end{center}
    \caption{\label{fig:D1Q5-third}Left: spectrum of $\fourierTransformed{\schemeOperator}(e^{i\frequency})$ of the third-order \lbmScheme{1}{5} scheme. Right: solutions and slopes.}
\end{figure}

We consider $\numberVelocities = 5$ with $\dimensionlessDiscreteVelocity_1 = 1$, $\dimensionlessDiscreteVelocity_2 = -1$, $\dimensionlessDiscreteVelocity_3 = 0$, $\dimensionlessDiscreteVelocity_4 = 2$, and $\dimensionlessDiscreteVelocity_5 = -2$.
The moment matrix  $\momentMatrix$ is  the column-wise Vandermonde matrix in the discrete velocities.
We take $\equilibriumCoefficient_{2, 1} = \courantNumber$, $\equilibriumCoefficient_{3,1} = \courantNumber^2$, $\equilibriumCoefficient_{4, 1} = \courantNumber^3$, and $\equilibriumCoefficient_{5, 1} = 5\courantNumber^2 - 2$.
As relaxation parameters, we consider $\relaxationParameter_1 =\relaxationParameter_3 = \relaxationParameter_4= 1$, and $\relaxationParameter_2 = \frac{2(5\courantNumber^2-3)}{9\courantNumber^2 - 7}$.
The following result is proved in \Cref{app:lemma:D1Q5}.
\begin{lemma}\label{lemma:D1Q5}
    Let 
    \begin{equation}\label{eq:CFLD1Q5Third}
    0\leq |\courantNumber|<
    \sqrt{\frac{5}{2}-\frac{\sqrt{17}}{2}}.
\end{equation}
Then, the \lbmScheme{1}{5} scheme above satisfies \Cref{ass:stabilityAndContactPoints} with $\numberOfContactPoints = 2$, $(\tangency{\timeShiftOperator}_1, \tangency{\fourierShift}_1) = (1, 1)$, and $(\tangency{\timeShiftOperator}_2, \tangency{\fourierShift}_2) = (-1, -1)$.
Moreover, \Cref{ass:thomeeTaylorExpansion} holds with 
\begin{equation*}
    \driftVelocity_1 = \courantNumber, 
    \qquad 
    \dissipationCoefficient_1 = 
    \frac{(\courantNumber^4-5\courantNumber^2+2)(\courantNumber^2-3)}{12(5\courantNumber^2-3)}>0, 
    \qquad
    \text{and} 
    \qquad
    \dissipationOrder_1 = 2,
\end{equation*}
\begin{multline}\label{eq:tmp9}
    \driftVelocity_2
    =
    \frac{4  {\left({\courantNumber}^{2} - 6\right)} (1-\courantNumber^2) {\courantNumber}}{5  {\courantNumber}^{4} + 14  {\courantNumber}^{2} - 15},
    \\ 
    \dissipationCoefficient_2
    =
    \frac{140   {\courantNumber}^{14} - 1114   {\courantNumber}^{12} + 2805   {\courantNumber}^{10} - 2987   {\courantNumber}^{8} + 11194   {\courantNumber}^{6} - 21660   {\courantNumber}^{4} + 15093   {\courantNumber}^{2} - 3375}{{\left(5   {\courantNumber}^{4} + 14   {\courantNumber}^{2} - 15\right)}^{3}}>0, 
    \\ \text{and}\qquad 
    \dissipationOrder_2 = 1.
\end{multline}
\end{lemma}
For $\courantNumber\neq 0$, the second wave travels faster than the ``physical'' one in the same direction.
In particular, $1<|\driftVelocity_2|<2$ (which is fine, in light of \Cref{prop:CFL}, as $\stencilLeft = \stencilRight = 2$) for 
\begin{equation*}
    0.638592
    \lessapprox
    |\courantNumber|<
    \sqrt{\frac{5}{2}-\frac{\sqrt{17}}{2}}
    \approx 0.662153.
\end{equation*}
A simulation with $\courantNumber = 0.65$ and initial datum $\momentLetter_{1, \indexSpace}^0
    =
    (-1)^{\indexSpace}
    u^{10, 1}(\epsilon \indexSpace)
    +
    u^{10, 1}(\epsilon\indexSpace)$ with $\epsilon = \tfrac{1}{200}$,  and other moments at equilibrium is presented in \Cref{fig:D1Q5-third}, and again agrees with \Cref{sec:longTimeWavePackets}.

\section*{Acknowledgments}

I am deeply indebted to J.-F. Coulombel and G. Faye for their patience in helping me better understand their work and for drawing my attention to the importance of considering projectors on eigenspaces.
I also thank T. Tenna for reading and commenting on a first draft of the manuscript.

\section*{AI Disclosure Statement}

After writing the initial draft independently, the author used ChatGPT (OpenAI) GPT-6 Astra, accessed in Nov. and Dec. 2026 for assistance with language editing, mathematical discussions and checking/enhancing proofs.
The author critically reviewed and verified the suggestions and mathematical arguments, and takes full and sole responsibility for the content of the paper.

\bibliographystyle{siam}
\bibliography{biblio}

\appendix

\section{Proof of \Cref{cor:ellPStab}}\label{app:cor:ellPStab}
    Let $\indexTime\in\naturalsWithoutZero$.
By the reverse triangle inequality and using the fact that $|(\tangency{\timeShiftOperator}_{\indexContactPoints})^{\indexTime}(\tangency{\fourierShift}_{\indexContactPoints})^{-\indexSpace}| = 1$ for $\indexContactPoints=1, \dots, \numberOfContactPoints$, we have 
    \begin{multline*}
        \bigl |
        \transpose{\canonicalBasisVector{u}}\,
    (\vectorial{E}^{\star \indexTime})_{\indexSpace}
    \,
    \canonicalBasisVector{v}
    \bigr |\leq 
    \sum_{\indexContactPoints=1}^{\numberOfContactPoints}
    \frac{|\amplitudeProjector_{\indexContactPoints, uv}|}{\indexTime^{(1+\orderDerivativeProjector_{\indexContactPoints, uv})/(2\dissipationOrder_{\indexContactPoints})}}
    \Biggl |
    \frac{\differential{}^{\orderDerivativeProjector_{\indexContactPoints, uv}}H^{\dissipationCoefficient_{\indexContactPoints}}_{2\dissipationOrder_{\indexContactPoints}}}{\differential{x}^{\orderDerivativeProjector_{\indexContactPoints, uv}}}
    \Bigl (
        \frac{\indexSpace-\driftVelocity_{\indexContactPoints}\indexTime}{\indexTime^{1/(2\dissipationOrder_{\indexContactPoints})}}
    \Bigr )
    \Biggr |\\
    +
    C
    \sum_{\indexContactPoints=1}^{\numberOfContactPoints}
    \frac{1}{\indexTime^{(2+\orderDerivativeProjector_{\indexContactPoints, uv})/(2\dissipationOrder_{\indexContactPoints})}}
    \exp
    \Biggl ( 
    -c
    \Bigl ( 
    \frac{|\indexSpace-\driftVelocity_{\indexContactPoints}\indexTime|}{\indexTime^{1/(2\dissipationOrder_{\indexContactPoints})}}
    \Bigr )^{\frac{2\dissipationOrder_{\indexContactPoints}}{2\dissipationOrder_{\indexContactPoints}-1}}
    \Biggr ).
    \end{multline*}
Using \cite[Lemma 9]{coeuret2025local}, with new positive constants 
\begin{align*}
        \bigl |
        \transpose{\canonicalBasisVector{u}}\,
    (\vectorial{E}^{\star \indexTime})_{\indexSpace}
    \,
    \canonicalBasisVector{v}
    \bigr |
    &\leq 
    C
    \sum_{\indexContactPoints=1}^{\numberOfContactPoints}
    \frac{1}{\indexTime^{(1+\orderDerivativeProjector_{\indexContactPoints, uv})/(2\dissipationOrder_{\indexContactPoints})}}
    \exp
    \Biggl (
        -c
    \Bigl |
        \frac{\indexSpace-\driftVelocity_{\indexContactPoints}\indexTime}{\indexTime^{1/(2\dissipationOrder_{\indexContactPoints})}}
    \Bigr |^{\frac{2\dissipationOrder_{\indexContactPoints}}{2\dissipationOrder_{\indexContactPoints}-1}}
    \Biggr )
    \\
    &\leq
    C
    \sum_{\indexContactPoints=1}^{\numberOfContactPoints}
    \frac{1}{\indexTime^{1/(2\dissipationOrder_{\indexContactPoints})}}
    \exp
    \Biggl (
        -c
    \Bigl |
        \frac{\indexSpace-\driftVelocity_{\indexContactPoints}\indexTime}{\indexTime^{1/(2\dissipationOrder_{\indexContactPoints})}}
    \Bigr |^{\frac{2\dissipationOrder_{\indexContactPoints}}{2\dissipationOrder_{\indexContactPoints}-1}}
    \Biggr ),
    \end{align*}
    where we used the fact that $\orderDerivativeProjector_{\indexContactPoints, uv}\in\naturals$.
    Introduce the sets 
    \begin{equation*}
        J_{m}(\indexTime, \indexContactPoints)
        =
        \{
        \indexSpace\in\relatives
        \quad : \quad
        \indexTime^{1/(2\dissipationOrder_{\indexContactPoints})}
        m
        \leq 
        |
        \indexSpace-\driftVelocity_{\indexContactPoints}\indexTime
        |
        <
        \indexTime^{1/(2\dissipationOrder_{\indexContactPoints})}
        (m+1)
        \}.
    \end{equation*}
    The sequence $(J_{m}(\indexTime, \indexContactPoints))_{m\in\naturals}$ forms a partition of $\relatives$ and the number of elements in $J_{m}(\indexTime, \indexContactPoints)$ is bounded from above by $4 \indexTime^{1/(2\dissipationOrder_{\indexContactPoints})}$.
    We thus obtain, summing on $\relatives$
\begin{align*}
    \sum_{\indexSpace\in\relatives}
    \bigl |
        \transpose{\canonicalBasisVector{u}}\,
    (\vectorial{E}^{\star \indexTime})_{\indexSpace}
    \,
    \canonicalBasisVector{v}
    \bigr |
    &\leq 
    C
    \sum_{\indexContactPoints=1}^{\numberOfContactPoints}
    \sum_{\indexSpace\in\relatives}
    \frac{1}{\indexTime^{1/(2\dissipationOrder_{\indexContactPoints})}}
    \exp
    \Biggl (
        -c
    \Bigl |
        \frac{\indexSpace-\driftVelocity_{\indexContactPoints}\indexTime}{\indexTime^{1/(2\dissipationOrder_{\indexContactPoints})}}
    \Bigr |^{\frac{2\dissipationOrder_{\indexContactPoints}}{2\dissipationOrder_{\indexContactPoints}-1}}
    \Biggr )\\
    &=
    C
    \sum_{\indexContactPoints=1}^{\numberOfContactPoints}
    \sum_{m\in\naturals}
    \sum_{\indexSpace\in J_{m}(\indexTime, \indexContactPoints)}
    \frac{1}{\indexTime^{1/(2\dissipationOrder_{\indexContactPoints})}}
    \exp
    \Biggl (
        -c
    \Bigl |
        \frac{\indexSpace-\driftVelocity_{\indexContactPoints}\indexTime}{\indexTime^{1/(2\dissipationOrder_{\indexContactPoints})}}
    \Bigr |^{\frac{2\dissipationOrder_{\indexContactPoints}}{2\dissipationOrder_{\indexContactPoints}-1}}
    \Biggr )\\
    &\leq
    C
    \sum_{\indexContactPoints=1}^{\numberOfContactPoints}
    \frac{1}{\indexTime^{1/(2\dissipationOrder_{\indexContactPoints})}}
    \sum_{m\in\naturals}
    \exp
    \Bigl (
        -c m^{\frac{2\dissipationOrder_{\indexContactPoints}}{2\dissipationOrder_{\indexContactPoints}-1}}
    \Bigr )
    \sum_{\indexSpace\in J_{m}(\indexTime, \indexContactPoints)}
    1
    \leq 
    4 C
    \sum_{\indexContactPoints=1}^{\numberOfContactPoints}
    \sum_{m\in\naturals}
    \exp
    \Bigl (
        -c m^{\frac{2\dissipationOrder_{\indexContactPoints}}{2\dissipationOrder_{\indexContactPoints}-1}}
    \Bigr )
    <+\infty.
\end{align*}
Summing over finitely many $u$ and $v$ gives the claim, as the case $\indexTime = 0$ is elementary.

\section{Proof of \Cref{prop:monotoneContact}}\label{app:prop:monotoneContact}
    Let us prove the first part of the claim.
    The matrix $\matricial{R}$ is column-stochastic and $\spectrum(\matricial{R}) = \{
    1,
    1-\relaxationParameter_{1}, 
    \dots, 
    1-\relaxationParameter_{\numberVelocities-\numberConservedMoments}    
    \}$. 
    The Perron-Frobenius theorem gives existence of an eigenvector $\vectorial{v}\geq \vectorial{0}$ of $\matricial{R}$ for the simple eigenvalue $1$. By simplicity and  $\matricial{R}\vectorial{\zeta} = \vectorial{\zeta}$, there exists $c\in\reals$ such that $\vectorial{\zeta} = c\vectorial{v}$.
    Then $\sum_{\indexFreeOne = 1}^\numberVelocities\zeta_\indexFreeOne = (1, \dots, 1)
    \momentMatrix^{-1}\vectorial{\equilibriumCoefficient} = \transpose{\canonicalBasisVector{1}}\momentMatrix \momentMatrix^{-1}\vectorial{\equilibriumCoefficient} = 1 = c\sum_{\indexFreeOne = 1}^\numberVelocities v_\indexFreeOne$, giving $c= (\sum_{\indexFreeOne = 1}^\numberVelocities v_\indexFreeOne)^{-1}>0$, so $\vectorial{\zeta}\geq\vectorial{0}$.

    Consider now the second part of the claim.
    In the distribution functions, the Fourier matrix of the scheme is $\matricial{D}(\fourierShift)\matricial{R}$ where $\matricial{D}(\fourierShift):=\text{\textbf{diag}}
    (\fourierShift^{\dimensionlessDiscreteVelocity_1}, 
    \dots, 
    \fourierShift^{\dimensionlessDiscreteVelocity_{\numberVelocities}}
    )$.
    Let $\vectorial{x}\in\complex^\numberVelocities\smallsetminus\{\vectorial{0}\}$ and $\timeShiftOperator\in\unitCircle$ such that $\matricial{D}(\fourierShift)\matricial{R}\,\vectorial{x} = \timeShiftOperator\vectorial{x}$ for some $\fourierShift\in\unitCircle$.
    We have 
    \begin{equation*}
        \sum_{\indexFreeOne = 1}^{\numberVelocities}
        \sum_{\indexFreeTwo = 1}^{\numberVelocities}
        R_{\indexFreeOne\indexFreeTwo}
        |
        x_\indexFreeTwo
        |
        =
        \sum_{\indexFreeTwo = 1}^{\numberVelocities}
        |
        x_\indexFreeTwo
        |
        \sum_{\indexFreeOne = 1}^{\numberVelocities}
        R_{\indexFreeOne\indexFreeTwo}
        =
        \sum_{\indexFreeTwo = 1}^{\numberVelocities}
        |
        x_\indexFreeTwo
        |, 
        \qquad
        \text{hence}
        \quad 
        \sum_{\indexFreeOne = 1}^{\numberVelocities}
        \Bigl (
        \sum_{\indexFreeTwo = 1}^{\numberVelocities}
        R_{\indexFreeOne\indexFreeTwo}
        |
        x_\indexFreeTwo
        |
        -
        |
        x_\indexFreeOne
        |
        \Bigr )=0
    \end{equation*}
    by stochasticity of $\matricial{R}$.
    From $\matricial{D}(\fourierShift)\matricial{R}\,\vectorial{x} = \timeShiftOperator\vectorial{x}$, we obtain 
    \begin{equation*}
        \sum_{\indexFreeTwo = 1}^{\numberVelocities}
        R_{\indexFreeOne\indexFreeTwo}
        |
        x_\indexFreeTwo
        |
        -
        |
        x_\indexFreeOne
        |\geq 0
        \qquad \text{for}
        \quad 
        \indexFreeOne = 1, \dots, \numberVelocities,
    \end{equation*}
    so we deduce that $|
        x_\indexFreeOne
        | = \sum_{\indexFreeTwo = 1}^{\numberVelocities}
        R_{\indexFreeOne\indexFreeTwo}
        |
        x_\indexFreeTwo
        |$ for $ \indexFreeOne = 1, \dots, \numberVelocities$, meaning that $\tilde{\vectorial{x}} := \transpose{(|x_1|,\dots, |x_{\numberVelocities}|)}$ is an eigenvector of $\matricial{R}$ for the simple eigenvalue 1, hence $\tilde{\vectorial{x}} = \lVert
            \vectorial{x}
        \rVert_1\vectorial{\zeta}$.

        Now fix $\indexFreeOne \in \mathcal{M}_{>0}$ and let $S_\indexFreeOne := \sum_{\indexFreeTwo=1}^{\numberVelocities}R_{\indexFreeOne\indexFreeTwo}x_\indexFreeTwo = \sum_{\indexFreeTwo\in \mathcal{M}_{>0}}R_{\indexFreeOne\indexFreeTwo}x_\indexFreeTwo$ since $\tilde{\vectorial{x}}$ is along $\vectorial{\zeta}$.
        We have 
        \begin{equation*}
            |S_\indexFreeOne
            |=
            |x_\indexFreeOne|
            =
            \sum_{\indexFreeTwo\in \mathcal{M}_{>0}}R_{\indexFreeOne\indexFreeTwo}|x_\indexFreeTwo|>0,
        \end{equation*}
        where the first equality comes from $\fourierShift^{\dimensionlessDiscreteVelocity_{\indexFreeOne}}S_\indexFreeOne = \timeShiftOperator x_\indexFreeOne$ and the second one by $\matricial{R}\tilde{\vectorial{x}} = \tilde{\vectorial{x}}$.
        The positivity comes from the assumptions.
        We hence write $S_\indexFreeOne = \rho_\indexFreeOne e^{i\varphi_\indexFreeOne}$ with $ \rho_\indexFreeOne = |S_\indexFreeOne
            |>0$.
            This yields 
            \begin{equation*}
                \rho_\indexFreeOne
                =
                \sum_{\indexFreeTwo\in \mathcal{M}_{>0}}R_{\indexFreeOne\indexFreeTwo} e^{-i\varphi_\indexFreeOne}x_\indexFreeTwo,
                \qquad \text{so}
                \qquad 
                \rho_\indexFreeOne
                =
                \sum_{\indexFreeTwo\in \mathcal{M}_{>0}}R_{\indexFreeOne\indexFreeTwo} \realPart{e^{-i\varphi_\indexFreeOne}x_\indexFreeTwo},
            \end{equation*}
            hence
            \begin{equation*}
               0
                =
                \sum_{\indexFreeTwo\in \mathcal{M}_{>0}}R_{\indexFreeOne\indexFreeTwo} (|x_\indexFreeTwo|
                -\realPart{e^{-i\varphi_\indexFreeOne}x_\indexFreeTwo})
                =
                \sum_{\indexFreeTwo\in \mathcal{M}_{>0}}R_{\indexFreeOne\indexFreeTwo} (|e^{-i\varphi_\indexFreeOne}x_\indexFreeTwo|
                -\realPart{e^{-i\varphi_\indexFreeOne}x_\indexFreeTwo}),
            \end{equation*}
            which entails that $|e^{-i\varphi_\indexFreeOne}x_\indexFreeTwo|
                -\realPart{e^{-i\varphi_\indexFreeOne}x_\indexFreeTwo} = |x_\indexFreeTwo|
                -\realPart{e^{-i\varphi_\indexFreeOne}x_\indexFreeTwo} = 0$ for $\indexFreeTwo\in \mathcal{M}_{>0}$.
            This entails that $e^{-i\varphi_\indexFreeOne}x_\indexFreeTwo\geq 0$ for $\indexFreeTwo\in \mathcal{M}_{>0}$, so in particular, taking the modulus,  $x_\indexFreeTwo = |x_\indexFreeTwo | e^{i\varphi_\indexFreeOne} = e^{i\varphi_\indexFreeOne} \lVert
            \vectorial{x}
        \rVert_1{\zeta}_\indexFreeTwo $ for $\indexFreeTwo\in \mathcal{M}_{>0}$.
        As both sides in the previous equality vanish outside $\mathcal{M}_{>0}$, we obtain $\vectorial{x} = e^{i\varphi_\indexFreeOne} \lVert
            \vectorial{x}
        \rVert_1\vectorial{\zeta}$. This gives that $\matricial{D}(\fourierShift)\vectorial{\zeta} = \timeShiftOperator\vectorial{\zeta}$, so component-wise $(\fourierShift^{\dimensionlessDiscreteVelocity_{\indexFreeOne}}-\timeShiftOperator)\zeta_\indexFreeOne=0$ for $\indexFreeOne = 1, \dots, \numberVelocities$, which entails $\fourierShift^{\dimensionlessDiscreteVelocity_{\indexFreeOne}}=\timeShiftOperator$ for $\indexFreeOne\in \mathcal{M}_{>0}$.
        Conversely, if $\fourierShift^{\dimensionlessDiscreteVelocity_\indexFreeOne} = \timeShiftOperator$ for $\indexFreeOne\in\mathcal{M}_{>0}$ for some $\timeShiftOperator\in\unitCircle$, then $\matricial{D}(\fourierShift)\matricial{R}\vectorial{\zeta} = \timeShiftOperator\vectorial{\zeta}$, which shows that 
        \begin{equation*}
            \{\tangency{\fourierShift}_1, \dots,\tangency{\fourierShift}_\numberOfContactPoints \}
            =
            \{\fourierShift\in\unitCircle
            \;:\; \fourierShift^{\dimensionlessDiscreteVelocity_\indexFreeOne} = \fourierShift^{\dimensionlessDiscreteVelocity_\indexFreeTwo}
            \quad\text{for all}\quad \indexFreeOne, \indexFreeTwo\in\mathcal{M}_{>0}\}.
        \end{equation*}
        By hypothesis (ii), this set is finite, since it is contained in the set of $|\dimensionlessDiscreteVelocity_\indexFreeOne-\dimensionlessDiscreteVelocity_\indexFreeTwo|$-th roots of unity for some $\indexFreeOne, \indexFreeTwo\in\mathcal{M}_{>0}$ with $\dimensionlessDiscreteVelocity_\indexFreeOne\neq\dimensionlessDiscreteVelocity_\indexFreeTwo$.

        We finish by showing that the other eigenvalues are in $\unitDisk$.
        Let $\fourierShift\in\unitCircle$.
        The stochasticity of $\matricial{R}$ gives 
        \begin{equation*}
            \triplenorm{\matricial{D}(\fourierShift)\matricial{R}}_1
            =
            \max_{1\leq \indexFreeTwo\leq\numberVelocities}
            \sum_{\indexFreeOne= 1}^{\numberVelocities}
            |
            \fourierShift^{\dimensionlessDiscreteVelocity_{\indexFreeOne}}
            R_{\indexFreeOne\indexFreeTwo}
            | = 1,
        \end{equation*}
        which means that for all $\vectorial{y}\in\complex^{\numberVelocities}$, $\lVert \matricial{D}(\fourierShift)\matricial{R}\vectorial{y}\rVert_1\leq \lVert \vectorial{y}\rVert_1$, and iterating $\lVert (\matricial{D}(\fourierShift)\matricial{R})^\indexTime\vectorial{y}\rVert_1\leq \lVert \vectorial{y}\rVert_1$ for $\indexTime\in\naturals$, so $\triplenorm{(\matricial{D}(\fourierShift)\matricial{R})^\indexTime}_1\leq 1$ for $\indexTime\in\naturals$.
        Therefore, the eigenvalues of $\matricial{D}(\fourierShift)\matricial{R}$ are in $\closedUnitDisk$ and an eigenvalue $\timeShiftOperator\in\unitCircle$  is semi-simple.
        Since its eigenspace is $\complex\vectorial{\zeta}$ (recall that $\vectorial{x} = e^{i\varphi_\indexFreeOne} \lVert
            \vectorial{x}
        \rVert_1\vectorial{\zeta}$), it is also algebraically simple.

\section{Proof of \Cref{prop:monotoneFirstOrder}}\label{app:prop:monotoneFirstOrder}
    Let $I:=\mathcal{M}_{>0}$.
    As $\matricial{R}\vectorial{\zeta}=\vectorial{\zeta}$ and $\matricial{R}\geq \matricial{0}$, we obtain that $R_{\indexFreeOne\indexFreeTwo} = 0$ for $\indexFreeOne\notin I$ and $\indexFreeTwo\in I$, which entails that distribution functions indexed in $I$ form an invariant subspace under the scheme.
    The restriction of the relaxation matrix to $I$ is denoted $\matricial{R}_I$ and is column-stochastic with strictly positive entries (by hypothesis (i) in \Cref{prop:monotoneContact}).
    Denote $\matricial{A}_I(\fourierShift):=\text{\textbf{diag}}(\fourierShift^{\dimensionlessDiscreteVelocity_\indexFreeOne})_{\indexFreeOne\in I} \matricial{R}_I$.
    By permutations, we can assume that the indexes in $I$ are the initial ones, so that 
    \begin{equation*}
        \matricial{D}(e^{i\frequency})
        \matricial{R}
        =
        \begin{pmatrix}
            \matricial{A}_I(e^{i\frequency}) & \matricial{B}(e^{i\frequency})\\
            \matricial{0} & \matricial{H}(e^{i\frequency})
        \end{pmatrix},
    \end{equation*}
    which yields $\textnormal{det}
        (\timeShiftOperator\identityMatrix{\numberVelocities}-\matricial{D}(e^{i\frequency})
        \matricial{R})
        =
        \textnormal{det}
        (\timeShiftOperator\identityMatrix{|I|}-\matricial{A}_I(e^{i\frequency}))
        \textnormal{det}
        (\timeShiftOperator\identityMatrix{\numberVelocities-|I|}-\matricial{H}(e^{i\frequency}))$.
    Denote $\timeShiftOperator(\frequency):=\tangency{\timeShiftOperator}_1(e^{i\frequency})$.
    Since $\timeShiftOperator(0) = 1$ is algebraically simple (recall that $\matricial{A}_I(1)$ is stochastic), we have $\textnormal{det}
        (\timeShiftOperator(0)\identityMatrix{\numberVelocities-|I|}-\matricial{H}(1))\neq 0$. By continuity, for $\frequency$ small enough, $\textnormal{det}
        (\timeShiftOperator(\frequency)\identityMatrix{\numberVelocities-|I|}-\matricial{H}(e^{i\frequency}))\neq 0$, hence $\timeShiftOperator(\frequency)$ is an eigenvalue of $\matricial{A}_I(e^{i\frequency})$.

        We have, for $\indexFreeOne, \indexFreeTwo\in I$, 
        \begin{equation*}
            \bigl (\matricial{A}_I(e^{i\frequency})^2
            \bigr)_{\indexFreeOne\indexFreeTwo}
            =
            e^{i\dimensionlessDiscreteVelocity_\indexFreeOne\frequency}
            \sum_{i \in I}
            R_{\indexFreeOne i}
            R_{i \indexFreeTwo}
            e^{i\dimensionlessDiscreteVelocity_i \frequency}.
        \end{equation*}
        Let now $\alpha, \beta\in I$ such that $\dimensionlessDiscreteVelocity_\alpha\neq\dimensionlessDiscreteVelocity_\beta$, and write 
         \begin{multline*}
            \bigl (\matricial{A}_I(e^{i\frequency})^2
            \bigr)_{\indexFreeOne\indexFreeTwo}
            =
            e^{i\dimensionlessDiscreteVelocity_\indexFreeOne\frequency}
            \Biggl ( 
                (
                \min_{u, v\in I}
                R_{uv}
                )^2
                (e^{i\dimensionlessDiscreteVelocity_\alpha\frequency} + e^{i\dimensionlessDiscreteVelocity_\beta\frequency})\\
                +
                (R_{\indexFreeOne\alpha}R_{\alpha\indexFreeTwo} - (\min_{u, v\in I}
                R_{uv})^2)e^{i\dimensionlessDiscreteVelocity_\alpha\frequency}
                +
                (R_{\indexFreeOne\beta}R_{\beta\indexFreeTwo} - (\min_{u, v\in I}
                R_{uv})^2)e^{i\dimensionlessDiscreteVelocity_\beta\frequency}
                +
            \sum_{i \in I\smallsetminus\{\alpha, \beta\}}
            R_{\indexFreeOne i}
            R_{i \indexFreeTwo}
            e^{i\dimensionlessDiscreteVelocity_i \frequency}
            \Biggr )
            .
        \end{multline*}
        By triangle inequality
                 \begin{align*}
                    \bigl |
            \bigl (\matricial{A}_I(e^{i\frequency})^2
            \bigr)_{\indexFreeOne\indexFreeTwo}
            \bigr |
            &\leq
                (\min_{u, v\in I}
                R_{uv})^2
                |e^{i\dimensionlessDiscreteVelocity_\alpha\frequency} + e^{i\dimensionlessDiscreteVelocity_\beta\frequency}|
                - 2(\min_{u, v\in I}
                R_{uv})^2
                +
            \sum_{i \in I}
            R_{\indexFreeOne i}
            R_{i \indexFreeTwo}\\
            &=
            (R^2)_{\indexFreeOne  \indexFreeTwo}
                - (\min_{u, v\in I}
                R_{uv})^2
                \Bigl (2 - 2\Bigl |\cos\Bigl (\frac{\dimensionlessDiscreteVelocity_\alpha-\dimensionlessDiscreteVelocity_\beta}{2}\frequency\Bigr )\Bigr |\Bigr )\\
                &=
                (R^2)_{\indexFreeOne  \indexFreeTwo}
                - 
                \frac{(\min_{u, v\in I} R_{uv})^2 (\dimensionlessDiscreteVelocity_\alpha-\dimensionlessDiscreteVelocity_\beta)^2}{4}\frequency^2 + \bigO{\frequency^4}.
        \end{align*}
        Summing over $\indexFreeOne\in I$ gives 
         \begin{multline*}
            \sum_{\indexFreeOne\in I}
                    \bigl |
            \bigl (\matricial{A}_I(e^{i\frequency})^2
            \bigr)_{\indexFreeOne\indexFreeTwo}
            \bigr |
            \leq
            \underbrace{\sum_{\indexFreeOne\in I}
                (\matricial{R}^2)_{\indexFreeOne  \indexFreeTwo}}_{=1}
                - 
                \sum_{\indexFreeOne\in I}
                \frac{(\min_{u, v\in I} R_{uv})^2 (\dimensionlessDiscreteVelocity_\alpha-\dimensionlessDiscreteVelocity_\beta)^2}{4}\frequency^2 + \bigO{\frequency^4}\\
                = 1 - \frac{|I|(\min_{u, v\in I} R_{uv})^2 (\dimensionlessDiscreteVelocity_\alpha-\dimensionlessDiscreteVelocity_\beta)^2}{4}\frequency^2 + \bigO{\frequency^4}.
        \end{multline*}
        Taking the maximum over $\indexFreeTwo\in I$ yields
        \begin{equation*}
            \triplenorm{\matricial{A}_I(e^{i\frequency})^2}_1
            \leq 
             1 - \frac{|I|(\min_{u, v\in I} R_{uv})^2 (\dimensionlessDiscreteVelocity_\alpha-\dimensionlessDiscreteVelocity_\beta)^2}{4}\frequency^2 + \bigO{\frequency^4}.
        \end{equation*}
        Now take $\vectorial{x}(\frequency)\in\complex^{|I|}\smallsetminus\{\vectorial{0}\}$ such that $\matricial{A}_I(e^{i\frequency})\vectorial{x}(\frequency) = \timeShiftOperator(\frequency) \vectorial{x}(\frequency)$, so also $\matricial{A}_I(e^{i\frequency})^2\vectorial{x}(\frequency) = \timeShiftOperator(\frequency)^2 \vectorial{x}(\frequency)$, hence 
        \begin{align*}
            |\timeShiftOperator(\frequency)|^2
            =
            \frac{\lVert\matricial{A}_I(e^{i\frequency})^2\vectorial{x}(\frequency)\rVert_1}{\lVert\vectorial{x}(\frequency)\rVert_1}
            \leq 
            \triplenorm{\matricial{A}_I(e^{i\frequency})^2}_1
            &\leq 
             1 - \frac{|I|(\min_{u, v\in I} R_{uv})^2 (\dimensionlessDiscreteVelocity_\alpha-\dimensionlessDiscreteVelocity_\beta)^2}{4}\frequency^2 + \bigO{\frequency^4}\\
             &\leq 
             1 - \frac{|I|(\min_{u, v\in I} R_{uv})^2 (\dimensionlessDiscreteVelocity_\alpha-\dimensionlessDiscreteVelocity_\beta)^2}{8}\frequency^2,
        \end{align*}
        for $\frequency$ small enough.
        This shows that 
        \begin{equation*}
            |\timeShiftOperator(\frequency)|
            \leq
            1
            - \underbrace{\frac{|I|(\min_{u, v\in I} R_{uv})^2 (\dimensionlessDiscreteVelocity_\alpha-\dimensionlessDiscreteVelocity_\beta)^2}{16}}_{>0}\frequency^2
            +
            \bigO{\frequency^4}.
        \end{equation*}
        If $\orderScheme\geq 2$, we would have $|\timeShiftOperator(\frequency)|=1 + \bigO{|\frequency|^3}$, which contradicts the previous inequality.

        To obtain the second part of the claim, fix $\indexContactPoints = 1, \dots, \numberOfContactPoints$.
        By \Cref{prop:monotoneContact}, we have that $(\tangency{\fourierShift}_\indexContactPoints)^{\dimensionlessDiscreteVelocity_\indexFreeOne} = \tangency{\timeShiftOperator}_\indexContactPoints$ for every $\indexFreeOne\in I$.
        This yields the identity $\matricial{A}_I(\tangency{\fourierShift}_\indexContactPoints e^{i\frequency}) =  \tangency{\timeShiftOperator}_\indexContactPoints \matricial{A}_I( e^{i\frequency})$.
       Arguing as in the first part of the proof, we have that the symbol $\tangency{\timeShiftOperator}_\indexContactPoints(\tangency{\fourierShift}_\indexContactPoints e^{i\frequency})$, eigenvalue of $\fourierTransformed{\schemeOperator}(\tangency{\fourierShift}_\indexContactPoints e^{i\frequency})$ is an eigenvalue of the $I$-restricted matrix $\matricial{A}_I(\tangency{\fourierShift}_\indexContactPoints e^{i\frequency})$, and is therefore uniquely determined by
        \begin{equation*}
            \tangency{\timeShiftOperator}_\indexContactPoints(\tangency{\fourierShift}_\indexContactPoints e^{i\frequency})
            =
            \tangency{\timeShiftOperator}_\indexContactPoints
            \tangency{\timeShiftOperator}_1(e^{i\frequency}).
        \end{equation*}
        Assuming further that $\vectorial{\zeta}>\vectorial{0}$, thus $I=\{1, \dots, \numberVelocities\}$,  we have $(\tangency{\fourierShift}_\indexContactPoints)^{\dimensionlessDiscreteVelocity_\indexFreeOne} = \tangency{\timeShiftOperator}_\indexContactPoints$ for every $\indexFreeOne = 1, \dots, \numberVelocities$.
        This entails that $\matricial{D}(\tangency{\fourierShift}_\indexContactPoints e^{i\frequency})
        \matricial{R} = \tangency{\timeShiftOperator}_\indexContactPoints \matricial{D}(e^{i\frequency})
        \matricial{R}$, hence $\fourierTransformed{\schemeOperator}(\tangency{\fourierShift}_\indexContactPoints e^{i\frequency}) =  \tangency{\timeShiftOperator}_\indexContactPoints \fourierTransformed{\schemeOperator}( e^{i\frequency})$.
    Since $\tangency{\timeShiftOperator}_\indexContactPoints$ is a non-zero scalar, spectral projectors are the same: $\projector_\indexContactPoints(\tangency{\fourierShift}_\indexContactPoints e^{i\frequency}) = \projector_1(e^{i\frequency})$.

\section{Proof of \Cref{cor:Kuznetsov}}\label{app:cor:Kuznetsov}
    Let us introduce the notation $\mathscr{G}^{\indexTime} := \transpose{\canonicalBasisVector{1}}\schemeOperator^{\star\indexTime}\star\transpose{(\initializationOperator_1, \dots, \initializationOperator_\numberVelocities)}$.
    Using the Fourier transform and \eqref{eq:orderOneIniti}, we have $\sum_{\indexSpace\in\relatives}\mathscr{G}^{\indexTime}_\indexSpace = \transpose{\canonicalBasisVector{1}}\fourierTransformed{\schemeOperator}(1)^\indexTime\initializationOperatorVector(0) = 1$.
    Moreover
    \begin{equation*}
        \momentLetter_{1, \indexSpace}^{\indexTime}
        =
        M\Bigl ( 
        \sum_{\indexFreeOne>\indexSpace}
        \mathscr{G}_\indexFreeOne^\indexTime
        -
        \frac{1}{2}
        \Bigr )
        =
         M\Bigl ( 
            \frac{1}{2}-
        \sum_{\indexFreeOne\leq\indexSpace}
        \mathscr{G}_\indexFreeOne^\indexTime
        \Bigr )
        .
    \end{equation*}
    By \Cref{thm:oulombelFaye} and \Cref{prop:monotoneFirstOrder}, we have that 
    \begin{equation*}
        \mathscr{G}_\indexSpace^{\indexTime}
        =
        \frac{1}{\sqrt{\indexTime}}
        H_2^{\dissipationCoefficient_1}
        \Bigl ( \frac{\indexSpace-\courantNumber\indexTime}{\sqrt{\indexTime}}\Bigr )
        \Bigl ( 
            1+
        \sum_{\indexContactPoints=2}^\numberOfContactPoints
        a_\indexContactPoints
        (\tangency{\timeShiftOperator}_\indexContactPoints)^\indexTime
        (\tangency{\fourierShift}_\indexContactPoints)^{-\indexSpace}
        \Bigr )
        +
        R_\indexSpace^\indexTime,
        \qquad \text{where}
        \quad 
        a_\indexContactPoints
        =
        \transpose{\canonicalBasisVector{1}}
        \projector_\indexContactPoints(\tangency{\fourierShift}_\indexContactPoints)
        \transpose{(\fourierTransformed{\initializationOperator}_1(\tangency{\fourierShift}_\indexContactPoints), 
        \dots, 
        \fourierTransformed{\initializationOperator}_\numberVelocities(\tangency{\fourierShift}_\indexContactPoints))}
    \end{equation*}
    and $|R_\indexSpace^\indexTime|\leq \frac{C}{\indexTime}\exp(-c\frac{|\indexSpace-\courantNumber\indexTime|^2}{\indexTime})$  uniformly in $\indexSpace$.
    This yields that $\sum_{\indexSpace\in\relatives}|R_\indexSpace^\indexTime|\leq \frac{C}{\sqrt{\indexTime}}$.
    Call $g_\indexSpace^\indexTime := \frac{1}{\sqrt{\indexTime}}
        H_2^{\dissipationCoefficient_1}
        \bigl ( \frac{\indexSpace-\courantNumber\indexTime}{\sqrt{\indexTime}}\bigr )$, so we obtain
\begin{equation*}
        \momentLetter_{1, \indexSpace}^{\indexTime}
        =
        M\Bigl ( 
            \sum_{\indexFreeOne>\indexSpace}
            g_\indexFreeOne^\indexTime
            -
        \frac{1}{2}
            +\sum_{\indexContactPoints=2}^\numberOfContactPoints
            a_\indexContactPoints
            (\tangency{\timeShiftOperator}_\indexContactPoints)^\indexTime
            \sum_{\indexFreeOne>\indexSpace}
            g_\indexFreeOne^\indexTime
        (\tangency{\fourierShift}_\indexContactPoints)^{-\indexFreeOne}
        \Bigr )
        +
        \bigO{\indexTime^{-1/2}}.
    \end{equation*}
    Let us treat each term above.
    \begin{itemize}
        \item We have, using Riemann sums on intervals of size $\indexTime^{-1/2}$:
        \begin{align*}
            \sum_{\indexFreeOne>\indexSpace}
            g_\indexFreeOne^\indexTime
            -
        \frac{1}{2} = 
        \int_{\frac{\indexSpace-\courantNumber\indexTime}{\sqrt{\indexTime}}}^{+\infty}
        H_2^{\dissipationCoefficient_1}(x)
        \differential{x}
        -
        \frac{1}{2}
        +\bigO{\indexTime^{-1/2}}
        &=
        \frac{1}{2}
        \Bigl (\textnormal{erfc}\Bigl ( \frac{\indexSpace-\courantNumber\indexTime}{2\sqrt{\dissipationCoefficient_1\indexTime}}\Bigr ) - 1\Bigr )
         +\bigO{\indexTime^{-1/2}}\\
        &=
        \frac{1}{2}
        \Bigl (\textnormal{erfc}\Bigl (\frac{\indexSpace\spaceStepOldNotation-\transportVelocity\indexTime\timeStep}{2\sqrt{\dissipationCoefficient_1\latticeVelocity\indexTime\timeStep \spaceStepOldNotation}}\Bigr ) - 1\Bigr )
         +\bigO{\indexTime^{-1/2}}.
        \end{align*} 
        \item Let $\indexContactPoints = 2, \dots, \numberOfContactPoints$ be fixed. Let $J>\indexSpace$: introduce 
        \begin{equation*}
            S_{\indexSpace, J}:=
            \sum_{\indexFreeOne=\indexSpace+1}^{J}
             (\tangency{\fourierShift}_\indexContactPoints)^{-\indexFreeOne}
             =
             (\tangency{\fourierShift}_\indexContactPoints)^{-\indexSpace-1}
             \frac{1-(\tangency{\fourierShift}_\indexContactPoints)^{-J+\indexSpace}}{1-(\tangency{\fourierShift}_\indexContactPoints)^{-1}},
        \end{equation*}
        where no division by zero happens since $\tangency{\fourierShift}_\indexContactPoints\neq 1$, and we obtain $|S_{\indexSpace, J}
            |
            \leq
             \frac{2}{|1-(\tangency{\fourierShift}_\indexContactPoints)^{-1}|}$.
        Next, we have 
        \begin{equation*}
            \sum_{\indexFreeOne=\indexSpace+1}^{J}
            g_\indexFreeOne^\indexTime
        (\tangency{\fourierShift}_\indexContactPoints)^{-\indexFreeOne}
        =
        \sum_{\indexFreeOne=\indexSpace+1}^{J}
        (S_{\indexSpace, \indexFreeOne}-S_{\indexSpace, \indexFreeOne-1})
            g_\indexFreeOne^\indexTime
            =
            S_{\indexSpace, J}
            g_J^\indexTime
            +
            \sum_{\indexFreeOne = \indexSpace + 1}^{J-1}
            S_{\indexSpace, \indexFreeOne}
            (g_\indexFreeOne^\indexTime - g_{\indexFreeOne + 1}^\indexTime),
        \end{equation*}
        so letting $J\to+\infty$, we end up with 
        \begin{align*}
            \Biggl |
            \sum_{\indexFreeOne> \indexSpace}
            g_\indexFreeOne^\indexTime
        (\tangency{\fourierShift}_\indexContactPoints)^{-\indexFreeOne}
        \Biggr |
        &=
        \Biggl |
        \sum_{\indexFreeOne >\indexSpace}
            S_{\indexSpace, \indexFreeOne}
            (g_\indexFreeOne^\indexTime - g_{\indexFreeOne + 1}^\indexTime)
            \Biggr |
            \leq 
            \frac{2}{|1-(\tangency{\fourierShift}_\indexContactPoints)^{-1}|}
            \sum_{\indexFreeOne >\indexSpace}
            | g_\indexFreeOne^\indexTime - g_{\indexFreeOne + 1}^\indexTime |
            \leq 
            \frac{2}{|1-(\tangency{\fourierShift}_\indexContactPoints)^{-1}|}
            \sum_{\indexFreeOne \in\relatives}
            | g_\indexFreeOne^\indexTime - g_{\indexFreeOne + 1}^\indexTime |
            \\
            &= 
            \frac{4}{|1-(\tangency{\fourierShift}_\indexContactPoints)^{-1}|}
            \max_{\indexFreeOne \in\relatives}g_\indexFreeOne^\indexTime
            \leq 
            \frac{2}{|1-(\tangency{\fourierShift}_\indexContactPoints)^{-1}|\sqrt{\pi\dissipationCoefficient_1\indexTime}},
        \end{align*}
        where the second equality comes from the Gaussian (thus unimodal) nature of $g_\indexSpace^\indexTime$.
    \end{itemize}
    This proves that, uniformly in $\indexSpace\in\relatives$,
    \begin{equation*}
        \momentLetter_{1, \indexSpace}^\indexTime
        =
        \frac{M}{2}
        \Bigl (
        \textnormal{erfc}
        \Bigl (\frac{\indexSpace\spaceStepOldNotation-\transportVelocity\indexTime\timeStep}{2\sqrt{\dissipationCoefficient_1\latticeVelocity\indexTime\timeStep \spaceStepOldNotation}}\Bigr )
        -1
        \Bigr ) + \bigO{\indexTime^{-1/2}}.
    \end{equation*}
    
    On another hand, note that 
    \begin{equation*}
        |\mathscr{G}_\indexSpace^{\indexTime}|\leq 
        \frac{C}{\sqrt{\indexTime}}
        \exp\Bigl(
            -c
            \frac{|\indexSpace-\courantNumber\indexTime|^2}{\indexTime}
            \Bigr )
    \end{equation*}
    so, introducing the shorthand $\mathcal{E}^\indexTime:= \momentLetter_1^\indexTime - \averagingOperator\solutionCauchy(\indexTime\timeStep, \cdot)$, we have that 
    \begin{equation*}
        |\mathcal{E}^\indexTime_\indexSpace
        |
        \leq 
        \begin{cases}
            M\sum_{\indexFreeOne>\indexSpace}
            |\mathscr{G}_\indexFreeOne^\indexTime|, \qquad &\text{if}\quad \indexSpace\geq \courantNumber\indexTime, \\
            M\sum_{\indexFreeOne\leq\indexSpace}
            |\mathscr{G}_\indexFreeOne^\indexTime|, \qquad &\text{if}\quad \indexSpace+1\leq \courantNumber\indexTime, \\
            d, \qquad &\text{if}\quad \indexSpace<\courantNumber\indexTime<\indexSpace + 1,
        \end{cases}
    \end{equation*}
    where the quantity $d>0$ is bounded, and finally, with new constants
    \begin{equation}\label{eq:domination}
        |\mathcal{E}^\indexTime_\indexSpace
        |
        \leq
        C
        \exp\Bigl(
            -c
            \frac{|\indexSpace-\courantNumber\indexTime|^2}{\indexTime}
            \Bigr ).
    \end{equation}
    Introducing $\indexSpace^\indexTime(y):=\lfloor\courantNumber\indexTime + 2\sqrt{\dissipationCoefficient_1\indexTime} y\rfloor$, we have proved that for every $y\neq 0$, $\lim_{\indexTime\to+\infty} \momentLetter_{1, \indexSpace^\indexTime(y)}^\indexTime = \frac{M}{2}
         (
        \textnormal{erfc}(y)
        -1
         )$, and one easily sees that $\lim_{\indexTime\to+\infty} (\averagingOperator\solutionCauchy(\indexTime\timeStep, \cdot))_{\indexSpace^\indexTime(y)} = -\frac{M}{2}\textnormal{sgn}(y)$.
    Let now $1\leq p<\infty$.
    This gives, for $y\neq 0$, the limit 
    \begin{equation*}
        \lim_{\indexTime\to+\infty} 
        |
        \mathcal{E}_{\indexSpace^\indexTime(y)}^\indexTime
        |^p
        =
        M^p
        \Bigl (
        \frac{
        \textnormal{erfc}(|y|)}{2}\Bigr )^p.
    \end{equation*}
    The inequality \eqref{eq:domination} provides the following $L^1$-domination: $|
        \mathcal{E}_{\indexSpace^\indexTime(y)}^\indexTime
        |^p\leq Ce^{-c y^2}$, where the right-hand side is in $L^1$.
    Using the dominated convergence theorem:
    \begin{equation*}
        \lim_{\indexTime\to+\infty}
        \frac{\lVert\mathcal{E}^\indexTime\rVert_{\ell^p_\spaceStepOldNotation}^p}{2\spaceStepOldNotation\sqrt{\dissipationCoefficient_1\indexTime}}
        =
        \lim_{\indexTime\to+\infty}
        \frac{1}{2\sqrt{\dissipationCoefficient_1\indexTime}}
        \sum_{\indexSpace\in\relatives}
        |\mathcal{E}^\indexTime_\indexSpace
        |^p
        =
        \lim_{\indexTime\to+\infty}
        \int_{\reals}
        |\mathcal{E}^{\indexTime}_{\indexSpace^{\indexTime}(y)}
        |^p
        \differential{y}
        =
        2
        M^p
        \int_{0}^{+\infty}
        \Bigl (
            \frac{
        \textnormal{erfc}(y)}{2}\Bigr )^p
        \differential{y}.
    \end{equation*}
    Considering that $\indexTime\spaceStepOldNotation = \latticeVelocity\indexTime\timeStep$ and taking that $p$-th root gives the claim.

\section{Details of the calculation in \Cref{sec:curiousTangency}}\label{app:sec:curiousTangency}

We study the roots of
\begin{align*}
    \varphi_3(\timeShiftOperator)
    :=
    \textnormal{det}(\timeShiftOperator\identityMatrix{3} - \fourierTransformed{\schemeOperator}(e^{i\frequency}))= \timeShiftOperator^{3}
    &-\tfrac{1}{4}  {\left(2  {\left(3  {\thirdEquilbrim} - 2\right)} \cos\left({\frequency}\right) - 6  {\thirdEquilbrim} + 3 i  \sin\left({\frequency}\right) + 4\right)} \timeShiftOperator^{2}  \\
    &+ \tfrac{1}{8}  {\left(2  {\left(3  {\thirdEquilbrim} - 4\right)} \cos\left({\frequency}\right) - 6  {\thirdEquilbrim} - 3 i  \sin\left({\frequency}\right) + 2\right)} \timeShiftOperator - \tfrac{1}{4}.
\end{align*}
We locate the roots of this polynomial using the iterative procedure in \cite[Chapter 4]{strikwerda2004finite}.
The first step does not give any particular condition on $\thirdEquilbrim$ to have zeros in $\closedUnitDisk$.
The next step requires
\begin{equation}\label{eq:tmp10}
    \tfrac{9}{256}  {\left(4  {\thirdEquilbrim}^{2} - 16  {\thirdEquilbrim} + 15\right)} \cos\left({\frequency}\right)^{2} + \tfrac{9}{64}  {\thirdEquilbrim}^{2} - \tfrac{9}{32}  {\left({\thirdEquilbrim}^{2} - 2  {\thirdEquilbrim}\right)} \cos\left({\frequency}\right) - \tfrac{27}{32}
    \leq 0.
\end{equation}
Consider the change of variable for $|\frequency|\in (0, \pi)$ (the other frequencies can be checked directly)
\begin{equation}\label{eq:cvStab}
    \cos(\frequency)
    =
    \frac{1-x}{1+x}
    \qquad 
    \text{and}
    \qquad
    x=
    \frac{1-\cos(\frequency)}{1+\cos(\frequency)}
    \in (0, +\infty),
\end{equation}
and multiply the left-hand side of \eqref{eq:tmp10} by $-\tfrac{256}{9}(1+x)^2$, to obtain the equivalent inequality
\begin{equation*}
    \underbrace{9}_{=p_0(\thirdEquilbrim)}
    +
    \underbrace{(78-32\thirdEquilbrim)}_{=p_1(\thirdEquilbrim)}
    x
    +\underbrace{(9+32\thirdEquilbrim-16\thirdEquilbrim^2)}_{=p_2(\thirdEquilbrim)}
    x^2 \geq 0
    \qquad
    \text{for}\quad
    x
    \in (0, +\infty).
\end{equation*}
For $\thirdEquilbrim \in [\tfrac{1}{4}, \tfrac{1}{2})$ (containing the initial guess), the coefficients $p_0, p_1$, and $ p_2$ are positive.
Therefore, for  $\thirdEquilbrim \in [\tfrac{1}{4}, \tfrac{1}{2})$, the inequality \eqref{eq:tmp10} is \strong{strictly} fulfilled for every $\frequency\in [-\pi, \pi]$.
At the final step, we want to ensure that 
\begin{multline*}
    (\cos(\frequency)-1)
    \Bigl \{{\left(144  {\thirdEquilbrim}^{4} - 704  {\thirdEquilbrim}^{3} + 1016  {\thirdEquilbrim}^{2} - 336  {\thirdEquilbrim} - 135\right)} \cos\left({\frequency}\right)^{3}\\
     - {\left(432  {\thirdEquilbrim}^{4} - 848  {\thirdEquilbrim}^{3} - 424  {\thirdEquilbrim}^{2} + 1284  {\thirdEquilbrim} - 513\right)} \cos\left({\frequency}\right)^{2} 
     + 2  {\left(216  {\thirdEquilbrim}^{4} + 208  {\thirdEquilbrim}^{3} - 634  {\thirdEquilbrim}^{2} + 312  {\thirdEquilbrim} + 27\right)} \cos\left({\frequency}\right) \\
     -144  {\thirdEquilbrim}^{4} - 560  {\thirdEquilbrim}^{3} - 172  {\thirdEquilbrim}^{2}  + 1644  {\thirdEquilbrim} - 594 
     \Bigr \} \leq 0.
\end{multline*}
The zeros of the left-hand side give the tangency points.
Indicate the bracket-enclosed term by $\Psi_{4, 3}(\thirdEquilbrim, \cos(\frequency))$, where $\Psi_{4, 3}(X, Y)$ is a bivariate polynomial of degree four in $X$ and of degree three in $Y$.
Since we look for a contact point to $\unitCircle$, and not to something traversing it, we must have both $\Psi_{4, 3}(\thirdEquilbrim, \cos(\frequency)) = 0$ and $\differential{}_{Y}\Psi_{4, 3}(\thirdEquilbrim, \cos(\frequency)) = 0$.
We thus look for a solution of the system 
\begin{equation*}
        \Psi_{4, 3}(X, Y) = 0
        \qquad 
        \text{and}
        \qquad
        \differential{}_{Y}\Psi_{4, 3}(X, Y) = 0,
\end{equation*}
and then check that $X$ and $Y$ are real with $Y\in [-1, 1]$.
Numerically, we obtain 
\begin{equation*}
    \thirdEquilbrim
    \approx
    0.4288998584172851
    \qquad 
    \cos(\frequency)
    \approx
    -0.3869340656594337, 
    \qquad \text{thus}
    \qquad 
    \frequency\approx
    1.9681006694977802.
\end{equation*}
Let us now discuss the fact that we cannot practically go beyond numerical approximations and thus there is no hope to have closed-form formul\ae{}.
Computing the resultant 
\begin{multline*}
    \textnormal{Res}_{Y}( \Psi_{4, 3}, \differential{}_{Y}\Psi_{4, 3})
    \propto
     (2 X - 5)  (2 X - 3)  (36 X^{2} - 32 X - 9)  (100 X^{2} - 152 X + 27)^{2} \\
     \times
     (157216 X^{5} - 428208 X^{4} + 309648 X^{3} + 85352 X^{2} - 168198 X + 44217),
\end{multline*}
it is quite unfortunate, as the sought value of $\thirdEquilbrim$ is one root of the last quintic term, whose roots cannot be expressed by radicals on $\mathbb{Q}$.
In the same spirit
\begin{multline*}
     \textnormal{Res}_{X}( \Psi_{4, 3}, \differential{}_{Y}\Psi_{4, 3})
    \propto
    (Y - 1)^{7}   (68 Y^{2} + 600 Y - 893)^{2}   \\
    \times
    (18632 Y^{5} + 53304 Y^{4} + 114812 Y^{3} + 225532 Y^{2} + 201252 Y + 49723),
\end{multline*} 
features the last fifth-order polynomial giving $\cos(\frequency)$.
All that we can say is that $\thirdEquilbrim$ must be numerically approximated from $157216 \thirdEquilbrim^{5} - 428208 \thirdEquilbrim^{4} + 309648 \thirdEquilbrim^{3} + 85352 \thirdEquilbrim^{2} - 168198 \thirdEquilbrim + 44217 = 0$.

\section{Proof of \Cref{lemma:D1Q5}}\label{app:lemma:D1Q5}

Consider the polynomial $\varphi_2(\timeShiftOperator)
    :=
    \timeShiftOperator^{-3}
    \text{det}(\timeShiftOperator-\fourierTransformed{\schemeOperator}(e^{i\frequency}))
    =
    \timeShiftOperator^2 
    +
    t(\courantNumber, \frequency)
    \timeShiftOperator
    +
    d(\courantNumber, \frequency)$.
    The values of the coefficients in \Cref{lemma:D1Q5} are found from Taylor expansions of the zeros of $\varphi_2$ using \texttt{SageMath}.
The fact that all roots are in $\unitDisk$ is equivalent, see \cite[Theorem 4.3.1]{strikwerda2004finite}, to
\begin{equation*}
    1-
    |
    d(\courantNumber, \frequency)
    |^2
    >0
    \qquad \text{and}\qquad 
    1-|d(\courantNumber, \frequency)
    |^2
    >
    |
    d(\courantNumber, \frequency) 
    \overline{t(\courantNumber, \frequency)}
    -t(\courantNumber, \frequency)
    |.
\end{equation*}
Clearly, the second condition above implies the first one.
We show that the second holds under some conditions on $\courantNumber$ for $|\frequency |\in (0, \pi)$.
We consider the squared inequality 
\begin{equation*}
    (1-|d(\courantNumber, \frequency)
    |^2
    )^2
    -
    |
    d(\courantNumber, \frequency) 
    \overline{t(\courantNumber, \frequency)}
    -t(\courantNumber, \frequency)
    |^2>0,
\end{equation*}
which we multiply by $1296(9\courantNumber^2-7)^4/((\cos(\frequency)+1)(\cos(\frequency)-1)^2)>0$, performing the change of variable \eqref{eq:cvStab} to obtain, after multiplication by $(1+x)^9>0$, the equivalent inequality
\begin{equation*}
    \sum_{\indexFreeOne = 0}^9
    p_\indexFreeOne(\courantNumber^2)x^{9-\indexFreeOne}>0
    \qquad 
    \text{for}
    \quad 
    x\in (0, +\infty),
\end{equation*}
where in particular $p_9(\courantNumber^2)
    =
    27648(\courantNumber^4 - 5\courantNumber^2 + 2)(5\courantNumber^2 - 3)^2(\courantNumber^2 - 3)(\courantNumber^2 - 1)$, and is strictly positive precisely under \eqref{eq:CFLD1Q5Third}.
We now show that $p_\indexFreeOne(\courantNumber^2)$ for $\indexFreeOne = 0, \dots, 8$ are also strictly positive under this condition.
To this end, we employ Sturm's theorem on the interval $\courantNumber^2 \in [0, \tfrac{4}{9})$ (note that $\tfrac{4}{9}>\tfrac{5}{2}-\tfrac{\sqrt{17}}{2}$ and that rational endpoints ensure exact symbolic computations). 
With symbolic computations, one sees that $p_0, \dots, p_8$ are square free, and the number of sign variations of the Sturm sequence for each of them at $0$ and $\tfrac{4}{9}$ is always the same, proving that $p_0, \dots, p_8$ have no root in $[0, \tfrac{4}{9})$. It is easy to see that $p_0(0), \dots, p_8(0)>0$.
The coefficient $\dissipationCoefficient_1$ is positive specifically under \eqref{eq:CFLD1Q5Third}.
The coefficient $\dissipationCoefficient_2 = N(\courantNumber^2)/{\left(5   {\courantNumber}^{4} + 14   {\courantNumber}^{2} - 15\right)}^{3}$ by \eqref{eq:tmp9} is indeed such that $p_0(\courantNumber^2) = -256(2-\courantNumber^2)(3-5\courantNumber^2)N(\courantNumber^2)>0$, which gives that $N(\courantNumber^2)<0$ under \eqref{eq:CFLD1Q5Third}, and thus $\dissipationCoefficient_2>0$ under this condition since $ 5   {\courantNumber}^{4} + 14   {\courantNumber}^{2} - 15 <0$.

The roots of $\varphi_2$ at $\frequency = 0$ are $1$ and $\frac{1+\courantNumber^2}{7-9\courantNumber^2}$, and $-1$ and $\frac{10\courantNumber^4+\courantNumber^2-9}{3(9\courantNumber^2-7)}$ at $\frequency = \pm\pi$. One shows that the last two roots are in $\unitDisk$ under \eqref{eq:CFLD1Q5Third}.

\end{document}